\documentclass{article}
\usepackage[utf8]{inputenc}
\usepackage{amssymb}
\usepackage[margin=3cm]{geometry}
\usepackage{amsmath,amsthm,graphicx,float}
\usepackage{longtable}
\usepackage{hyperref}
\usepackage{subcaption}
\usepackage{enumerate}
\usepackage{caption}
\usepackage{verbatim}
\usepackage[dvipsnames]{xcolor}
\usepackage{tikz}
\usetikzlibrary{decorations.pathmorphing}
\usetikzlibrary{patterns.meta}
\usetikzlibrary{arrows.meta}
\usepackage{dsfont}
\usepackage{marginnote}
\usepackage{titlesec}

\newtheorem{theorem}{Theorem}[section]
\newtheorem{proposition}[theorem]{Proposition}
\newtheorem{lemma}[theorem]{Lemma}
\newtheorem{corollary}[theorem]{Corollary}
\newtheorem{claim}[theorem]{Claim}
\theoremstyle{definition}

\newtheorem{remark}[theorem]{Remark}

\newcommand{\Z}{\mathbb{Z}}
\newcommand{\R}{\mathbb{R}}

\renewcommand{\P}{\mathbb{P}}
\newcommand{\E}{\mathbb{E}}
\newcommand{\Var}{\mathrm{Var}}
\newcommand{\Exp}{\mathrm{Exp}}
\newcommand{\1}{\mathds{1}}
\renewcommand{\|}{ \,\middle|\, }
\renewcommand{\a}{\alpha_t}  
\newcommand{\bxi}{\boldsymbol{\xi}}
\newcommand{\bphi}{\boldsymbol{\varphi}}
\newcommand{\enlt}{e^{-\lambda t}}
\newcommand{\elt}{e^{\lambda t}}
\newcommand{\mut}{\mu t}
\DeclareTextFontCommand{\emph}{\bfseries}
\titleformat{\subsection}[runin]{\bfseries}{\thesubsection.}{0.5em}{}[.]
\titlespacing*{\subsection}{0pt}{\baselineskip}{0.5em}

\newcommand{\colball}[1]{%
    \tikz[baseline=-0.55ex]{\fill[#1] (0,0) circle (0.45em);}%
    }
\newcommand{\colballsmall}[1]{%
    \tikz[baseline=-0.55ex]{\fill[#1] (0,0) circle (0.37em);}%
    }
\newcommand{\colballmark}[1]{%
    \tikz[baseline=-0.55ex]{
        \fill[#1] (0,0) circle (0.45em);
        \node at (0.5em,0.5em) {$*$};
    }%
}    
\newcommand{\redball}{\colball{red!100}}
\newcommand{\redballsmall}{\colballsmall{red!100}}
\newcommand{\blueball}{\colball{blue!100}}
\newcommand{\blueballsmall}{\colballsmall{blue!100}}
\newcommand{\purpleball}{\colball{Purple!80}}
\newcommand{\redballmark}{\colballmark{red!100}}
\newcommand{\purpleballmark}{\colballmark{Purple!80}}
\newcommand{\triplenorm}[1]{%
  \left\lvert\!\left\lvert\!\left\lvert
  #1
  \right\rvert\!\right\rvert\!\right\rvert
}
\title{Interface fluctuations in two-type annihilating \\ branching random walks}

\author{ 
Daniel Ahlberg
\thanks{Department of Mathematics, Stockholm University, \texttt{daniel.ahlberg@math.su.se}} 
\and 
Kalle Eriksson
\thanks{Department of Mathematics, Stockholm University, \texttt{kalle.eriksson@math.su.se}}
}

\date{\today}

\begin{document}

\maketitle 

\begin{abstract} 
We study two-type annihilating branching random walks on the integer line started with one blue particle on each negative site and one red particle on each nonnegative site. 
Particles of opposite colors annihilate upon contact. 
We show that, even when the dynamics do not preserve ordering, with blue particles to the left of red particles, the two populations are ordered with probability tending to 1.
As a consequence, there is a well-defined interface separating blue and red, and we show that this interface fluctuates on the scale $t^{1/4}$ around a deterministic drift line determined by the branching rule. 
Moreover, we show that these fluctuations occur in both directions infinitely often, almost surely.
\end{abstract}

\section{Introduction}
\label{Section: Introduction}
Two types of particles (blue $\blueballsmall$ and red $\redballsmall$) start separated on the integer line: one blue particle is placed at each negative site and one red particle at each nonnegative site. 
Both types of particles evolve, in continuous time $t\geq 0$, according to a branching random walk on $\Z$, and particles of opposite colors annihilate whenever they occupy the same site. 
Annihilation occurs pairwise. 
For example, if a red particle arrives at a site with two blue particles, it annihilates one of them, leaving one blue particle at that site.
This competition raises a natural question: how does the boundary between the two populations fluctuate over time?

In this paper, we show that the relevant fluctuation scale is $t^{1/4}$. 
We first establish that, even when the branching dynamics do not preserve the ordering (blue to the left of red), the configuration of particles is ordered with probability tending to $1$ as $t\to \infty$. 
This allows us to interpret the midpoint $I_t$ between the rightmost blue particle and the leftmost red particle as an interface. 
We then show that, for every $a>0$ and sufficiently large $t$, the interface makes excursions beyond $\mut+at^{1/4}$ and $\mut-at^{1/4}$, with probabilities bounded away from zero, where $\mut$ is the deterministic drift line.  
We also provide an upper bound on the tail of these fluctuations.
Moreover, these fluctuations occur in both directions infinitely often, almost surely.

This paper is the first to investigate fluctuations of the interface and complements two recent studies of the annihilating process. 
Ahlberg, Griffiths, and Janson \cite{ahlberg2021fixate} studied coexistence for annihilating branching random walks on $\Z^d$, while Ahlberg, Angel, and Kolesnik \cite{ahlberg2024annihilating} showed existence of an interface with random speed on the event of coexistence in annihilating branching Brownian motion on $\R$ for finite initial configurations. 
In contrast, our initial configuration provides an infinite supply of blue particles to the left and red particles to the right. 
As time increases, an increasing number of initial particles contribute to the region separating the two populations. 
This makes the large-scale motion of this separation a deterministic drift line determined by the mean offspring displacement, which allows us instead to focus on the finer-scale fluctuations of the interface.

\subsection{The model} 
We study a two-type \emph{annihilating branching random walk} (ABRW) on $\Z$, which is a natural competitive variant of the classical branching random walk in continuous time. 
In a branching random walk, particles reproduce independently, placing offspring at different sites according to a prescribed branching rule.

In the ABRW, each particle is either red or blue and lives for an independent $\Exp(1)$-distributed lifetime, unless it is annihilated before its lifetime expires. 
Whenever particles of opposite colors occupy the same site, they \emph{annihilate} each other one-for-one instantaneously, removing both particles from the system. 
At the "natural" death of a particle at site $z\in \Z$, i.e.\ when the exponential lifetime of the particle expires, the particle is replaced by $\varphi_x$ offspring of the same color at the site $z+x$, for each $x\in \Z$, where $\bphi:=(\varphi_x)_{x\in \Z}$ is a nonnegative integer-valued random vector independently drawn from a distribution $\Phi$. 
Note that $\varphi_x=0$ for all $x\notin\{-1,0,1\}$, almost surely, means displacing offspring only to neighboring sites.

We impose two assumptions on the offspring distribution $\Phi$ to hold implicitly throughout the article. 
First, we assume that $\Phi$ is \emph{irreducible}, by which we mean that it is not supported on a proper subgroup of $\Z$. This means no loss of generality, since we could otherwise decompose the ABRW into independent copies of the process, supported on the different translates of this subgroup. Second, we assume that the branching behavior is finite and supercritical,
\begin{equation}
    \label{Assumption Phi: supercrit}
    0<\lambda:=\sum_{x\in \Z}\E[\varphi_x]-1<\infty.
\end{equation}
Further assumptions will appear explicitly in our results below. We define the drift $\mu$ as the expected sum of offspring displacements at a branching event,
\[
\mu:=\sum_{x\in \Z}x\E[\varphi_x].
\]
To measure the magnitude of the offspring displacement, we define the random variable
\[
\triplenorm{\bphi}_r:=\sum_{x\in \Z}|x|^r\varphi_x, \quad \text{for }r\geq 0.
\]

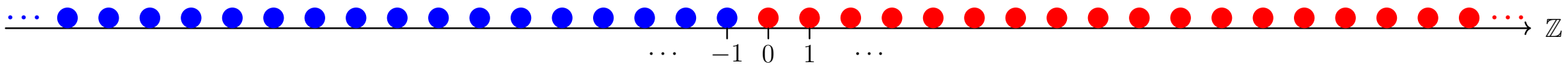
\begin{figure}[H]
    \centering
    \scalebox{0.5}{\begin{tikzpicture}[line cap=round, line join=round]

\def\dx{0.8}      
\def\R{2mm}       
\def\ticklen{2mm}
\def\labely{-5mm}

\pgfmathsetmacro{\xmin}{-18.5*\dx}
\pgfmathsetmacro{\xmax}{18.5*\dx}

\draw[->, line width=0.9pt] (\xmin,0) -- (\xmax,0);
\node[anchor=west, font=\Large] at (\xmax+0.15,0) {$\mathbb{Z}$};

\foreach \k in {-17,...,-1}{
    \pgfmathsetmacro{\x}{\k*\dx}
    \fill[blue] (\x,\R) circle[radius=\R];
}

\foreach \k in {0,...,17}{
    \pgfmathsetmacro{\x}{\k*\dx}
    \fill[red] (\x,\R) circle[radius=\R];
}

\node[blue, font=\Large] at ({-18*\dx},\R) {$\boldsymbol{\cdots}$};
\node[red,  font=\Large] at ({18*\dx},\R) {$\boldsymbol{\cdots}$};

\foreach \k in {-1,0,1}{
    \draw[line width=0.9pt] ({\k*\dx},0) -- ({\k*\dx},-\ticklen);
}

\node[black, font=\Large] at ({-2.5*\dx},\labely) {$\cdots$};
\node[black, font=\Large] at ({ 2.5*\dx},\labely) {$\cdots$};

\node[font=\Large] at ({-1*\dx},\labely) {$-1$};
\node[font=\Large] at ({ 0*\dx},\labely) {$0$};
\node[font=\Large] at ({ 1*\dx},\labely) {$1$};

\end{tikzpicture}}
    \caption{The Heaviside initial configuration $\bxi^*=\mathcal{Z}(0)$.}
    \label{fig: initial config main ABRW}
\end{figure}

Encode the presence of a red particle by $+1$, and a blue particle by $-1$. A \emph{configuration} refers to a vector of integers $\bxi=(\xi_{x})_{x\in \Z}\in \Z^{\Z}$, where $\xi_x>0$ represents the number of red particles at site $x$, while $\xi_x<0$ represents the number of blue particles at $x$. 
Our main object is the ABRW started with the \emph{Heaviside initial configuration}, which we denote by $\bxi^{*}$, where one red particle is positioned at each nonnegative site and one blue particle at each negative site, see Figure~\ref{fig: initial config main ABRW}. 
We let $\mathcal{Z}(t)$ denote the configuration of particles at time $t\geq 0$ in this particular ABRW.

The configuration $\bxi^*$ is an example of an \emph{ordered} configuration, meaning a configuration in which all blue particles lie to the left of all red particles. 
Similarly, a configuration is \emph{ordered within an interval} if its restriction to that interval is ordered.
Although our main focus is on the Heaviside initial configuration, we will also consider other initial configurations, which throughout the paper are assumed to be ordered.
If the ordering remains in the process at all times, the ABRW is said to be \emph{order preserving}. 
For example, the ABRW with nearest-neighbor branching, started from $\bxi^*$, is order preserving. 
For a general $\Phi$, however, offspring may be displaced over long distances into the opposing population, so ordering need not be preserved.

For $t\geq 0$, let $I_-(t)$ and $I_+(t)$ denote the positions of the rightmost blue particle and the leftmost red particle, respectively, and denote their midpoint by 
\begin{equation*}
    I_t:=\frac{I_-(t)+I_+(t)}{2}.
\end{equation*}
Whenever the configuration of particles at time $t$ is ordered, we have $I_-(t)<I_t<I_+(t)$, and $I_t$ may thus be interpreted as the \emph{interface} between the blue and red populations. 
In particular, this interpretation holds at all times in the nearest-neighbor case for ordered initial configurations.
Nevertheless, one of our theorems below shows that, under suitable assumptions on the offspring distribution, $\mathcal{Z}(t)$ is ordered with probability tending to $1$ as $t\to \infty$, allowing us to interpret $I_t$ as an interface even when the process is not order preserving.

\subsection{Main results} 
All of the theorems concern the two-type ABRW $\mathcal{Z}(t)$ on $\Z$ started with the Heaviside initial configuration $\bxi^*$. Our results are stated under the following two sets of assumptions on the offspring distribution $\Phi$. The first set of assumptions is given by
    \begin{equation}
    \E[\triplenorm{\bphi}_3]<\infty, \quad \E[\triplenorm{\bphi}_0^2]<\infty,\quad \text{and}\quad  \E[\triplenorm{\bphi}_1^2]<\infty.
    \label{Eq: M}
    \end{equation}
Secondly, we assume a log-squared exponential moment condition
    \begin{equation}
    \sum_{x\in\Z}e^{a(\log^+\!|x|)^{2}}\,\E[\varphi_x]<\infty,\quad \text{for all }a>0,
    \label{Eq: E}
    \end{equation}
which implies that tails of $\Phi$ decay faster than any lognormal distribution. 
The condition is weaker than requiring a finite exponential moment, but stronger than requiring finite polynomial moments of every order. 
In particular, \eqref{Eq: E} implies $\lambda <\infty$ and $\E[\triplenorm{\bphi}_r]<\infty$ for every $r\geq 0$. It does not, however, imply the two second-moment conditions in \eqref{Eq: M}.
Assumption~\eqref{Eq: E} is further discussed in Remark~\ref{Remark: assumption E}.

Our first result shows that, even when the ABRW is not order preserving, the configuration of particles $\mathcal{Z}(t)=(Z_x(t))_{x\in \Z}$ is ordered within an interval of length $2e^{D\sqrt t}$ with probability tending to 1, under \eqref{Eq: M} alone. 
If \eqref{Eq: E} also holds, then this extends to the entire integer line, so that $I_t$ can be interpreted as an interface globally.
In fact, we establish the stronger result that, with probability tending to $1$, there is at most one empty site between the rightmost blue and leftmost red particle.
\begin{theorem}
\label{Theorem: tightness of I_- and I_+}
    Assume that \eqref{Eq: M} holds. 
    Then, there exists a constant $D=D(\Phi)>0$ such that, with probability tending to $1$ as $t\to \infty$, there exists a site $k\in (-e^{D\sqrt t}, e^{D\sqrt t})\cap \Z$ for which
    \[
    Z_x(t)<0, \text{ } x\in(-e^{D\sqrt t},k)\cap \Z
    \quad \text{and} \quad
    Z_x(t)>0, \text{ } x\in(k,e^{D\sqrt t})\cap \Z.
    \]
    In particular, $\mathcal{Z}(t)$ is ordered within $(-e^{D\sqrt t}, e^{D\sqrt t})$ with probability tending to $1$.
    If also \eqref{Eq: E} holds, then $\mathcal{Z}(t)$ being ordered extends to the whole integer line, and
    \[
    \P\Big(I_+(t)-I_-(t)\in \{1,2\}\Big)\to1, \quad \text{as }t\to \infty.
    \]
\end{theorem}

We now turn to our main question: how does the interface fluctuate around the deterministic drift line $\mut$? 
Our next theorem provides lower and upper bounds on the probabilities of finding a blue particle at distances of order $t^{1/4}$ to the right of the drift line, and similarly for a red particle to its left.
The result is formulated in terms of the configuration $\mathcal{Z}(t)$ and requires only assumption~\eqref{Eq: M}.\footnote{Throughout the paper, expressions used as lattice sites, for example $\mut\pm at^{1/4}$, should be understood as rounded to an integer, for instance by taking the floor.}
\begin{theorem}
\label{Theorem: lower bound P of fluctuations}
    Assume that \eqref{Eq: M} holds.
    For every $a>0$ there exist a constant $\delta=\delta(a)>0$ and a time $T=T(a)<\infty$ such that
    \begin{equation*}
        \P\Big(Z_{\mut+at^{1/4}}(t)<0\Big)\geq \delta,
        \quad \text{and}\quad 
        \P\Big(Z_{\mut-at^{1/4}}(t)>0\Big)\geq \delta,
        \quad \text{for all }t\geq T.
    \end{equation*}
    Furthermore, there exists a constant $c\in (0,\infty)$, independent of $t$, such that for every $a>0$ there exists a time $T=T(a)<\infty$ such that
    \begin{equation*}
    \P\Big(Z_{\mut+at^{1/4}}(t)\leq0\Big)\leq \frac{c}{a^2},
    \quad \text{and}\quad 
    \P\Big(Z_{\mut-at^{1/4}}(t)\geq0\Big)\leq \frac{c}{a^2},
    \quad \text{for all }t\geq T.
    \end{equation*}
\end{theorem}
Since $\mut\pm at^{1/4}\in (-e^{D\sqrt t}, e^{D\sqrt t})$ for all sufficiently large $t$, Theorem~\ref{Theorem: tightness of I_- and I_+} and Theorem~\ref{Theorem: lower bound P of fluctuations} together establish that, under \eqref{Eq: M} alone, the site $k$ separating the blue and the red populations, within this interval, fluctuates on the scale $t^{1/4}$.
If assumption~\eqref{Eq: E} also holds, then $|k-I_t|\leq 1/2$ on the event in Theorem~\ref{Theorem: tightness of I_- and I_+}, and so the result extends to the global interface. 
In particular, for every $a>0$ there exists $\delta>0$ such that for sufficiently large $t$,
\[
\P\Big(I_t>\mut+at^{1/4} \Big)\ge \delta/2,
\quad \text{and} \quad
\P\Big(I_t<\mut-at^{1/4}\Big)>\delta/2.
\]
Furthermore, still assuming \eqref{Eq: E}, the tail bounds in Theorem~\ref{Theorem: lower bound P of fluctuations} imply
\[
\P\Big(|I_t-\mut|\geq at^{1/4}\Big)\leq \frac{2c}{a^2}
\quad \text{for every }a>0.
\]
We conclude that the interface fluctuations are of order $t^{1/4}$, with tail probabilities bounded by $O(a^{-2})$.

Our final result strengthens the preceding theorem by showing that fluctuations of order $t^{1/4}$ occur in both directions infinitely often, almost surely, under assumption~\eqref{Eq: M} alone.
\begin{theorem}
\label{Theorem: fluctuations almost surely}
    Assume that \eqref{Eq: M} holds. 
    For every $a>0$, there exist, almost surely, two interlacing sequences $(s_n)_{n\geq 1}$ and $(t_n)_{n\geq 1}$, depending on $a$, both tending to infinity, where $0<s_1<t_1<s_2<t_2<\dots$, such that
    \[
    Z_{\mu s_n-as_n^{1/4}}(s_n)>0,
    \quad \text{and} \quad 
    Z_{\mu t_n+at_n^{1/4}}(t_n)<0,
    \quad \text{for all }n\geq 1.
    \]
\end{theorem}
If assumption~\eqref{Eq: E} also holds, the proof of Theorem~\ref{Theorem: fluctuations almost surely} can be adapted, using Theorem~\ref{Theorem: tightness of I_- and I_+}, to obtain a corresponding result for the interface, see Remark~\ref{Remark: adapt a.s. thm to interface}. 
More precisely, for every $a>0$, there exist, almost surely, interlacing sequences $(s_n)_{n\geq 1}$ and $(t_n)_{n\geq 1}$ as in the theorem above, such that 
\begin{equation}
    \label{Eq: interface fluctuations a.s.}
I_{s_n}<\mu s_n-as_n^{1/4},
\quad \text{and} \quad
I_{t_n}>\mu t_n+at_n^{1/4}, 
\quad \text{for all }n\geq 1.
\end{equation}
Thus, the interface makes fluctuations of order $t^{1/4}$ in both directions infinitely often, almost surely.

\begin{figure}[H]
    \centering
    \scalebox{1.3}[1]{%
    \includegraphics[width=0.5\linewidth]{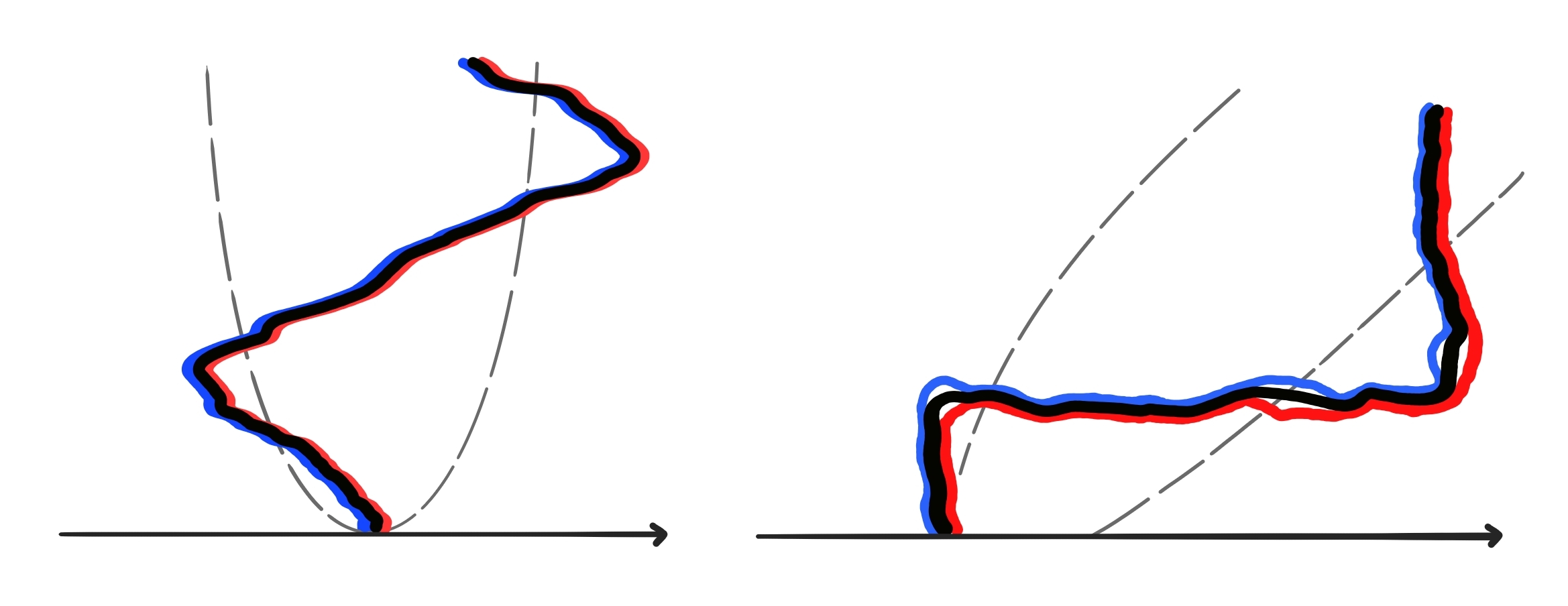}
    }
    \caption{Schematic illustrations of our main results.}
    \label{fig: illustration of our main theorems}
\end{figure}

Figure~\ref{fig: illustration of our main theorems} contains two schematic illustrations of our main theorems. The fluctuations are exaggerated for illustrative purposes. The dashed lines illustrate the graph of $at^{1/4}$ for some $a>0$. The blue, red, and black curves illustrate the trajectories of $I_-(t)$, $I_+(t)$, and $I_t$, respectively. To the left, $\mu=0$ is assumed and the event $|I_t|\geq at^{1/4}$ is depicted. The right illustrates $|I_t-\mut|>at^{1/4}$ for some $\mu>0$.

\subsection{Background}
Questions regarding annihilating particle systems, without branching, were raised already in the 1970s by Erdős and Ney \cite{erdos1974some}, where site recurrence in a single-type system of annihilating particles was considered. 
The models concerning the annihilation between two types of particles come from the physics literature as a model for the inert reaction of the form $A+B\to \varnothing$ \cite{toussaint1983particle, ovchinnikov1978role}. 
In the early 1990s, these models were analyzed more rigorously from a mathematical standpoint, described as particles, of two types, performing random walks in continuous time on $\Z^d$, and particles of opposite types annihilating each other upon contact. See the early work of Bramson and Lebowitz \cite{bramson1991asymptotic}, and also that of Cabezas, Rolla, and Sidoravicius \cite{cabezas2018recurrence} for a more recent treatment. 

Versions of the annihilating system which incorporate branching of particles were first studied on finite connected graphs by Ahlberg, Griffiths, Janson, and Morris \cite{ahlberg2019competition}, who introduced the conservative coupling that plays an important role in the present work. 
The analysis was then performed on $\Z^d$ in \cite{ahlberg2021fixate}, and in the multi-type case on paths and cycles by Ahlberg and Fransson \cite{ahlberg2022multicolour}. Most recently, the continuum analogue in which the particles perform branching Brownian motion on $\R$ was studied \cite{ahlberg2024annihilating}. 

One central question in the above-mentioned articles is the question of \emph{coexistence}, that is, whether all types of particles will be present in the process for arbitrarily large times. The answer to this question has proven to depend on the underlying space. 
On finite graphs, the two-type ABRW does not exhibit coexistence for any finite initial configuration \cite[Theorem 1.1]{ahlberg2019competition}. 
On $\Z^d$, coexistence depends on the initial configuration: if the probability of a site containing an initial red particle is $p>1/2$, then coexistence is not possible and each site eventually only contains red particles, while for $p=1/2$, each site changes color infinitely often, and thus the process exhibits coexistence \cite[Theorem~1.2]{ahlberg2021fixate}. 
For the annihilating branching Brownian motion on $\R$, started with a finite and ordered initial configuration, coexistence has positive probability \cite[Theorem 1.1]{ahlberg2024annihilating}. 
On the event of coexistence, the interface $I_t$, defined just as in the present article, is also shown to have an asymptotic linear speed $I_t=\nu t+o(t)$ where $\nu$ is a continuous random variable which has support in $[-\sqrt 2, \sqrt2]$ and no atoms. 

The present paper is close in spirit to the latter one-dimensional interface problem, but differs in two aspects: we work in the discrete space setting  of $\Z$, with the model described as in \cite{ahlberg2021fixate}, and we start from the particular configuration $\bxi^*$. 
Thus, our model experiences coexistence trivially, which allows us to focus only on the behavior of the interface. 

A related, but different, line of research studies single-type branching annihilating random walk (BARW), sprung from the original model in \cite{erdos1974some} with added branching of particles. In this theory, particles branch and any pair of particles annihilate, see for example recent work of Birkner et al.\ \cite{birkner2024survival} or more classical work of Bramson and Gray \cite{bramson1985survival}. 

More broadly, interfaces between different populations have been studied in other interacting particle systems started from infinite Heaviside initial configurations. See for example the voter-model \cite{sturm2008tightness} and the two-type contact process \cite{andjel2018equilibrium, alvarenga2026interface}. These results are closely related in viewpoint, and serve as motivation for future research directions, although the mechanisms are different.

\subsection{Proof strategies}
The proofs of the theorems above are based on estimating the signed number of particles $Z_z(t)$ at sites $z\in \Z$ in the annihilating process, where positive values correspond to red particles and negative values correspond to blue particles. 
The fluctuation scale of $t^{1/4}$ can be understood heuristically as a balance between the mean and the standard deviation of $Z_z(t)$. 
Near the deterministic drift line $\mut$, the expected contributions from the red and blue populations are approximately equal, but as we move away from this line, one population gains an advantage over the other.
The expected contribution, at time $t$, from an initial particle at site $x$ is spread predominantly over an interval of width $\sqrt t$ centered at $x+\mut$, see Proposition~\ref{Prop: asymptotic expression for p_j}.
Thus, the main contributions to sites at distances $o(\sqrt t)$ from $\mut$ come from initial particles within distance of order $\sqrt t$ from the origin.

Normalizing all particle counts below by $\elt$, it follows again from Proposition~\ref{Prop: asymptotic expression for p_j} that the expected contribution from each of these initial particles to any such site around $\mut$ is of order $t^{-1/2}$.
A central limit heuristic therefore suggests that, at any fixed such site, the normalized signed number of particles fluctuates around its mean on the scale $\sqrt{\sqrt t}\cdot t^{-1/2}=t^{-1/4}$.
Observing the process one step to the right is equivalent, in expectation, to translating the Heaviside initial configuration one site to the left.
Since this amounts to changing the color of a single initial particle from blue to red, the expected imbalance increases by order $t^{-1/2}$ per site. 
Thus, at distances of order $t^{1/4}$ away from $\mut$, the expected imbalance is of order $t^{-1/4}$, matching the upper bound $O(t^{-1/4})$ on the standard deviation of $\enlt Z_z(t)$.
Proposition~\ref{Proposition: monotonicity inside window} shows the mentioned increase in $t^{-1/2}$ per site near the drift line, while Theorem~\ref{Theorem: P Z_a neg order t14} shows that $\enlt Z_{\mut+at^{1/4}}(t)$ is negative of order $t^{-1/4}$ with probability bounded away from zero.

It may seem natural to use the additive, and derivative, martingales of the underlying branching random walks, see e.g.\ \cite{biggins1977martingale, chataignier2024additive}, to study the competitive version. This is, however, not the right observable for the present problem. This is mainly because additive martingales naturally describe the branching random walk on the diffusive spatial scale $t^{1/2}$ while the spatial fluctuations studied here occur on the smaller spatial scale $t^{1/4}$. We therefore replace the martingale approach by first- and second-moment estimates of the signed number of particles directly. 

The ordering result, Theorem~\ref{Theorem: tightness of I_- and I_+}, is proven by first showing that inside a central window of size $o(\sqrt t)$ around the deterministic drift line, we have, with probability tending to $1$, that $\mathcal{Z}(t)=(Z_z(t))_{z\in \Z}$ is strictly increasing in $z$. 
Thus, the conclusion of the theorem holds, whenever $I_-(t)$ and $I_+(t)$ are inside this window. 
The goal of the rest of the proof is, then, to bound the probability of $I_-(t)$ and $I_+(t)$ being outside of the central window.  
The proofs rely on second moment analyses of $\mathcal{Z}(t)$ itself and of spatial differences $Z_{z+j}(t)-Z_z(t)$, for $z,j\in \Z$.
It is only here that assumption~\eqref{Eq: E} is being used, which we discuss further in Remark~\ref{Remark: assumption E}.

The outline of the proof of the main fluctuation result Theorem~\ref{Theorem: lower bound P of fluctuations} is as follows. 
We approximate the original ABRW with a modified version, in which we remove some initial particles around the origin and suppress all early annihilations. 
In this modified version, we express the conditional expectation of the signed number of particles, given early branching events, as a sum of independent random variables plus an error term. 
We apply the Central Limit Theorem to this sum and extract a net monochromatic contribution from one of the populations with probability bounded away from zero.
Removing the conditioning with a conditional version of the Paley--Zygmund Inequality leads to the theorem.
Using a Central Limit Theorem for the conditional expectation, together with a Paley--Zygmund argument, is the method used in \cite[Section 5.2]{ahlberg2021fixate}.
Whereas that proof conditions on a random initial configuration, our initial configuration is deterministic, so we instead condition on randomness in early branching~events.

The proof of Theorem~\ref{Theorem: fluctuations almost surely}, which shows that the fluctuations occur infinitely often, is done by a decoupling argument, comparing the original process with independent processes started with disjoint initial configurations, along a rapidly increasing sequence of times. 
This argument is inspired by \cite[Section 5.3]{ahlberg2021fixate}, adapted to the Heaviside initial configuration and observations at $\mut+at^{1/4}$.

\begin{remark}
\label{Remark: assumption E}
    The asymptotic behavior of extremal particles in a single-type branching random walk is closely related to the properties of the offspring distribution.
    In the classical case, suitable exponential moment conditions ensure that the rightmost particle has an asymptotic linear speed \cite{durrett1979maxima}. 
    For heavier tails, it may grow at polynomial speed \cite{dyszewski2023maximum}, and assuming only polynomial tails on the offspring displacements gives exponential growth of the maximal particle \cite{durrett1983maxima}. 
    Lognormal tails give rise to the intermediate growth scale of the form $e^{c\sqrt t}$ for some $c>0$ \cite{bhattacharya2025branching}.
    In our two-type setting, assumption~\eqref{Eq: E} ensures that the probability of finding a blue particle to the right of $e^{D \sqrt t}$ tends to 0 as $t\to \infty$, see Lemma~\ref{Lemma: outer extremes}, which is needed to conclude that the event $|I_-(t)|>e^{D\sqrt t}$ has probability tending to 0.
    The corresponding statement for a red particle to the left of $-e^{D\sqrt t}$ follows analogously. 
    
    It is natural to ask to what extent the moment assumptions~\eqref{Eq: M} and \eqref{Eq: E} can be weakened. 
    In particular, it is unclear whether the log-squared exponential moment assumption  \eqref{Eq: E} is necessary for the global ordering result in Theorem~\ref{Theorem: tightness of I_- and I_+}. 
    To remove this assumption, it would suffice to establish Lemma~\ref{Lemma: outer extremes} under \eqref{Eq: M} alone.
\end{remark}

\subsection{Outline of paper} 
Section~\ref{Section: monochromatic BRW} develops the necessary results for the single-type version of our process, which play a key role in our proofs. 
In Section~\ref{Section: ABRW} we construct the two-type ABRW through a conservative coupling and derive moment estimates for the signed particle count. 
The results presented there are central for proving all three theorems.
Section~\ref{Section: Proof of I_t} proves the ordering result, Theorem~\ref{Theorem: tightness of I_- and I_+}.
Section~\ref{Section: Proof of Theorem 1} contains the proof of the main fluctuation result, Theorem~\ref{Theorem: lower bound P of fluctuations}, and Section~\ref{Section: Proof of Theorem 2} the proof of the almost-sure version, Theorem~\ref{Theorem: fluctuations almost surely}. 

\section{The monochromatic branching random walk}
\label{Section: monochromatic BRW}
As a first step in analyzing the ABRW, we consider the case of a nonnegative initial configuration, i.e.\ $\xi_x\geq 0$ for all $x\in \Z$, meaning that initially there are only red particles or empty sites.
Then, the process exhibits no annihilations and reduces to a single-type continuous time branching random walk on $\Z$ which we refer to as a \emph{monochromatic branching random walk} (BRW), since all particles have the same color. Of particular importance is the case of a single initial particle: we write $\mathcal{X}_x(t)=(X_{x,j}(t))_{j\in \Z}$ for the monochromatic BRW at time $t\geq 0$ started with a single particle at site $x\in \Z$, where $X_{x,j}(t)$ denotes the number of particles at site $j\in \Z$ at time $t$. 
By translation invariance, $X_{x,j}(t)$ has the same law as $X_{0,\,j-x}(t)$, and in particular
\begin{equation}
    \label{Eq: translation invariance in X}
    \E[X_{x,j}(t)]=\E[X_{0,j-x}(t)].
\end{equation}
Consequently, it suffices to study the properties of $\mathcal{X}_0(t)$. The process $(\mathcal{X}_0(t))_{t\geq 0}$ can be viewed as a continuous time multi-type branching process on $\Z$, see for example \cite[Chapter V.7]{athreya1972branching}, whose total number of particles $\lVert \mathcal{X}_0(t)\rVert :=\sum_{j\in \Z}X_{0,j}(t)$ evolves as a single-type continuous time Markov branching process in which each individual dies at unit rate and is replaced by $\sum_{x\in \Z}\varphi_{x}$ offspring \cite[Chapter~III]{athreya1972branching}, where $(\varphi_x)_{x\in \Z} \sim \Phi$. 
The finite expectation assumption~\eqref{Assumption Phi: supercrit} is known to imply that $\lVert \mathcal{X}_0(t)\rVert<\infty$, and thus, that $X_{0,j}(t)<\infty$ for all $t\geq0$ and $j\in \Z$. Furthermore, $\enlt \lVert\mathcal{X}_0(t)\rVert$ is known to be a mean one martingale \cite[Theorem III.7.1]{athreya1972branching} and hence $\E\left[\lVert \mathcal{X}_0(t)\rVert \right]=\elt$. That is, the total number of particles in $\mathcal{X}_0(t)$ grows exponentially fast at rate $\lambda$.

\begin{figure}[H]
    \centering    
    \includegraphics[width=0.5\linewidth]{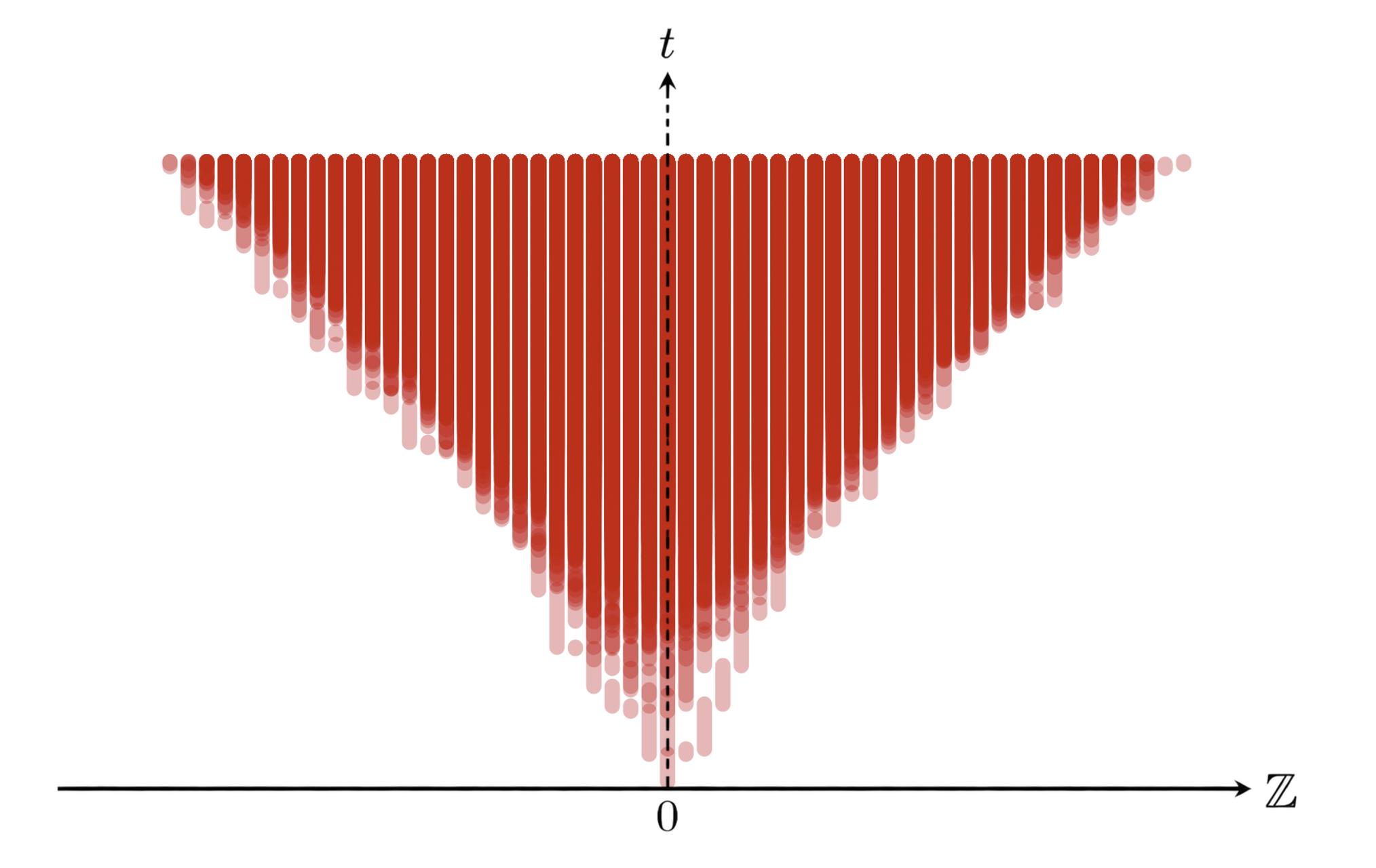}
    \caption{An illustration of the monochromatic branching random walk $\mathcal{X}_0(t)$ started with one particle at the origin.}
    \label{fig: X_0}
\end{figure}

The monochromatic process and its connection to the ABRW on the $d$-dimensional lattice were studied in \cite{ahlberg2021fixate}.
A central role in their analysis was the corresponding monochromatic process, which could be decomposed into independent translated copies of the process started from a single particle. 
Thus, part of their work was also concerned with the process $\mathcal{X}_0(t)$, which they analyzed using Fourier-analytic methods. 
We briefly recall some of their work in the one-dimensional setting. 

More precisely, they considered the "Fourier transforms" $\widehat{\mathcal{X}}_u(t)=\sum_{x\in \Z}e^{iux}X_{0,x}(t)$ and $\widehat{\mu}(u)=\sum_{x\in \Z}e^{iux}\E[\varphi_x]-1$, for $u\in (-\pi,\pi]$ (using the modification of the transforms to account for the death of particles as explained in \cite[Section 7]{ahlberg2021fixate}). 
These two transforms together give a family of martingales $M_u(t)=e^{-\widehat{\mu}(u)t}\widehat{\mathcal{X}}_u(t)$ indexed by $u\in (-\pi,\pi]$ \cite[Lemma 2.1]{ahlberg2021fixate}, which in particular, at $u=0$, reduces to $M_0(t)=e^{-\lambda t}\lVert \mathcal{X}_0(t)\rVert$ discussed above.
Second-moment estimates of the monochromatic BRW then rely on $L^2$-boundedness of these martingales. 

The consequence of the analysis above that will be needed in this paper is the following variance estimate, which follows as a special case of \cite[Proposition 3.1(ii)]{ahlberg2021fixate} when $p=d=1$, corresponding to one initial particle at each site of $\Z$.

\begin{proposition}
\label{Prop: Variance from [3]}
    Let $(Y_z(t))_{z\in \Z}$ denote the monochromatic BRW started with one particle at every site of $\Z$. Suppose that $\E[\triplenorm{\bphi}_2]<\infty$, $\E[\triplenorm{\bphi}_0^2]<\infty$, and $\E[\triplenorm{\bphi}_1^2]<\infty$. Then, there is a constant $C\in(0,\infty)$ such that, uniformly in $z\in \Z$,
\begin{equation*}
    \Var\left(\enlt Y_z(t)\right)=C\sum_{x\in \Z}e^{-2\lambda t}\E\left[X_{0,x}(t)^2\right]+O\!\left(t^{-1}\right)=\Theta\!\left(t^{-1/2}\right), \qquad \text{as }t\to \infty.
\end{equation*}
\end{proposition}
Key ingredients in the proof of the variance bound above are estimates of the \textit{normalized first moments} $\enlt \E[X_{0,x}(t)]$, see \cite[Proposition 2.4]{ahlberg2021fixate}, obtained using the Fourier-analytic methods described above. 
In this article, these objects will also prove to be very central and we will require a more precise analysis of these. 
For a site $j\in \Z$ and a time $t\geq 0 $ let
\begin{equation}
    \label{Eq: def p_j(t)}
    p_j(t):=\frac{\E[X_{0,j}(t)]}{\E[\lVert\mathcal{X}_0(t)\rVert]}=\enlt \E[X_{0,j}(t)].
\end{equation}
We interpret $p_j(t)$ as the proportion of the expected total number of particles that are expected to be at site $j$ at time $t$ in the process $\mathcal{X}_0(t)$. Consequently, $p_j(t)\geq 0$ for all $j\in \Z$ and $t\geq 0$. Furthermore, since $\E\left[\lVert\mathcal{X}_0(t)\rVert\right]=\elt$, we have $\sum_{j\in \Z}p_j(t)=1$.

The rest of this section will be concerned with proving the following asymptotic result for the functions $p_j(t)$ and deriving some of its consequences. 

\begin{proposition}
\label{Prop: asymptotic expression for p_j}
    Suppose that $\E[\triplenorm{\bphi}_3]<\infty$ and let $\sigma^2:=\E[\triplenorm{\bphi}_2]\in(0,\infty)$. 
    Define the function $p_j(t)$ as in \eqref{Eq: def p_j(t)}. 
    Then, there exist $C\in(0,\infty)$ and $T<\infty$ such that, uniformly in $j\in \Z$,
    \begin{equation}
    \label{Eq: asymptotic expression for p_j}
        \left|p_j(t)-\frac{1}{\sqrt{2\pi\sigma^2 t}}e^{-(j-\mut)^2/(2\sigma^2 t)}\right|
        \leq \frac{C}{t}, \qquad \text{for all }t\geq T.
    \end{equation}
\end{proposition}

\subsection{A Many-to-One Formula and the Local Central Limit Theorem} 
\label{Subsection: many-to-one and LCLT}
We start by showing that $p_j(t)$ can be viewed as the probability that a continuous time random walk on $\Z$ will be at site $j$ at time $t$. This connection is shown in a "Many-to-One Formula" below. As stated, it should be interpreted as a one-time marginal identity and does not assert the correspondence between the genealogy of the monochromatic BRW and the whole trajectory of the random walk. The former will suffice for our use and is provided by a short proof. For more details about the latter, we refer the reader to e.g.\ \cite{harris2011many, hardy2006spine}.

Let $(S_t)_{t\geq 0}$ be the continuous time random walk on $\Z$, started at the origin, which jumps from $x\in \Z$ to $y\in \Z$ at the ring of a Poisson clock with rate $\E[\varphi_{y-x}]$, where $(\varphi_x)_{x\in \Z}\sim \Phi$. 
Equivalently, let $S_t$ admit the compound Poisson representation $S_t=\sum_{i=1}^{N_t}J_i$, where $N_t$ is a Poisson process with rate $\lambda+1$, and $J_1,J_2,\dots$ are i.i.d.\ random variables, independent of $(N_t)_{t\geq 0}$, with distribution $\P(J=x)=\E[\varphi_x]/(\lambda+1)$, $x\in \Z$.
In particular, $\E[S_t]=\mut$ and $\Var(S_t)=\sigma^2 t$.
More generally, for every $r\geq 1$, the condition $\E[\triplenorm{\bphi}_r]<\infty$ implies that $\E[|S_t|^r]<\infty$ for all $t\geq 0$.
To relate $S_t$ to the normalized first moments $p_j(t)$, observe that $(\P(S_t=j))_{j\in \Z}$ satisfies the forward Kolmogorov equation, that is
\begin{equation}
    \label{Eq: Forward kolmogorov for S_t}
    \frac{d}{d t}\P(S_t=j)= \sum_{i\in \Z}\P(S_t=i)\E[\varphi_{j-i}]-(\lambda+1)\P(S_t=j),\quad \text{with } \P(S_0=j)=\1_{\{j=0\}},
\end{equation}
for $j\in \Z$. We show that the probability distribution of $S_t$ coincides with $p_j(t)$.

\begin{lemma}[A Many-to-One Formula]
    \label{Lemma: Many-to-one}
    For each $j\in \Z$ and $t\geq 0$,
    \begin{equation*}
        p_j(t)=\P(S_t=j).
    \end{equation*}
\end{lemma}
\begin{proof}
    We first show that $p_j(t)$ satisfies \eqref{Eq: Forward kolmogorov for S_t}. Fix $j\in \Z$ and let $\mathcal{F}_t$ be the natural filtration of $\mathcal{X}_0(t)=(X_{0,i}(t))_{i\in \Z}$. Then, by the Markov property
    \[
    \E\big[X_{0,j}(t+\Delta t)-X_{0,j}(t)\mid \mathcal{F}_t\big]=\Delta t\left(\sum_{i\neq j}X_{0,i}(t)\E[\varphi_{j-i}]+X_{0,j}(t)(\E[\varphi_0]-1)\right)+o(\Delta t),
    \]
    because more than one jump during $\Delta t$ has probability $o(\Delta t)$.
    Taking expectation and then the limit as $\Delta t \to 0$ yield
    \[
    \frac{d}{dt}\E[X_{0,j}(t)]=\sum_{i\in \Z}\E[X_{0,i}(t)]\E[\varphi_{j-i}]-\E[X_{0,j}(t)].
    \]
    By \eqref{Eq: def p_j(t)} and the product rule,
    \begin{equation*}
        \frac{d}{dt} p_j(t)=\sum_{i\in \Z}p_i(t)\E[\varphi_{j-i}]-(\lambda +1)p_j(t),\quad \text{with }p_j(0)=\E[X_{0,j}(0)]=\1_{\{j=0\}}.
    \end{equation*}
    Thus, $p_j(t)$ is a solution to the forward Kolmogorov equation~\eqref{Eq: Forward kolmogorov for S_t}. 
    To show uniqueness, and thus conclude equality $p_j(t)=\P(S_t=j)$, we let $u_j(t):=p_j(t)-\P(S_t=j)$, $j\in \Z$, and put
    $u(t):=\sum_{j\in \Z}u_j(t)^2\in [0,\infty)$ with $u(0)=0$. 
    Differentiating, and using the inequality $2xy\leq x^2+y^2$, 
    \begin{align*}
    \frac{d}{dt}u(t)
    &=2\sum_{i,j\in \Z}u_i(t)u_j(t)\E[\varphi_{j- i}]-2(\lambda+1)\sum_{j\in \Z}u_j(t)^2\\
    &\leq\sum_{i,j\in \Z}\big(u_i(t)^2+u_j(t)^2\big)\E[\varphi_{j- i}]
    -2(\lambda+1)\sum_{j\in \Z}u_j(t)^2\\
    &=0.
    \end{align*}
    Thus, $u(t)$ is non-increasing. But $u(0)=0$ and $u(t)\geq 0$, so $u(t)=0$ for all $t\geq 0$. Therefore, $p_j(t)=\P(S_t=j)$ for all $j$ and $t$, as required.
\end{proof}

By Lemma~\ref{Lemma: Many-to-one}, properties of $p_j(t)$ can be obtained by studying $S_t$. We want an asymptotic expression for $p_j(t)$, which corresponds to a Local Central Limit Theorem for $S_t$, i.e.\ the asymptotic probability of the walk being at site $j\in \Z$. We obtain this by adapting such a theorem for discrete time random walks from Lawler and Limic \cite[p.\ 26]{lawler2010random} to continuous time, using the same idea as in the proof of their Theorem~2.1.3. To this end, define the Gaussian function, centered at zero,
\begin{equation}
\label{Eq: def bar p_y}    
    g_y(s):=\frac{1}{\sqrt{2 \pi \sigma^2 s}}e^{-y^2/(2\sigma^2 s)} \quad \text{for all }y\in \R \text{ and }s\in (0,\infty),
\end{equation}
holding $\sigma^2\in(0,\infty)$ fixed. The discrete-time result is stated below.

\begin{lemma}
\label{Lemma: discrete time LCLT}
    Suppose that $\bar p$ is a probability distribution which generates an aperiodic, irreducible discrete time random walk $\bar S_n=\sum_{i=1}^nX_i$ on $\Z$, started at the origin, such that $X_1,X_2,\dots$ are i.i.d.\ with law $\bar p$. Assume that $\bar p$ has mean $\mu\in \R$, variance $\sigma^2<\infty$, as well as a finite third moment. Then, there exists a constant $c\in(0,\infty)$ such that for all $x\in \Z$,
    \begin{equation*}  
    |\P\left(\bar S_n=x\right)-g_{x-\mu n}(n)|\leq \frac{c}{n}.
    \end{equation*}    
\end{lemma}

Now, we prove the desired asymptotic expression for $p_j(t)$.

\subsection{Proof of Proposition~\ref{Prop: asymptotic expression for p_j}}
By Lemma~\ref{Lemma: Many-to-one}, $p_j(t)=\P(S_t=j)$ for each $j\in \Z$ and $t\geq 0$. 
The walk $S_t$ viewed at integer times, $S_n$ for $n=0,1,2,\dots$, is the discrete time random walk with increment distribution $\bar p_j=\P(S_1=j)$ for $j\in \Z$. $\bar p=(\bar p_j)_{j\in \Z}$ has a mean $\mu\in \R$, variance $\sigma^2<\infty$, and a finite third moment, by the assumption $\E[\triplenorm{\bphi}_3]<\infty$. 
Moreover, the irreducibility assumption on $\Phi$ implies that $S_n$ is irreducible, and it is aperiodic because $\P(S_1=0)>0$. 
Hence, Lemma~\ref{Lemma: discrete time LCLT} gives \eqref{Eq: asymptotic expression for p_j}, uniformly in $j$, at integer times. 
    
Now, let $t=n+r$, where $n$ is an integer and $r\in (0,1)$. First we condition on the state at time $r$, and use the Markov property to write
\begin{align*}
    \P(S_{t}=j)
    &=\sum_{y\in \Z}\P(S_{n+r}=j\mid S_r=y)\P(S_r=y) \\
    &=\sum_{y\in \Z}\P(S_n=j-y)\P(S_r=y).
\end{align*}
Then, Lemma~\ref{Lemma: discrete time LCLT} gives $\P(S_n=j-y)=g_{j-y-\mu n}(n)+O(n^{-1})$, uniformly in $j$, and so we obtain
\begin{align*}
    \P(S_{t}=j)&=\sum_{y\in \Z} g_{j-y-\mu n}(n) \P(S_r=y)+O\!\left(n^{-1}\right)\\
    &=\E\left[g_{j-\mu n-S_r}(n)\right] +O\!\left(n^{-1}\right),
\end{align*}
uniformly in $j$. Decompose $S_r$ into $S_r=\mu r+\tilde S_r$ where $\mu r$ is the deterministic drift and $\tilde S_r$ is the centered random walk with 
\begin{equation}
    \label{Eq: centered CTRW}
\E[\tilde S_r]=0, \quad \text{and} \quad \E[\tilde S_r^2]=\sigma^2r.
\end{equation}
Taylor-expanding $g_{j-\mu n-S_r}(n)=g_{j-\mut-\tilde S_r}(n)$ around $j-\mut$ gives
\[
g_{j-\mut -\tilde S_r}(n)=g_{j-\mut}(n)-\tilde S_r \left.\frac{\partial}{\partial x}g_x(n)\right|_{x=j-\mu t}+O\!\left(\tilde S_r^2 \sup_{x\in \Z}\left|\frac{\partial^2}{\partial x^2}g_x(n)\right|\right).
\]
Taking expectation and using \eqref{Eq: centered CTRW},
\[
\E[g_{j-\mu n-S_r}(n)]=g_{j-\mut}(n) +O\!\left(\sup_{x\in \Z}\left|\frac{\partial^2}{\partial x^2}g_x(n)\right|\right).
\]
A direct computation shows that $\sup_{x\in \Z}\left|\frac{\partial^2}{\partial x^2}g_x(n)\right|=O(n^{-3/2})$, and therefore 
\[
\P(S_t=j)=g_{j-\mut}(n)+O\!\left(n^{-1}\right),\quad \text{uniformly in } j.
\]
The Mean Value Theorem applied to the function $s\mapsto g_j(s)$ gives $\sup_{j\in \Z}|g_j(n)-g_j(t)|= O(n^{-3/2})$ and since $n\geq t-1$, we have $O(n^{-1})=O(t^{-1})$. 
We conclude that $\P(S_t=j)=g_{j-\mut}(t)+O(t^{-1})$, which by \eqref{Eq: def bar p_y} is the correct asymptotic expression in \eqref{Eq: asymptotic expression for p_j}. We conclude the proof of Proposition~\ref{Prop: asymptotic expression for p_j}.
\qed

\subsection{Consequences of the asymptotic expression for the normalized first moments}\label{Subsection: conseq of asymp expr p_j}
Some immediate consequences of Proposition~\ref{Prop: asymptotic expression for p_j} are the following comparison estimates between the functions $p_{\mut+j}(t)$ and $p_{\mut}(t)$ when $|j|$ is bounded by a constant times $\sqrt t$.
\begin{corollary}
\label{Cor: crude comparison estimates p_j, p_-j and p_0}
Suppose that $\E[\triplenorm{\bphi}_3]<\infty$. The following asymptotic properties hold as $t\to \infty$.
    \begin{enumerate}[(i)]
        \item There exist $C>0$ and $T<\infty$ such that, for all $t\geq T$,
        \[
        \sup_{j\in \Z}|p_{\mut+j}(t)-p_{\mut-j}(t)|\leq \frac{C}{t};
        \]
        \item There exist $C>0$ and $T<\infty$ such that, for all $t\geq T$,
        \[
        \left|p_{\mut}(t)-\frac{1}{\sqrt{2 \pi\sigma^2}}t^{-1/2}\right|\leq \frac{C}{t};
        \]
        \item For every $\varepsilon>0$ there exist $\delta=\delta(\varepsilon)>0$ and $T=T(\varepsilon)<\infty$ such that, for all $t\geq T$ and all $j\in \Z$ with $|j|\leq \delta \sqrt t$, 
        \[
        \left|\frac{p_{\mut+j}(t)}{p_{\mut}(t)}-1\right|<\varepsilon;
        \]
        \item There exist $C>0$ and $T<\infty$ such that, for all $t\geq T$, 
        \[
        p_{\mut+j}(t)\leq Ct^{-1/2};
        \]
        
        \item For every $\delta>0$, there exist constants $c(\delta)>0$ and $T=T(\delta)<\infty$ such that for all $t\geq T$ and $j\in \Z$ with $|j|\leq \delta\sqrt t$,
        \[
        p_{\mut+j}(t)\geq ct^{-1/2}.
        \]
    \end{enumerate}
\end{corollary}
\begin{proof}
    (i) and (ii) follow immediately from Proposition~\ref{Prop: asymptotic expression for p_j} and the fact that $g_{y}(t)=g_{-y}(t)$ for all $y\in \Z$.
    For (iii), fix $\varepsilon>0$. By Proposition~\ref{Prop: asymptotic expression for p_j} and part (ii) there exist $K<\infty$ and $T_0<\infty$ such that, for all $t\geq T_0$ and all $j\in \Z$, $|p_{\mut+j}(t)/p_{\mut}(t)-e^{-j^2/(2\sigma^2 t)}|\leq Kt^{-1/2}$. Choose $\delta>0$ so that $\delta^2/\sigma^2 <\varepsilon$. Then, whenever $|j|\leq \delta \sqrt t$, we have $|e^{-j^2/(2\sigma^2 t)}-1|\leq \delta^2/2\sigma^2< \varepsilon/2$, where we have used the inequality $1-e^{-x}\leq x$ for $x\geq 0$. Now, choose $T\ge T_0$ so that $Kt^{-1/2}<\varepsilon/2$ for all $t\ge T$. Therefore, for all $t\geq T$,
    \[
    \left|\frac{p_{\mut+j}(t)}{p_{\mut}(t)}-1\right|\leq \left|\frac{p_{\mut+j}(t)}{p_{\mut}(t)}-e^{-j^2/(2\sigma^2 t)}\right|+\left|e^{-j^2/(2\sigma^2 t)}-1\right|<\varepsilon/2+\varepsilon/2=\varepsilon,
    \]
    whenever $|j|\leq \delta \sqrt t$.
    For (iv) and (v), fix $\delta>0$. By Proposition~\ref{Prop: asymptotic expression for p_j}, $p_{\mut+j}(t)=g_{j}(t)+O(t^{-1})$, uniformly in $j\in \Z$, where 
    \[
    e^{-\delta^2/(2\sigma^2)}\leq \sqrt{2\pi \sigma^2 t}\cdot g_j(t)=e^{-j^2/(2\sigma^2 t)}\leq 1,
    \]
    whenever $|j|\leq \delta\sqrt t$. Thus, since $O(t^{-1})=o(t^{-1/2})$, there exists $T=T(\delta)<\infty$ such that for all $t\geq T$ and $|j|\leq \delta\sqrt t$,
    \[
    \frac{1}{2\sqrt{2\pi \sigma^2}}e^{-\delta^2/(2\sigma^2)}\cdot t^{-1/2}\leq p_{\mut+j}(t)\leq  \frac{2}{\sqrt{2\pi\sigma^2}}\cdot t^{-1/2},
    \]
    the upper bound holding uniformly for all $j\in \Z$.
\end{proof}

We will also need some more technical properties when we shift $p_j(t)$ with a bounded amount $s$ in time and when $j$ is allowed to be proportional to $\sqrt t$. 
This, however, changes the lower estimates, as shown already in Corollary~\ref{Cor: crude comparison estimates p_j, p_-j and p_0} (v), since the exponential term in \eqref{Eq: asymptotic expression for p_j} creates exponential decay for large $|j|$, leading to $p_{\mut+j}(t)$ being potentially much smaller than $p_{\mut}(t)$. 
In the following lemma, we show that we can choose $\delta$ so that $p_{\mut+j}(t-s)$ is arbitrarily close to $p_{\mut}(t)$ for $|j|\leq \delta \sqrt t$. 
\begin{lemma}
\label{Lemma: factor out p_0 from sum_x m_x p_j+x(t-s)}
    Suppose that $\E[\triplenorm{\bphi}_3]<\infty$. For every $\varepsilon>0$, there exist $\delta=\delta(\varepsilon)>0$ and $T=T(\varepsilon)>1$ such that for all $t\geq T$, $s\in [0,1]$, and $|j|\leq \delta \sqrt t$,
    \begin{enumerate}[(i)]
        \item $(1-\varepsilon)p_{\mut}(t)\leq p_{\mut+j}(t-s)\leq (1+\varepsilon)p_{\mut}(t)$;
        \item $(1-\varepsilon)(\lambda+1)p_{\mut}(t)\leq \sum_{x\in \Z}\E[\varphi_x]p_{\mut+j+x}(t-s)\leq (1+\varepsilon)(\lambda+1)p_{\mut}(t).$
    \end{enumerate}
\end{lemma}
\begin{proof}
    Fix $\varepsilon>0$. We claim that for all $R>0$ there exist $\delta=\delta(\varepsilon)>0$ and $T=T(\varepsilon,R)>1$ such that for all $t\geq T$,
    \begin{equation}
    \label{Eq: p_j+x and p_0 arb close}
    1-\frac{\varepsilon}{3} \leq \frac{p_{\mut+j+x}(t-s)}{p_{\mut}(t)}\leq 1+\frac{\varepsilon}{3}, \quad \text{for all }s\in [0,1], |j|\leq \delta \sqrt t, \text{ and }|x|\leq R,
    \end{equation}
    which immediately gives (i) by letting $x=0$.
    Indeed, by Proposition~\ref{Prop: asymptotic expression for p_j} and Corollary~\ref{Cor: crude comparison estimates p_j, p_-j and p_0} (ii), we have for any fixed $s>0$,
    \begin{equation}
        \label{Eq: p_nt+j+x divided by p_nt}
    \frac{p_{\mut+j+x}(t-s)}{p_{\mut}(t)}=\frac{1}{\sqrt{1-s/t}}\exp\left(-\frac{(j+x)^2}{2\sigma^2 (t-s)}\right)+O\!\left(t^{-1/2}\right),
    \end{equation}
    uniformly in $j$ and $x$.
    The upper bound in \eqref{Eq: p_j+x and p_0 arb close} follows from this expression because $(1-s/t)^{-1/2}\leq (1-1/t)^{-1/2}\to1$ for $t>1$ and $s\in [0,1]$, the exponential factor is at most 1, and the error is $O(t^{-1/2})$. For the lower bound, we have $(1-s/t)^{-1/2}\geq 1$ for all $t>1$ and furthermore, for $s\in [0,1]$, $|j|\leq \delta \sqrt t$, and $|x|\leq R$, we see that
    \begin{equation}
        \label{Eq: convergence of inside exp}
    \frac{(j+x)^2}{2\sigma^2 (t-s)}\leq \frac{(\delta \sqrt t+R)^2}{2\sigma^2 (t-1)}\to \frac{\delta^2}{2\sigma^2} \quad \text{as }t\to \infty.
    \end{equation}
    Choose $\delta>0$ small so that $e^{-\delta^2/2\sigma^2}\geq 1-\varepsilon/6$. Then, increasing $T$ if necessary, \eqref{Eq: convergence of inside exp} implies that $e^{-(j+x)^2/2\sigma^2 (t-s)}\geq 1-\varepsilon/6$ for all $t\geq T$, $s\in [0,1]$, $|j|\leq \delta \sqrt t$, and $|x|\leq R$. Possibly increasing $T$ once more so that the error $O(t^{-1/2})$ contributes at most $\varepsilon/6$ gives the lower bound in \eqref{Eq: p_j+x and p_0 arb close}. 

    Now, we prove the bounds in part (ii) of the lemma. Choose $R>0$ such that $\sum_{|x|>R}\E[\varphi_x]\leq \varepsilon(\lambda+1)/6$. For the lower bound, \eqref{Eq: p_j+x and p_0 arb close} and the choice of $R$ give
    \begin{align*}        
    \sum_{x\in \Z}\E[\varphi_x]p_{\mut+j+x}(t-s)
    &\geq \sum_{|x|\leq R}\E[\varphi_x]p_{\mut+j+x}(t-s)\\
    &\geq \left(1-\frac{\varepsilon}{3}\right)p_{\mut}(t)\sum_{|x|\leq R}\E[\varphi_x] \\
    &\geq \left(1-\frac{\varepsilon}{3}\right)p_{\mut}(t)\left(1-\frac{\varepsilon}{6}\right)(\lambda+1)\\
    &\geq (1-\varepsilon)(\lambda+1)p_{\mut}(t),
    \end{align*}
    for all $t\geq T$, whenever $s\in [0,1]$ and $|j|\leq \delta \sqrt t$. For the upper bound, we split the sum into $|x|\leq R$ and $|x|>R$. The finite part is bounded by 
    \[
    \sum_{|x|\leq R}\E[\varphi_x]p_{\mut+j+x}(t-s)\leq \left(1+\frac{\varepsilon}{3}\right)(\lambda+1)p_{\mut}(t),
    \]
    again by \eqref{Eq: p_j+x and p_0 arb close}. For the tail, first observe that \eqref{Eq: p_nt+j+x divided by p_nt} implies that, uniformly in $j\in \Z$ and for fixed $s>0$,
    \[
    \frac{p_{\mut+j}(t-s)}{p_{\mut}(t)}\leq 1+o(1)+O\!\left(t^{-1/2}\right)\leq 2, 
    \]
    for all $t\geq T$, after increasing $T$ if necessary. Thus, we can bound the tail of the sum by
    \[
    \sum_{|x|>R}\E[\varphi_x]p_{\mut+j+x}(t-s)\leq 2p_{\mut}(t)\sum_{|x|>R}\E[\varphi_x]\leq \frac{\varepsilon}{3}(\lambda +1)p_{\mut}(t),
    \]
    for all $t\geq T$. Combining these two bounds gives, for all $t\ge T$ and $s\in [0,1]$,
    \[
    \sum_{x\in \Z}\E[\varphi_x]p_{\mut+j+x}(t-s)\leq \left(1+\frac{2\varepsilon}{3}\right)(\lambda+1)p_{\mut}(t)\leq (1+\varepsilon)(\lambda+1)p_{\mut}(t),
    \]
    whenever $|j|\leq \delta \sqrt t$, which proves the lemma. 
\end{proof}

\subsection{A finiteness estimate for half-line initial configurations}
We end this section with a finiteness estimate for the monochromatic BRW started with a half-line initial configuration.
Generally, the spread of particles in a monochromatic BRW is closely related to the tails of the offspring displacements, as reflected for example in Lemma~\ref{Lemma: Many-to-one}.
Moment conditions on $\Phi$ can therefore be used to control how far the particles spread over time. 
The following result, Lemma~\ref{Lemma: finitely many crossing to other side monochromatic}, shows that, under a finite first moment condition, only finitely many particles reach beyond a fixed position during a finite time interval. 
In a later section, Lemma~\ref{Lemma: outer extremes} provides a quantitative bound on the spatial spread under a stronger moment condition. 

Recall that if a particle branches at site $z\in \Z$ at some time $\tau\geq 0$, it is replaced by $\varphi_x$ offspring at site $z+x$, for $x\in \Z$. 
We say such an offspring is \emph{born} at site $z+x$ at time $\tau$. 
A particle is called a \emph{descendant} of another particle if it can be traced back to that particle through a finite sequence of branching events. 
\begin{lemma}
\label{Lemma: finitely many crossing to other side monochromatic}
     Suppose that $\E[\triplenorm{\bphi}_1]<\infty$ and fix a time $T<\infty$. In the monochromatic BRW started with one particle at each site in $[0,\infty)$, the total number of descendants born at sites in $(-\infty,0]$ during times in $[0,T]$ is finite almost surely.
\end{lemma}
\begin{proof}
    Fix $T<\infty$. 
    For $x\geq 0$, let $D_x(t)$ denote the cumulative number of descendants of the initial particle at site $x$ that are born at a site in $(-\infty,0]$ during the time interval $[0,t]$, and let $D(t):=\sum_{x\geq0}D_x(t)$. It is enough to show that $\E[D(T)]<\infty$ since $D(T)$ is nonnegative integer-valued. 

    If a descendant of $x$, located at position $y\in \Z$, branches at some time $t$ in $[0,T]$, then $D_x(t)$ changes as $\Delta D_x(t)=\sum_{z\leq -y}\varphi_z$.
    This happens at rate $1$, so taking expectation, we have the derivative
    \[
    \frac{d}{dt} \E[{D_x(t)}]=\sum_{y\in \Z}\E[X_{x,y}(t)]\sum_{z\leq -y}\E[\varphi_z],
    \]
    which integrated over the time interval $[0,T]$ gives the expression
    \[\E[D_x(T)]=\int_0^T\sum_{y\in \Z}\E[X_{x,y}(s)]\sum_{z\leq -y}\E[\varphi_z]ds.
    \]
    Using \eqref{Eq: translation invariance in X} and Lemma~\ref{Lemma: Many-to-one}, $\E[X_{x,y}(s)]=e^{\lambda s}\P(S_s=y-x)$, so summing over all initial particles, and using Tonelli's Theorem, 
    \begin{align*}
        \E[D(T)]
        &=\int_{0}^T e^{\lambda s}\sum_{x\geq 0}\sum_{y\in \Z}\P(S_s=y-x)\sum_{z\leq -y}\E[\varphi_{z}]ds\\
        &=\int_0^Te^{\lambda s} \sum_{k\in \Z}\P(S_s=k)\sum_{x\geq 0}\sum_{z\leq -k-x}\E[\varphi_z]ds,
    \end{align*}
    by the change of variables $k=y-x$. The inner double sum can be bounded above as follows, using Tonelli's Theorem again,
    \begin{align*}
        \sum_{x\geq0}\sum_{z\leq -k-x}\E[\varphi_z]
        &=\sum_{z\in \Z}\sum_{x\in \Z}\E[\varphi_z]\1_{\{0\leq x\leq -k-z\}}\\
        &=\sum_{z\in \Z}\E[\varphi_z](-k-z+1)_+\\
        &\leq (|k|+1)(\lambda+1)+\sum_{z\in \Z}|z|\E[\varphi_z].
    \end{align*}
    Since $\E[\triplenorm{\bphi}_1]=\sum_{z\in \Z}|z|\E[\varphi_z]<\infty$, we have $\E[|S_s|]<\infty$ for $s\in [0,T]$. Hence,
    \[
    \E[D(T)]\leq \int_0^T e^{\lambda s}\Big((\lambda+1)\left(\E[|S_s|]+1\right)+\E[\triplenorm{\bphi}_1]\Big)ds<\infty,
    \]
    and so $D(T)<\infty$ almost surely.
\end{proof}

By translation invariance, Lemma~\ref{Lemma: finitely many crossing to other side monochromatic} remains valid if the half-lines $[0,\infty)$ and $(-\infty,0]$ are replaced by $[b,\infty)$ and $(-\infty,b]$, respectively, for any $b\in\mathbb Z$. 
The analogous statement with left and right interchanged also holds: the number of descendants born in $[b,\infty)$ during any finite time interval is almost surely finite in the monochromatic BRW started with one particle at each site in $(-\infty,b]$.

\section{The two-type annihilating branching random walk}
\label{Section: ABRW}
In this section, we show the technical tools necessary to describe and study the annihilating process as described in Section~\ref{Section: Introduction}.
This includes a detailed construction of the process via a conservative coupling involving purple particles. 
In addition, we establish some moment bounds on the ABRW and verify that the process is well-defined for ordered infinite initial configurations.

\subsection{Detailed construction and conservative coupling}
\label{Subsection: conservative coupling}
As mentioned in Section~\ref{Section: Introduction}, we encode the presence of a red particle by $+1$, and a blue particle by $-1$. For a configuration $\bxi=(\xi_{x})_{x\in \Z}\in \Z^{\Z}$, we, thus, interpret $\xi_x$ as the number of red particles, if $\xi_x>0$, or blue particles, if $\xi_x<0$, at site $x$. A configuration is \emph{ordered} if $\sup\{x:\xi_x<0\}<\inf\{x:\xi_x>0\}$, i.e.\ the rightmost blue particle lies to the left of the leftmost red particle, after possibly interchanging the colors.

We write $\mathcal{Z}(t,\bxi)=(Z_x(t,\bxi))_{x\in \Z}$ for the ABRW at time $t\geq 0$ started with configuration $\bxi$, where $Z_x(t,\bxi)$ denotes the signed number of particles located at site $x\in \Z$ at time $t$, positive in case of red and negative in case of blue. We only consider ordered initial configurations taking values in $\{-1,0,1\}^{\Z}$, i.e.\ with at most one initial particle per site. Recall that an ABRW started with a nonnegative initial configuration reduces to a monochromatic BRW, studied in Section~\ref{Section: monochromatic BRW}.

Further, we shall use a \emph{conservative coupling} of the annihilating process, introduced in \cite{ahlberg2019competition}. In this conservative version of the process, red and blue particles branch exactly as in the original model, but when a red and a blue particle meet at some site they do not annihilate each other. Instead, they merge into a purple particle.
\begin{center}
    \redball\ + \blueball\ = \purpleball
\end{center}
Each purple particle continues to branch independently and according to the same offspring distribution as red and blue particles, and the purple particles do not interact with any other particles.
We let $R_x(t)$, $B_x(t)$, and $P_x(t)$ denote the number of red, blue, and purple particles at site $x$ at time $t\geq 0$, respectively, and write $\mathcal{R}(t)=(R_x(t))_{x\in \Z}$, $\mathcal{B}(t)=(B_x(t))_{x\in \Z}$, and $\mathcal{P}(t)=(P_x(t))_{x\in \Z}$ for the corresponding configurations. Then, the original process can be recovered by ignoring the purple particles as 
\begin{equation}
\label{Eq: conservative coupling}
    \mathcal{Z}(t,\bxi)=\mathcal{R}(t)-\mathcal{B}(t)=\mathcal{R}(t)+\mathcal{P}(t)-(\mathcal{B}(t)+\mathcal{P}(t))
\end{equation} 
With the notation $x_+:=\max\{0,x\}$ and $x_-:=\max\{0,-x\}$, extended componentwise to vectors, we conclude that $\mathcal{R}(t)+\mathcal{P}(t)$ and $\mathcal{B}(t)+\mathcal{P}(t)$ have the same law as the monochromatic BRWs started with $\bxi_+$ and $\bxi_-$, respectively. Note that the processes $\mathcal{R}(t)+\mathcal{P}(t)$ and $\mathcal{B}(t)+\mathcal{P}(t)$ are not independent since they share the purple particles $\mathcal{P}(t)$.

To realize any ABRW, along with its conservative version, on a common probability space, we use the labeled construction from \cite[Section 4.1]{ahlberg2021fixate}. Each particle gets a unique label in the following way: the initial particle at site $x\in \Z$ (if any) gets label $(x)$, and if a particle has label $(x, i_1,\dots, i_m)$ then its offspring are assigned labels $(x,i_1,\dots, i_m,i)$ for $i=1,2,\dots$ in some fixed order. If a label $\ell=(x,i_1,\dots, i_n)$ can be obtained by concatenating two labels $\ell_1=(x,i_1,\dots, i_m)$ and $\ell_2=(i_{m+1},\dots, i_n)$, we say that $\ell$ is a \emph{descendant} of $\ell_1$, and we extend the notion of a descendant to the corresponding particles, which is justified since each particle has a unique label. 

Each possible label is equipped with an independent $\Exp(1)$-distributed lifetime, as well as an independent $\Phi$-distributed branching rule. Then, the process is defined by letting each particle live for the prescribed lifetime and branch according to the branching rule. Unused labels are simply ignored. When a particle annihilates another, and there are several opposite-colored particles at that site to choose from, we choose among them according to the lexicographic order of labels. In the conservative process, when a red and a blue particle merge, the resulting purple particle inherits both labels, one from the red and one from the blue, along with the residual lifetime and branching rule of the particle that was already present at the site, i.e.\ the "oldest" particle. The two labels are then evolved according to the rules above when the purple particle branches. 

Thus, once the lifetimes, branching rules, and the initial configuration of particles are fixed, any ABRW along with its conservative version is a deterministic function of these. 
Many times, we will compare ABRWs started with different initial configurations. For this, we assume that the lifetimes are independent of the initial configuration, which yields a coupling $\{\mathcal{Z}(t,\bxi):\bxi\in \{-1,0,1\}^{\Z}\}$ of the processes for all initial configurations.

\subsection{Well-posedness} Below, we show that the ABRW started with any ordered initial configuration is a well-defined process. Lemma~\ref{Lemma: finitely many crossing to other side monochromatic} is the central reason for this, which implies that only finitely many annihilations occur in finite time. 
\begin{lemma}
\label{Lemma: well-defined}
    Suppose that $\E[\triplenorm{\bphi}_1]<\infty$ and let $\bxi\in \{-1,0,1\}^{\Z}$ be an ordered configuration. 
    For every $T<\infty$, only finitely many annihilations occur during $[0,T]$ in the ABRW started with $\bxi$, almost surely.
    Consequently, $\mathcal{Z}(t,\bxi)$ is well-defined as the almost sure limit of processes started from finite truncations of $\bxi$.
\end{lemma}
\begin{proof}
Let $R=\{x\in \Z:\xi_x=1\}$ and $B=\{x\in \Z:\xi_x=-1\}$. 
Note that if $R=\emptyset$ or $B=\emptyset$, there is nothing to prove. 
Thus, we may assume that $R\neq\emptyset$ and $B\neq \emptyset$. Since $\bxi$ is ordered, there is an interface $b\in \R$ between blue and red such that $R\subseteq[b,\infty)$ and $B\subseteq(-\infty,b]$ (renaming red and blue if necessary). 
Consider the conservative coupling \eqref{Eq: conservative coupling}, where $\mathcal{R}(t)+\mathcal{P}(t)$ and  $\mathcal{B}(t)+\mathcal{P}(t)$ have the same laws as the monochromatic BRWs started with one particle at each site in $R$ and $B$, respectively.

Suppose that an annihilation occurs at a site $z\in \Z$ at some time in $[0,T]$. If $z\leq b$, then the red particle involved in the annihilation must be a descendant of an initial particle at a site in $[b,\infty)$ that was born at a site in $(-\infty,b]$ during $[0,T]$. If instead $z\geq b$, then the blue particle must be a descendant of an initial particle at a site in $(-\infty,b]$ that was born in $[b,\infty)$ during $[0,T]$. A particle can only be involved in at most one annihilation. Thus, the number of annihilations during $[0,T]$ is bounded by the number of descendants from initial particles at sites in $[b,\infty)$ and $(-\infty,b]$ that are born at sites in $(-\infty,b]$ and $[b,\infty)$, respectively, during $[0,T]$. This is finite by Lemma~\ref{Lemma: finitely many crossing to other side monochromatic}.

The monochromatic BRWs $\mathcal{R}(t)+\mathcal{P}(t)$ and $\mathcal{B}(t)+\mathcal{P}(t)$ can be obtained as monotone limits of processes started with finite initial configurations. 
Together with the fact that only finitely many annihilations occur during $[0,T]$, this implies that the ABRW is well-defined and that its limit construction does not depend on how the initial configuration is truncated.
\end{proof}

Note that the fact that $\bxi$ is ordered is central in the above argument. Otherwise, we might have infinitely many annihilations in finite time. We note that this can also be considered and such ABRWs can also be defined, see \cite[Section 4.4]{ahlberg2021fixate}.

\subsection{Moment estimates}
Here, we estimate the first moment of our main ABRW on both sides of the drift line and derive a Chebyshev bound for the probabilities of finding particles of the wrong color, or no particles, at the corresponding sites.

\begin{lemma}
\label{Lemma: first moment estimate of ABRW Heaviside}
    Suppose that $\E[\triplenorm{\bphi}_3]<\infty$. Consider the ABRW $\mathcal{Z}(t,\bxi^*)$ started from the Heaviside initial configuration. Let $1\leq \a\leq c\sqrt t$ for some $c>0$ such that $\a\to\infty$ as $t\to \infty$. Then, as $t\to \infty$,
    \[
    \E\Big[\enlt Z_{\mut+\a}(t,\bxi^*)\Big]=\Theta\!\left(\a t^{-1/2}\right),
    \quad \text{and}\quad 
    -\E\Big[\enlt Z_{\mut-\a}(t,\bxi^*)\Big]=\Theta\!\left(\a t^{-1/2}\right).
    \]
\end{lemma}
\begin{proof}
    \newcommand{\xtontzt}{\E[X_{x,\mut+\a}(t)]}
    Fix $c>0$. 
    We prove the case for the site $\mut+\a$. The other case follows similarly.
    Using the conservative coupling \eqref{Eq: conservative coupling} at the site $\mut+\a$, 
    \begin{align}
        \E[Z_{\mut+\a}(t,\bxi^*)]
        &=\sum_{x\geq 0}\xtontzt-\sum_{x\leq -1}\xtontzt\notag\\
        &=\sum_{x=0}^{2\a}\xtontzt+\sum_{x>2\a}\xtontzt-\sum_{x<0}\xtontzt.\label{Eq: right decomp for expectation}
    \end{align}

    \begin{figure}[H]
        \centering
        \scalebox{0.7}{\begin{tikzpicture}[line cap=round, line join=round]

\def\boxh{1.15}          
\def\zt{2.35}            
\def\twozt{4.85}         

\def\segleft{-8.95}      
\def\segright{9.15}      
\def\gap{0.50}           

\def\segw{4.3pt}         
\def\yseg{2.1pt}         

\pgfmathsetmacro{\boxleft}{\segleft - 2*\gap}
\pgfmathsetmacro{\boxright}{\segright + 2*\gap}
\pgfmathsetmacro{\bluecdots}{\segleft - \gap}
\pgfmathsetmacro{\redcdots}{\segright + \gap}

\fill[gray!25] (\boxleft,-\boxh) rectangle (\boxright,\boxh);
\fill[white] (0,-\boxh) rectangle (\twozt,\boxh);

\draw[gray!60, line width=0.8pt] (\boxleft,\boxh) -- (\boxright,\boxh);
\draw[gray!60, line width=0.8pt] (\boxleft,-\boxh) -- (\boxright,-\boxh);

\draw[gray!60, line width=0.8pt] (0,-\boxh) -- (0,\boxh);
\draw[gray!60, line width=0.8pt] (\twozt,-\boxh) -- (\twozt,\boxh);

\draw[->, line width=0.9pt] ({\boxleft-0.6},0) -- ({\boxright+0.45},0);
\node[anchor=west] at ({\boxright+0.55},0) {$\mathbb{Z}$};

\draw[blue, line width=\segw, line cap=round] (\segleft,\yseg) -- (0,\yseg);
\draw[red,  line width=\segw, line cap=round] (0,\yseg) -- (\segright,\yseg);

\node[blue, font=\Large] at (\bluecdots,\yseg) {$\boldsymbol{\cdots}$};
\node[red,  font=\Large] at (\redcdots,\yseg) {$\boldsymbol{\cdots}$};

\draw[line width=1.1pt] (0,0) -- (0,-0.25);
\node at (0,-0.48) {$0$};

\draw[line width=1.1pt] (\zt,0) -- (\zt,-0.58);
\node at (\zt,-0.92) {$\alpha_t$};

\draw[line width=1.1pt] (\twozt,0) -- (\twozt,-0.25);
\node at (\twozt,-0.48) {$2\alpha_t$};

\end{tikzpicture}}
        \caption{An illustration of the decomposition \eqref{Eq: right decomp for expectation}.}
    \end{figure}
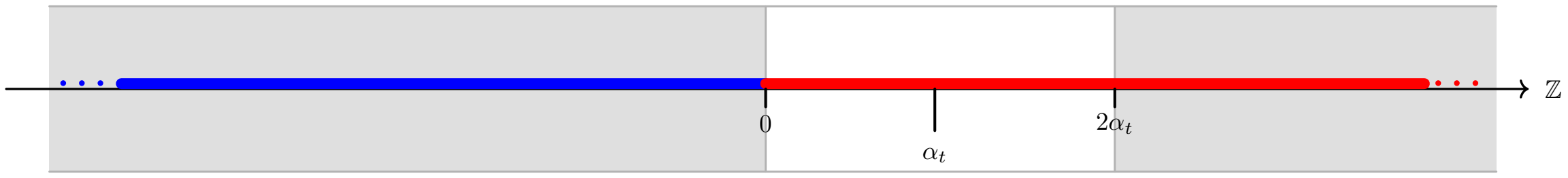
    
    We consider the three sums in \eqref{Eq: right decomp for expectation}, starting with the first one. Normalizing by $\enlt$ and using translation invariance \eqref{Eq: translation invariance in X}, as well as a change of indices, 
    \begin{align*}
        \enlt\sum_{x=0}^{2\a}\xtontzt
        &=\sum_{x=0}^{\a}p_{\mut+\a-x}(t)+\sum_{x=\a+1}^{2\a}p_{\mut+\a-x}(t)\\
        &=p_{\mut}(t)+\sum_{j=1}^{\a}\big(p_{\mut+j}(t)+p_{\mut-j}(t)\big)\\
        &=\Theta\!\left(\a t^{-1/2}\right),
    \end{align*}
    by Corollary~\ref{Cor: crude comparison estimates p_j, p_-j and p_0} (iv)--(v). Now, we consider the two infinite sums in \eqref{Eq: right decomp for expectation}, for which we first use translation invariance \eqref{Eq: translation invariance in X} and then Lemma~\ref{Lemma: Many-to-one}.
    \[
    \enlt\sum_{x>2\a}\xtontzt
    =\sum_{j<\mut-\a}p_j(t)
    =\P\left(S_t<\mut-\a\right),
    \]
    and
    \[
    \enlt \sum_{x<0}\xtontzt
    =\sum_{j>\mut+\a}p_j(t)=\P\left(S_t>\mut+\a\right),
    \]
    where $S_t$ is the random walk defined in Section~\ref{Subsection: many-to-one and LCLT}. Now, we use the Berry--Esseen Theorem, see e.g.\ \cite[Theorem 7.6.1]{gut2013probability}, which is justified since $S_t$ has finite first, second, and third moments by the assumption $\E[\triplenorm{\bphi}_3]<\infty$. The theorem gives for $W\sim N(0,1)$,
    \begin{align}
        \P\big(S_t-\mut<-\a\big)-\P\big(S_t-\mut>\a\big)
        &=\P\left(W<-\frac{\a}{\sqrt{\sigma^2 t}}\right)-\P\left(W>\frac{\a}{\sqrt{\sigma^2  t}}\right)+O\!\left(t^{-1/2}\right),\label{Eq: Berry--Esseen for S_t}
    \end{align}
    which is $O(t^{-1/2})$ by symmetry of $N(0,1)$.
    All together, we normalize \eqref{Eq: right decomp for expectation} by $\enlt$ and then substitute the estimates for the normalized sums to obtain
    \[
    \E[\enlt Z_{\mut+\a}(t,\bxi^*)]=\Theta\!\left(\a t^{-1/2}\right)+O\!\left(t^{-1/2}\right)=\Theta\!\left(\a t^{-1/2}\right),
    \]
    as required.
\end{proof}
\newcommand{\xtontzt}{\E[X_{x,\mut+\a}(t)]}

We now move on to second moment analysis of the ABRW. 
The proposition below states that the probability of the site $\mut+at^{1/4}$ containing either blue or no particles vanishes, as $a\to \infty$, and the analogous statement holds for the site $\mut-at^{1/4}$. 
This result is the second statement in Theorem~\ref{Theorem: lower bound P of fluctuations}.
In the proof, we use a Chebyshev bound with a variance estimate relying on Proposition~\ref{Prop: Variance from [3]}.

\begin{proposition}
\label{Proposition: upper bound}
    Suppose $\E[\triplenorm{\bphi}_3]<\infty$, $\E[\triplenorm{\bphi}_0^2]<\infty$, and $\E[\triplenorm{\bphi}_1^2]<\infty$. Then, there exists $c>0$ such that for every $a>0$ there exists $T=T(a)<\infty$ such that for all $t\geq T$,
    \[
    \P\Big( Z_{\mut+at^{1/4}}(t,\bxi^*)\leq 0\Big)\leq \frac{c}{a^2},
    \quad \text{and}\quad
    \P\Big( Z_{\mut-at^{1/4}}(t,\bxi^*)\geq 0\Big)\leq \frac{c}{a^2}.
    \]
\end{proposition}
\begin{proof}
    Fix $a>0$ and put $\a:=at^{1/4}$. 
    We prove the first bound. The second follows similarly. 
    As a shorthand, let $Z_{z}(t):=Z_z(t,\bxi^*)$ for all $z\in \Z$. We start by deriving the variance bound 
    \begin{equation}
        \label{Eq: variance of ABRW}
        \Var\Big(\enlt Z_{z}(t)\Big)=O\!\left(t^{-1/2}\right),\quad \text{uniformly in }z\in \Z.
    \end{equation}
    Using the Cauchy--Schwarz Inequality together with the inequality $2\sqrt{xy}\leq x+y$ for all $x,y\geq 0$, we write the following, in the conservative version of the process,
    \begin{align*}
    \Var( Z_{z}(t))
    &\leq 2\Big(\Var\left(R_{z}(t)+P_{z}(t)\right)+\Var\left(B_{z}(t)+P_{z}(t)\right)\Big).
    \end{align*}
    Since $\mathcal{R}(t)+\mathcal{P}(t)$ has the law of the monochromatic BRW started with $\bxi^*_+$ we have
    \[
    \Var(R_{z}(t)+P_{z}(t))=\sum_{x\geq 0}\Var(X_{x,z}(t))\leq \sum_{x\in \Z}\Var(X_{x,z}(t))=\Var(Y_{z}(t)),
    \]
    where $(Y_z(t))_{z\in \Z}$ is the monochromatic BRW started with one particle at every site of $\Z$. Similarly,
    \[
    \Var(B_{z}(t)+P_{z}(t))\leq\Var(Y_{z}(t)).
    \]
    Thus, by normalizing with $\enlt$ and using Proposition~\ref{Prop: Variance from [3]}, there exist $c_1>0$ and $T_1<\infty$ such that
    \begin{equation}
        \label{Eq: variance bound with specific constants}
    \Var\left( \enlt Z_{z}(t)\right)\leq 4\Var\left(\enlt Y_{z}(t)\right)\leq 4c_1t^{-1/2},\qquad \text{for all }t\geq T_1,
    \end{equation}
    uniformly in $z$, and so we have proven \eqref{Eq: variance of ABRW}. 

    Lemma~\ref{Lemma: first moment estimate of ABRW Heaviside} implies the existence of $c_2>0$ independent of $a$, and $T_2=T_2(a)<\infty$ such that 
    \[
    \E\left[\enlt Z_{\mut+\a}(t)\right]\geq c_2at^{-1/4}, \qquad \text{for all } t\geq T_2.
    \]
    This, \eqref{Eq: variance bound with specific constants} with $z=\mut+\a$, and Chebyshev's Inequality give for $c:=4c_1/c_2^2$, 
    \[
    \P\Big(\enlt Z_{\mut+\a}(t)\leq 0\Big)\leq \frac{4c_1t^{-1/2}}{(c_2at^{-1/4})^2}=\frac{c}{a^2},
    \]
    for all $t\geq T:=\max\{T_1,T_2\}$, as required.
\end{proof}
Further estimates of the ABRW will be established in the following sections as needed.

\section{Proof of Theorem~\ref{Theorem: tightness of I_- and I_+}}
\label{Section: Proof of I_t}
This section is concerned with the proof of Theorem~\ref{Theorem: tightness of I_- and I_+}, which establishes that, under \eqref{Eq: M}, the configuration of particles is ordered, with at most one empty site between the two populations, within a large interval around the origin, with probability tending to $1$.
Under the additional assumption~\eqref{Eq: E}, the ordering extends globally, to the entire $\Z$, and $I_+(t)-I_-(t)\in \{1,2\}$ with probability tending to $1$.
In particular, this allows us to interpret $I_t$ as an interface between the blue and the red populations. 

The idea of the proof of Theorem~\ref{Theorem: tightness of I_- and I_+} is as follows. 
In a central window around the deterministic drift line $\mut$ of size $t^{1/2-\varepsilon}$, for $\varepsilon\in (0,1/4)$, the estimates from Corollary~\ref{Cor: crude comparison estimates p_j, p_-j and p_0} and a new variance estimate for $Z_{x+1}(t)-Z_{x}(t)$, see Proposition~\ref{Proposition: variance of difference}, give that $Z_{x+1}(t)>Z_{x}(t)$ for any site $x$ in this window, with probability tending to $1$. 
Thus, the configuration is ordered and $I_+(t)-I_-(t)\in \{1,2\}$, whenever both $I_-(t)$ and $I_+(t)$ are contained in this window, the latter because $Z_{x+1}(t)>Z_{x}(t)$ rules out the possibility of there being more than one empty site between the blue and the red populations.
We then need to bound the probability of finding either a blue particle to the right, or a red particle to the left, of the central window, which we do in a sequence of lemmas. 
Only in the last, Lemma~\ref{Lemma: outer extremes}, do we use the assumption~\eqref{Eq: E}, to bound the probability of finding a blue particle to the right of $e^{D\sqrt t}$ for a constant $D>0$.

\subsection{Variance estimate of a spatial difference} Here, we show the following bound on the variance of a difference $Z_{z+j}(t)-Z_{z}(t)$, which will be used several times in later sections.
\begin{proposition}
\label{Proposition: variance of difference}
    Assume that $\E[\triplenorm{\bphi}_3]<\infty$ and $\E[\triplenorm{\bphi}_0^2]<\infty$. Then, uniformly in $t>0$, $j\in \Z$, and $z\in \Z$,
    \[
    \Var\left(Z_{z+j}(t)-Z_z(t)\right)=O\!\left(e^{2\lambda t}j^2t^{-3/2}\right).
    \]
\end{proposition}

The proof relies on a useful formula, which relates a second moment in a monochromatic BRW to an expression involving two independent copies of the random walk from Section~\ref{Subsection: many-to-one and LCLT}. 
This relation is shown in a "Many-to-Two Formula" below. 
Just as the "Many-to-One Formula" from Lemma~\ref{Lemma: Many-to-one}, it should be interpreted as a one-time marginal identity and does not assert the correspondence between second moments of the whole genealogy of the BRW and trajectories of the random walks. 
The former will suffice for our use, but we remark that the proof given here is heavily inspired by the proof of Lemma~2.5 in Chataignier \cite{chataignier2024additive} for branching Brownian motion, which asserts the stronger version. 
\begin{lemma}[A Many-to-Two Formula]
\label{Lemma: many-to-two}
    Assume that $\E[\triplenorm{\bphi}_3]<\infty$ and $\E[\triplenorm{\bphi}_0^2]<\infty$. For every $t>0$ and $j\in \Z$, we have
    \begin{align*}
        \sum_{z\in \Z}&\E\left[\left(X_{0,z+j}(t)-X_{0,z}(t)\right)^2\right]=2e^{\lambda t}\1_{\{j\neq 0\}}
        +\int_{0}^te^{\lambda(2t-s)}\sum_{a,b\in \Z}\E[\varphi_a(\varphi_b-\1_{\{a=b\}})]\notag\\
        &\cdot\Big(2\P(S_{t-s}-S_{t-s}'=b-a)-\P(S_{t-s}-S_{t-s}'=b-a+j)-\P(S_{t-s}-S_{t-s}'=b-a-j)\Big)ds,
    \end{align*}
    where $(S_t)_{t\geq 0}$ and $(S_t')_{t\geq 0}$ are two i.i.d.\ copies of the random walk from Lemma~\ref{Lemma: Many-to-one}. 
\end{lemma}
\begin{proof}
    Recall the detailed labeled construction from Section~\ref{Subsection: conservative coupling} and define $\mathcal{N}_t$ to be the set of labels for which the corresponding particle is alive (has not branched yet) at time $t$, in the monochromatic BRW $\mathcal{X}_0(t)$ started with one particle at the origin. 
    For $u\in \mathcal{N}_t$, let $x_u(t)\in \Z$ denote the site of the particle with label $u$ at time $t$. Then, $X_{0,z}(t)=\sum_{u\in \mathcal{N}_t}\1_{\{x_u(t)=z\}}$, and thus,
    \begin{align}
    \sum_{z\in \Z}\left(X_{0,z+j}(t)-X_{0,z}(t)\right)^2
    &=\sum_{z\in \Z} \sum_{u,v\in \mathcal{N}_t}\left(\1_{\{x_u(t)=z+j\}}-\1_{\{x_u(t)=z\}}\right)\left(\1_{\{x_v(t)=z+j\}}-\1_{\{x_v(t)=z\}}\right)\notag\\
    &=\sum_{u,v\in \mathcal{N}_t}\left(2\1_{\{x_u(t)=x_v(t)\}}-\1_{\{x_u(t)=x_v(t)+j\}}-\1_{\{x_u(t)=x_v(t)-j\}}\right), \label{Eq: M-t-2 sum of squares w/o expectation}
    \end{align}
    where we, in the second equality, have used Tonelli's Theorem and rewritten the four terms from the product, summed over $z\in \Z$. 
    First, we consider the diagonal terms where $u=v$. In this case, $x_u(t)=x_v(t)$, and so the summand in \eqref{Eq: M-t-2 sum of squares w/o expectation} reads $2-2\1_{\{j=0\}}=2\1_{\{j\neq 0\}}$, which gives the first term in the formula
    \[
    \E\left[\sum_{u=v\in \mathcal{N}_t}2\1_{\{j\neq 0\}}\right]=2\E[|\mathcal{N}_t|] \1_{\{j\neq 0\}}=2\E[\lVert\mathcal{X}_0(t)\rVert] \1_{\{j\neq 0\}}=2\elt \1_{\{j\neq 0\}}.
    \]
    Next, we consider the off-diagonal terms for which $u\neq v$, i.e. $u$ and $v$ correspond to distinct particles. The lines of descent for $u$ and $v$, respectively must separate at a unique branching event, when some particle at a site $x\in \Z$ branches at some time $s\geq 0$ such that $u$ and $v$ descend from two distinct offspring of this particle. 
    Suppose that the two offspring are born at sites $x+a$ and $x+b$, respectively. 
    There are, in expectation, $\E[\varphi_a(\varphi_b-\1_{\{a=b\}})]$ number of such possible pairs of offspring, and $\E[X_{0,x}(s)]$ number of particles at $x$ at time $s$, which branch at rate $1$. Once these two distinct offspring are born, they evolve independently of each other. Thus, their expected contribution to \eqref{Eq: M-t-2 sum of squares w/o expectation} conditional on a particular choice of $x$, $s$, $a$, and $b$, is
    \begin{align*}
    \sum_{z\in \Z}&\Big(\E[X_{x+a,z+j}(t-s)-X_{x+a,z}(t-s)]\E[X_{x+b,z+j}(t-s)-X_{x+b,z}(t-s)]\Big)\\
        &=e^{2\lambda(t-s)}\sum_{y\in \Z}
        \Big(\P(S_{t-s}=y+j-a)-\P(S_{t-s}=y-a)\Big)\Big(\P(S_{t-s}'=y+j-b)-\P(S_{t-s}'=y-b)\Big)\\
        &=e^{2\lambda(t-s)}
        \Big(2\P(S_{t-s}-S_{t-s}'=b-a)-\P(S_{t-s}-S_{t-s}'=b-a+j)-\P(S_{t-s}-S_{t-s}'=b-a-j)\Big),
    \end{align*}
    with $(S_t)_{t\geq 0}$ and $(S_t')_{t\geq 0}$ as stated in the lemma, where we have used translation invariance \eqref{Eq: translation invariance in X}, the change of index $z\mapsto y:=z-x$, as well as Lemma~\ref{Lemma: Many-to-one} for the first equality, and then rewritten the four terms, summing over $z\in \Z$, similar to the last equality in \eqref{Eq: M-t-2 sum of squares w/o expectation}. 
    Averaging this quantity over all $x,a,b\in \Z$ and integrating over $s\in [0,t]$, using that $\sum_{x\in \Z}\E[X_{0,x}(s)]=e^{\lambda s}$, gives the second term in the formulation of the lemma.
\end{proof}

We now obtain an intermediate second moment bound in the monochromatic BRW $\mathcal{X}_0(t)$ by estimating the probabilities for the two random walks $S_t$ and $S_t'$ from Lemma~\ref{Lemma: many-to-two}.

\begin{lemma}
\label{Lemma: variance difference monochromatic}
    Assume that $\E[\triplenorm{\bphi}_3]<\infty$ and $\E[\triplenorm{\bphi}_0^2]<\infty$. Then, uniformly in $j\in \Z$ and $t>0$, 
    \[
    \sum_{z\in \Z}\E\left[\left(X_{0,z+j}(t)-X_{0,z}(t)\right)^2\right]=O\!\left(e^{2\lambda t}j^2t^{-3/2}\right).
    \]
\end{lemma}
\begin{proof} 
    Fix $t>0$ and $j\in \Z$. If $j=0$, the formula holds trivially and by symmetry in $j$ we may assume that $j>0$. Let $n:=\lfloor t-s\rfloor$, and for $y,k\in \Z$, define the function $f(y+k):=\P(S_n-S_n'=y+k)$, where $S_{t-s}$ and $S_{t-s}'$ are the continuous time random walks from Lemma~\ref{Lemma: many-to-two} evaluated at the integer time $n$. 
    The idea is to establish $\sup_{y\in \Z}|2f(y)-f(y+j)-f(y-j)|=O(j^2n^{-3/2})$ using a result for discrete time random walks, and then obtain the wanted estimate for the BRW using Lemma~\ref{Lemma: many-to-two}.

    \begin{claim}
    \label{Claim: Lawler-Limic application}
        $\sup_{y\in \Z}|2f(y)-f(y+j)-f(y-j)|=O(j^2n^{-3/2})$.
    \end{claim}
    \begin{proof}[Proof of Claim~\ref{Claim: Lawler-Limic application}]
    In \cite[Exercise 2.10, p. 61]{lawler2010random} it is stated, for dimension $d=1$, that if $Z_n$ is a mean zero, aperiodic, irreducible, random walk with increments distributed as $X_1$ such that $\E[X_1^2]<\infty$ and $\E[|X_1|^3]<\infty$, then, letting $\bar{p}_n(x):=(2\pi n\Var(X_1))^{-1/2}\exp\left(-x^2/(2n\Var(X_1))\right),$ and $\nabla^2p(x):=\frac{1}{2}p(x+1)+\frac{1}{2}p(x-1)-p(x)$ for a distribution $p(y)$ on $\Z$, we have
    \begin{equation}
        \label{Eq: second difference Lawler-Limic}
    \Big|\nabla^2\P(Z_n=x)-\nabla^2\bar{p}_n(x)\Big|=O\!\left(n^{-2}\right).
    \end{equation}
    
    We apply \eqref{Eq: second difference Lawler-Limic} with $Z_n=S_{n}-S_n'$, which satisfies the assumptions by $\E[\triplenorm{\bphi}_3]<\infty$ and the irreducibility of $\Phi$. Furthermore, $2|\nabla^2\bar p_n(x)|\leq \sup_{x\in \Z}|\frac{\partial^2}{\partial x^2}\bar p_n(x)|=O(n^{-3/2})$ by Taylor expansion and differentiation. Thus,
    \begin{equation}
        \label{Eq: one step second difference}
    \sup_{y\in\Z} \Big|2f(y)-f(y+1)-f(y-1)\Big|=O\!\left(n^{-3/2}\right).
    \end{equation}
    To obtain a bound for a general $j\in \Z$ in place of $1$, we use a telescoping argument to write $f(y+j)-f(y)=\sum_{k=0}^{j-1}f(y+k+1)-f(y+k)$, and similarly for $f(y-j)-f(y)$, so that 
    \begin{align*}
    f(y+j)+f(y-j)-2f(y)
    &= \sum_{k=0}^{j-1}\Big(f(y+k+1)-f(y+k)-f(y-k)+f(y+k-1)\Big) \\
    &=\sum_{k=0}^{j-1}\sum_{r=-k}^{k}\Big(f(y+r+1)+f(y+r-1)-2f(y+r)\Big).
    \end{align*}
    Then, we use estimate \eqref{Eq: one step second difference} for each term to get, 
    \[
    \sup_{y\in \Z}\Big|2f(y)-f(y+j)-f(y-j)\Big|\leq \sum_{k=0}^{j-1}\sum_{r=-k}^{k}Cn^{-3/2}=Cj^2n^{-3/2},
    \]
    for some constant $C\in (0,\infty)$, as required.
    \end{proof}

    If $t-s\geq 1$, we have $t-s\geq n\geq (t-s)/2$ and Claim~\ref{Claim: Lawler-Limic application} gives 
    \[
    \sup_{y\in \Z}\Big|2\P(S_{t-s}-S_{t-s}'=y)-\P(S_{t-s}-S_{t-s}'=y+j)-\P(S_{t-s}-S_{t-s}'=y-j)\Big|=
    O\!\left(j^2(t-s)^{-3/2}\right),
    \] 
    whereas if $t-s<1$, we bound the above supremum trivially by $4$. Thus, the absolute value of the integral in Lemma~\ref{Lemma: many-to-two} is bounded by
    \begin{equation}
        \label{Eq: terms to estimate from many-to-two}
    e^{2\lambda t}\sum_{a,b\in \Z}\E[\varphi_a(\varphi_b-\1_{\{a=b\}})] \left(Cj^2\int_{0}^{t-1}\frac{e^{-\lambda s}}{(t-s)^{3/2}}ds+4\int_{t-1}^te^{-\lambda s}ds\right),
    \end{equation}
    for some constant $C\in (0,\infty)$. The sum over $a,b\in \Z$ in \eqref{Eq: terms to estimate from many-to-two} is at most $\E[\triplenorm{\bphi}_0^2]+\E[\triplenorm{\bphi}_0]=O(1)$ and the second integral inside the parenthesis is at most $e^{-\lambda(t-1)}$ by direct computation. We split the first integral at $t/2$. For the first part, $0\leq s\leq t/2$, we have $t-s\geq t/2$ and thus,
    \[
    \int_{0}^{t/2}\frac{e^{-\lambda s}}{(t-s)^{3/2}}ds\leq 2^{3/2}t^{-3/2}\int_{0}^{\infty}e^{-\lambda s}ds=O\!\left(t^{-3/2}\right).
    \]
    For the second part, $t/2\leq s\leq t-1$, we have $e^{-\lambda s}\leq e^{-\lambda t/2}$ and thus,
    \[
    \int_{t/2}^{t-1}\frac{e^{-\lambda s}}{(t-s)^{3/2}}ds
    \leq e^{-\lambda t/2}\int_{t/2}^{t-1}\frac{ds}{(t-s)^{3/2}}
    =2e^{-\lambda t/2}\left(1-\frac{1}{\sqrt{t/2}}\right)
    =O\!\left(e^{-\lambda t/2}\right).
    \] 
    Summing up, we have shown that there exists a constant $D\in (0,\infty)$ such that
    \[
    \sum_{x\in \Z}\E\left[(X_{0,x+j}(t)-X_{0,x}(t))^2\right]\leq 2e^{\lambda t}+De^{2\lambda t}\left(j^2t^{-3/2}+e^{-\lambda t/2}+e^{-\lambda(t-1)}\right)=O\!\left(e^{2\lambda t}j^2t^{-3/2}\right),
    \]    
    for all $t>0$ and $j\in \Z$, which concludes the proof of the lemma.
\end{proof}

We can now show Proposition~\ref{Proposition: variance of difference}, i.e.\ that the variance of $Z_{z+j}(t)-Z_{z}(t)$ is $O(e^{2\lambda t}j^2t^{-3/2})$. In the proof, we compare the variance of the spatial difference for the two monochromatic BRWs $\mathcal{R}(t)+\mathcal{P}(t)$ and $\mathcal{B}(t)+\mathcal{P}(t)$, in the conservative coupling, to the monochromatic BRW started with one particle at every site. 
\begin{proof}[Proof of Proposition~\ref{Proposition: variance of difference}]
    Fix $z,j\in \Z$ and $t>0$. Take any set of sites $A\subseteq \Z$ and consider the monochromatic BRW $(Y_z^A(t))_{z\in \Z}$ started with $Y^A_z(0)=1$ for all $z\in A$. Then, for $z\in \Z$ and $t>0$,
    \begin{align*}
    \Var\left(Y_{z+j}^A(t)-Y^A_z(t)\right)
    =\Var\left(\sum_{x\in A}\Big(X_{x,z+j}(t)-X_{x,z}(t)\Big)\right)
    =\sum_{x\in A}\Var\Big(X_{x,z+j}(t)-X_{x,z}(t)\Big),
    \end{align*}
    by independence of the evolution of the initial particles. By translation invariance \eqref{Eq: translation invariance in X} and the change of variables $x\mapsto y:=z-x$,
    \[
    \sum_{x\in A}\E\left[(X_{x,z+j}(t)-X_{x,z}(t))^2\right]
    = \sum_{y\in z-A}\E\left[(X_{0,y+j}(t)-X_{0,y}(t))^2\right]
    \leq \sum_{y\in \Z}\E\left[(X_{0,y+j}(t)-X_{0,y}(t))^2\right],
    \]
    which is $O(e^{2\lambda t}j^2 t^{-3/2})$ by Lemma~\ref{Lemma: variance difference monochromatic}. Thus, 
    \begin{equation}
    \label{Eq: variance difference monochromatic}
    \Var\left(Y^A_{z+j}(t)-Y^A_z(t)\right)=O\!\left(e^{2\lambda t}j^2 t^{-3/2}\right), \quad \text{ for any }A \subseteq \Z.
    \end{equation}

    Now, consider the conservative coupling \eqref{Eq: conservative coupling} and write, for shorthand, $\Delta R:=R_{z+j}(t)+P_{z+j}(t)-(R_{z}(t)+P_z(t))$ and $\Delta B:=B_{z+j}(t)+P_{z+j}(t)-(B_{z}(t)+P_z(t))$. Then, 
    \begin{align*}
    \Var\left(Z_{z+j}(t)-Z_z(t)\right)
    &\leq 2\big(\Var(\Delta R)+\Var(\Delta B)\big)=O\!\left(e^{2\lambda t}j^2 t^{-3/2}\right),
    \end{align*}
    where we, in the first inequality, have used the Cauchy--Schwarz Inequality to write $|\mathrm{Cov}(\Delta R,\Delta B)|\leq \sqrt{\Var(\Delta R)\Var(\Delta B)}$ followed by the inequality $2\sqrt {xy}\leq x+y$ for all $x,y\geq 0$. 
    The estimate is then justified by taking $A=\Z\cap [0,\infty)$ in \eqref{Eq: variance difference monochromatic} to get $\Var(\Delta R) =O(e^{2\lambda t}j^2 t^{-3/2})$, and then $A=\Z\cap (-\infty,-1]$ in \eqref{Eq: variance difference monochromatic} to get $\Var(\Delta B)=O(e^{2\lambda t}j^2 t^{-3/2})$.
\end{proof}

\subsection{Ordering inside a central window}
Here, we prove that, with probability tending to $1$, the signed number of particles $Z_x(t)$ is strictly increasing in $x$ within a central window of size $o(\sqrt t)$ around $\mut$.
More precisely, we show that the difference $Z_{x+1}(t)-Z_x(t)$ concentrates around its expectation, uniformly within the window.
A key ingredient is the  following first moment formula, which follows from the conservative coupling \eqref{Eq: conservative coupling} together with \eqref{Eq: translation invariance in X} and \eqref{Eq: def p_j(t)}. For any $u,v\in \Z$ such that $v>u$, 
\begin{equation}
    \label{Eq: Expectation of difference Z_v-Z_u}
        \enlt\E\left[Z_v(t)-Z_u(t)\right]=2\sum_{j=u+1}^{v}p_j(t).
    \end{equation}
    
\begin{proposition}
\label{Proposition: monotonicity inside window}
    Assume that $\E[\triplenorm{\bphi}_3]<\infty$, $\E[\triplenorm{\bphi}_0^2]<\infty$. 
    For any $\varepsilon \in (0, 1/2)$, let $W_t:=[\mut-t^{1/2-\varepsilon}, \mut+t^{1/2-\varepsilon}-1]$.
    Then, for every $\delta>0$, as $t\to \infty$,
    \[
    \P\left(
    \max_{x\in W_t}\left|\enlt\sqrt t\big(Z_{x+1}(t)-Z_{x}(t)\big)-\frac{2}{\sqrt{2\pi \sigma^2}}\right|>\delta
    \right)
    \longrightarrow0.
    \]
\end{proposition}
\begin{proof}
    Fix $\varepsilon\in(0,1/2)$. 
    Applying \eqref{Eq: Expectation of difference Z_v-Z_u} with $u=x$ and $v=x+1$ gives
    \begin{equation}
        \label{Eq: Expectation of difference one step to the right}
    \enlt \sqrt {t} \E[Z_{x+1}(t)-Z_{x}(t)]=2\sqrt tp_{x+1}(t)=\frac{2}{\sqrt{2\pi \sigma^2}}+o\!\left(1\right), \quad \text{uniformly in }x\in W_t,
    \end{equation}
    where the second equality holds by Corollary~\ref{Cor: crude comparison estimates p_j, p_-j and p_0} (ii)--(iii).
    
    Fix $\delta>0$ and take any $x\in W_t$. 
    By Chebyshev's Inequality, we have   
    \[
    \P\left(\enlt \sqrt t\Big|Z_{x+1}(t)-Z_x(t)-\E[Z_{x+1}(t)-Z_x(t)]\Big|>\delta\right)
    \leq \frac{\Var(Z_{x+1}(t)-Z_{x}(t))}{\delta^2 e^{2\lambda t}t^{-1}}=O\!\left(t^{-1/2}\right),
    \]
    since $\Var(Z_{x+1}(t)-Z_{x}(t))=O(e^{2\lambda t}t^{-3/2})$, uniformly in $x\in \Z$ by Proposition~\ref{Proposition: variance of difference}.
    Since $|W_t|=O(t^{1/2-\varepsilon})$, a union bound shows that the probability of the above event occurring for some site in $W_t$ is $O(t^{-\varepsilon})=o(1)$.
    Together with \eqref{Eq: Expectation of difference one step to the right}, this proves the proposition by the triangle inequality.
\end{proof}

The proposition above shows that the  transition between the blue and red populations is very abrupt, with the signed number of particles increasing by order $\elt t^{-1/2}$ between neighboring sites throughout the central window.
In particular, with probability tending to $1$, if $I_-(t)$ and $I_+(t)$ are inside the window, then $I_+(t)-I_-(t)\in \{1,2\}$. 

\subsection{No blue particles to the right of the central window}
The goal of this section is to prove that for every $\varepsilon\in (0,1/4)$, we have as $t\to \infty$, 
\[
\P\left(Z_x(t)< 0 \text{ for some }x>\mut+t^{1/2-\varepsilon}\right)\to 0.
\]
We do this by proving the convergence for each of the following sub-intervals
\[
\left(\mut+t^{1/2-\varepsilon},\mut+t^{1/2+\varepsilon}\right],
\quad \left(\mut+t^{1/2+\varepsilon},e^{D\sqrt t}\right],
\quad \text{and} 
\quad \left(e^{D\sqrt t},\infty\right),
\]
corresponding to Lemma~\ref{Lemma: small regime 1/2-epsilon to 1/2}, Lemma~\ref{Lemma: middle part between sqrt t and exp sqrt}, and Lemma~\ref{Lemma: outer extremes}, where $D\in (0,\infty)$ is a constant to be determined which will depend only on the offspring distribution $\Phi$. 
In all three lemmas, we assume the moment assumptions~\eqref{Eq: M}, and only in the last lemma do we additionally assume \eqref{Eq: E}.

The corresponding results for red particles to the left of $\mut-t^{1/2-\varepsilon}$ follow by interchanging colors and reversing the direction of all offspring displacements, since the reflected branching rule satisfies the same moment assumptions as the original one.
We do not state these results explicitly.

\begin{lemma}
\label{Lemma: small regime 1/2-epsilon to 1/2}
    Assume \eqref{Eq: M}. For any $\varepsilon \in (0, 1/4)$, as $t\to \infty$, 
    \[
    \P\left(Z_x(t)\leq 0 \text{ for some } x\in (\mut+t^{1/2-\varepsilon},\mut+t^{1/2+\varepsilon}] \right)\to 0.
    \]
\end{lemma}
\begin{proof}
    Fix $\varepsilon\in (0,1/4)$. Partition the interval $(\mut+t^{1/2-\varepsilon},\mut+t^{1/2+\varepsilon}]$ into blocks $B_1,B_2,\dots, B_{N_t}$, of the form $B_k=(x_k,x_{k+1}]$ for $k=1,\dots, N_t$, each block of length $t^{1/4}$ except possibly the last, which may be shorter. 
    Thus, $N_t=\Theta(t^{1/4+\varepsilon})$. 
    The site $\mut+\sqrt t$ must be contained in one of the blocks. Denote this one by $B_{M_t}$ for $M_t=\Theta(t^{1/4})$.
    By Lemma~\ref{Lemma: first moment estimate of ABRW Heaviside}, there exists a constant $c>0$ such that for sufficiently large $t$, 
    \begin{equation}
    \label{Eq: E of ABRW at each left endpoint left of sqrt t}
        \enlt\E[Z_{x_k}(t)]\geq c(x_k-\mut)t^{-1/2}, \quad k\in \{1,\dots, M_t\}.
    \end{equation}
    For $k>M_t$, we know from \eqref{Eq: Expectation of difference Z_v-Z_u} that $\E[Z_z(t)]$ is increasing in $z$. 
    Thus, using \eqref{Eq: E of ABRW at each left endpoint left of sqrt t} at $k=M_t$, we have
    \begin{equation}
        \label{Eq: E of ABRW at each left endpoint right of sqrt t}
        \enlt \E[Z_{x_k}(t)]>\enlt\E[Z_{x_{M_t}}(t)]\geq c\left(\sqrt t-t^{1/4}\right)t^{-1/2}\geq \frac{c}{2},\quad k\in \{M_t+1,\dots, N_t\},
    \end{equation}
    for large enough $t$.
    We define 
    \[
    \delta_k(t):=\frac{c}{2}\left((x_k-\mut)t^{-1/2}\1_{\{k\leq M_t\}}+\frac{1}{2}\1_{\{k>M_t\}}\right),\quad \text{for }k=1,\dots, N_t.
    \]
    Then, the "bad" event in the lemma is contained in the union
    \begin{equation}
        \label{Eq: two bad events}
    \Big\{\exists k\text{ s.t. }\enlt Z_{x_k}(t)\leq \delta_{k}(t)\Big\}\cup \Big\{\exists k \text{ }\exists z\in B_k \text{ s.t. }\enlt (Z_z(t)-Z_{x_k}(t))\leq -\delta_k(t)\Big\}.
    \end{equation}
    We prove that both events have probability tending to $0$. We start by the estimate for the left endpoint of each block.
    \begin{claim}
    \label{Claim: left endpoint negative to zero}
        As $t\to \infty$, $\P\Big(\exists k\in \{1,\dots, N_t\} \text{ s.t. }\enlt Z_{x_k}(t)\leq \delta_k(t)\Big)\to 0$.
    \end{claim}
    \begin{proof}[Proof of Claim~\ref{Claim: left endpoint negative to zero}]
        Take $k\in \{1,\dots, N_t\}$ and let $D_{x_k}(t):=\enlt(Z_{x_k}(t)-\E[Z_{x_k}(t)])$. 
        Then, if $\enlt Z_{x_k}(t)\leq \delta_k(t)$, we must have $|D_{x_k}(t)|\geq \delta_k(t)$ for large enough $t$, by \eqref{Eq: E of ABRW at each left endpoint left of sqrt t} and \eqref{Eq: E of ABRW at each left endpoint right of sqrt t}. 
        By \eqref{Eq: variance of ABRW}, we have $\E[D_{x_k}(t)^2]=O(t^{-1/2})$. Thus, by Chebyshev's Inequality,
        \[
        \P\Big(|D_{x_k}(t)|\geq \delta _k(t)\Big)\leq \delta_k(t)^{-2}O\!\left(t^{-1/2}\right).
        \]
        Towards a union bound over $k$, we use that
        \begin{equation}
            \label{Eq: sum of squared reciprocal left enpoints}
            \sum_{k=1}^{M_t}(x_k-\mut)^{-2}= O\!\left(t^{-3/4+\varepsilon}\right), \quad \text{uniformly in }M_t,
        \end{equation} 
        which can be derived by writing $x_k=\mut+t^{1/2-\varepsilon}+(k-1)t^{1/4}$, so the sum equals $\sum_{k=0}^{M_t-1}(t^{1/2-\varepsilon}+kt^{1/4})^{-2}$, which can then be estimated by an integral upper bound. 
        Summing up, we have by a union bound over $k$, using \eqref{Eq: sum of squared reciprocal left enpoints}, for some constant $D\in (0,\infty)$,
        \begin{align*}
        \P\Big(\exists k\in \{1,\dots, N_t\} \text{ s.t. }\enlt Z_{x_k}(t)\leq \delta_k(t)\Big)
        &\leq \sum_{k=1}^{N_t}\P\Big(|D_{x_k}(t)|\ge \delta_k(t)\Big)\\
        &\leq D\frac{4}{c^2}t^{-1/2}\left(t\cdot \sum_{k=1}^{M_t}(x_k-\mut)^{-2}+4(N_t-M_t)\right)\\
        &=O\!\left(t^{-1/4+\varepsilon}\right),
        \end{align*}
        which tends to $0$ as $t\to \infty$, since $\varepsilon<1/4$.
    \end{proof}
    
    Now, we prove that the fluctuations inside of each block cannot be so large that $\mathcal{Z}(t)$ attains a negative value at some site inside the block.
    \begin{claim}
    \label{Claim: fluctuations inside block}
        As $t\to \infty$, $\P\Big(\exists k\in \{1,\dots, N_t\}\,\exists z\in B_k \text{ s.t. }\enlt (Z_z(t)-Z_{x_k}(t))\leq -\delta_k(t)\Big)\to 0.$
    \end{claim}
    \begin{proof}[Proof of Claim~\ref{Claim: fluctuations inside block}]
        Take $k\in \{1,\dots, N_t\}$, $z\in B_k$ and let 
        \[
        D_{x_k,z}(t):=\enlt\Big(Z_{z}(t)-Z_{x_k}(t)-\E[Z_{z}(t)-Z_{x_k}(t)]\Big).
        \]
        By \eqref{Eq: Expectation of difference Z_v-Z_u} we have $\E[Z_z(t)-Z_{x_k}(t)]\geq 0$. Thus, if $\enlt (Z_z(t)-Z_{x_k}(t))\leq  -\delta_k(t)$, we must have $|D_{x_k,z}(t)|\geq  \delta_k(t)$. Proposition~\ref{Proposition: variance of difference} gives $\E[D_{x_k,z}(t)^2]=O(t^{-1})$, since $z-x_k\leq t^{1/4}$. 
        Chebyshev's Inequality gives
        \[
        \P\Big(|D_{x_k,z}(t)|\geq  \delta_k(t)\Big)\leq \delta_k(t)^{-2}O\!\left(t^{-1}\right),\quad  \text{ for all }z\in B_k,
        \]
        for large enough $t$. By a union bound over $k$ and a union bound over $z$, using \eqref{Eq: sum of squared reciprocal left enpoints} to estimate the sum over $k\in \{1,\dots,M_t\}$, we have for some constant $D\in (0,\infty)$,
        \begin{align*}
        \P\Big(\exists k\, \exists z\in B_k \text{ s.t. }\enlt (Z_z(t)-Z_{x_k}(t))\leq- \delta_k(t) \Big)
        &\leq \sum_{k=1}^{N_t}\sum_{z\in B_k}\P\Big(|D_{x_k,z}(t)|\geq  \delta_k(t)\Big)\\
        &\leq D\frac{4}{c^2}t^{-3/4}\left(t\cdot \sum_{k=1}^{M_t}(x_k-\mut)^{-2}+4(N_t-M_t)\right)\\
        &=O\!\left(t^{-1/2+\varepsilon}\right),
        \end{align*}
        which tends to $0$ as $t\to \infty$, since $\varepsilon<1/2$.
    \end{proof}
    Claim~\ref{Claim: left endpoint negative to zero} and Claim~\ref{Claim: fluctuations inside block} give by a union bound of the two events in \eqref{Eq: two bad events}, that $Z_z(t)\leq 0$ for some $z\in (\mut+t^{1/2-\varepsilon},\mut+ t^{1/2+\varepsilon}]$ has probability tending to $0$, which proves the lemma.
\end{proof}

\begin{lemma}
\label{Lemma: middle part between sqrt t and exp sqrt}
   Assume \eqref{Eq: M}. There exists $D=D(\Phi)\in (0,\infty)$ such that for  every $\varepsilon>0$, as $t\to \infty$,
    \[
    \P\left( Z_x(t)\leq 0 \text{ for some }x\in (\mut+t^{1/2+\varepsilon}, e^{D\sqrt t}]\right)\to 0.
    \]
\end{lemma}
\begin{proof}
    Fix $\varepsilon>0$ and let $D>0$ be a constant to be determined. For $z>\mut +t^{1/2+\varepsilon}$, consider the conservative coupling \eqref{Eq: conservative coupling} and write
    \begin{equation*}
    \enlt Z_z(t)=\enlt \E[Z_z(t)]+D_z^R(t)-D_z^B(t),
    \end{equation*}
    where $D_z^R(t)=\enlt\left(R_z(t)+P_z(t)-\E[R_z(t)+P_z(t)]\right)$, and $D_z^B(t)$ similarly defined for the blue and purple particles.
    By Lemma~\ref{Lemma: first moment estimate of ABRW Heaviside} with $\a=\sqrt t$ and using the monotonicity of $\E[Z_z(t)]$ in $z$ established in \eqref{Eq: Expectation of difference Z_v-Z_u}, there exists a constant $c>0$ such that for all sufficiently large $t$,
    \begin{equation*}
    \enlt \E[Z_z(t)]\geq c.
    \end{equation*}
    Thus, if $Z_z(t)\leq 0$, for some large $t$, then, necessarily
    \begin{equation}
        \label{Eq: fluctuations below zero}
    c+D_z^R(t)-D_z^B(t)\leq 0.
    \end{equation}
    It, therefore, suffices to show that $\{D_z^R(t)< -c/4\}\cup\{D_z^B(t)> c/4\}$ has probability tending to $0$. We start by determining the constant $D>0$ and show that $D_z^R(t)\geq -c/4$ for all $|z|\leq e^{D\sqrt t}$ with probability tending to $1$. 
    \begin{claim}
    \label{Claim: red fluctuations in middle regime}
        There exists $D\in (0,\infty)$ so that
        $
        \P\left(\exists z\in \Z , |z|\leq e^{D\sqrt t}\text{ s.t. }D_z^R(t)<-c/4\right)\to 0$.
        
    \end{claim}
    \begin{proof}[Proof of Claim~\ref{Claim: red fluctuations in middle regime}]
        Set $d:=c/4$ and let $s>0$ be a constant to be determined. Take $z\in\Z$ with $|z|\leq e^{D\sqrt t}$. Since $X<-d$ if and only if $e^{-sX}>e^{sd}$, we have, by Markov's Inequality,
        \begin{align}
        \P\Big(D^R_z(t)<-d\Big)
        \leq e^{-sd}\E\left[e^{-sD_z^R(t)}\right]
        =e^{-sd}\cdot e^{s\enlt \E[R_z(t)+P_z(t)]}\cdot \E[e^{-s\enlt (R_z(t)+P_z(t))}]. \label{Eq: E exponential red fluctuations}
        \end{align}
        The last factor in \eqref{Eq: E exponential red fluctuations} can be rewritten, using independence, as
        $
        \prod_{x\geq 0}\E[e^{-s\enlt X_{x,z}(t)}]
        $.
        Using the inequality $e^{-u}\leq 1-u+\frac{u^2}{2}$ for all $u\geq 0$, and then, the inequality $1+u\leq e^{u}$ for all $u\in \R$, we have
        \begin{align}
        \E\left[e^{-s\enlt (R_z(t)+P_z(t))}\right] 
        &\leq\prod_{x\geq 0}\left(1-s\enlt \E[X_{x,z}(t)]+\frac{s^2}{2}e^{-2\lambda t}\E[X_{x,z}(t)^2]\right)\notag\\
        &\leq e^{-s\enlt \E[R_z(t)+P_z(t)]}\cdot e^{s^2Ct^{-1/2}},\label{Eq: E exp -s*red in middle regime}
        \end{align}
        for some constant $C>0$ and large enough $t$, since $\sum_{x\geq 0}e^{-2\lambda t}\E[X_{x,z}(t)^2]=O(t^{-1/2})$ uniformly in $z$, by Proposition~\ref{Prop: Variance from [3]}. 
        The first factor in \eqref{Eq: E exp -s*red in middle regime} cancels out the second factor in \eqref{Eq: E exponential red fluctuations}, so $\P\left(D_z^R(t)<-d\right)\leq \exp\left(-sd+s^2Ct^{-1/2}\right)$ for large enough $t$. Minimizing over $s>0$ gives the bound 
        \[
        \P\Big(D_z^R(t)<-d\Big)\leq \exp\left(-\frac{d^2\sqrt t}{4C}\right).
        \] 
        The choice $D<c^2/(64C)$, followed by a union bound over the whole interval, yields 
        \[
        \P\left(\exists z\in \Z , |z|\leq e^{D\sqrt t}\text{ s.t. }D_z^R(t)<-c/4\right)
        \leq 2\exp\left(D\sqrt t-\frac{c^2\sqrt t}{64C}\right)\to0,
        \]
        as $t\to \infty$, which concludes the proof of the claim.
        \end{proof}
        
        Next, we show $D_z^B(t)\leq c/4$ for all $z>\mut+t^{1/2+\varepsilon}$, with probability tending to $1$. Here, we use the fact that $D_z^B(t)\leq \enlt\left(B_z(t)+P_z(t)\right)$ for all $z\in \Z$ and $t\geq 0$, since $\E[B_z(t)+P_z(t)]\geq 0$.
        Thus, it suffices to bound the probability of $\enlt(B_z(t)+P_z(t))> c/4$ for some $z>\mut+t^{1/2+\varepsilon}$. 
        \begin{claim}
        \label{Claim: Claim: blue fluctuations outer regime}
            As $t\to \infty$, $\P\left(\exists z\geq\mut+t^{1/2+\varepsilon}\text{ s.t. }\enlt (B_z(t)+P_z(t))>c/4\right)\to 0$.
        \end{claim}
        \begin{proof}[Proof of Claim~\ref{Claim: Claim: blue fluctuations outer regime}]
        Let $d:=c/4$. By a union bound, Markov's Inequality and Lemma~\ref{Lemma: Many-to-one}, the probability in the claim is at most
        \begin{align*}
        \sum_{z\ge\mut+t^{1/2+\varepsilon}}\frac{1}{d}\sum_{x\leq -1}\enlt \E[X_{x,z}(t)]
        =\frac{1}{d}\sum_{z\geq\mut+t^{1/2+\varepsilon}}\P(S_t>z)
        = \frac{1}{d}\E\left[(S_t-\mut-t^{1/2+\varepsilon})_+\right].
        \end{align*}
        We show $\E[(S_t-\mut-t^{1/2+\varepsilon})_+]\to0$ as $t\to \infty$. With $\hat S_t:=(S_t-\mut)/(\sigma \sqrt t)$ and $a_t:=t^{\varepsilon}\sigma^{-1}$,
        \[
        \E\left[(S_t-\mut-t^{1/2+\varepsilon})_+\right]
        =\sigma\sqrt t\E\left[\left(\hat S_t-a_t\right)_+\right]
        =\sigma \sqrt t\int_{a_t}^{\infty}\P(\hat S_t>x)dx,
        \]
        by $(\hat S_t-a_t)_+=\int_{a_t}^{\infty}\1_{\{\hat S_t>x\}}dx$ and Tonelli's Theorem. 
        
        Here, an ordinary Berry--Esseen estimate is insufficient, since its error bound $O(t^{-1/2})$ is uniform in $x$ and therefore not integrable over $[a_t,\infty)$. Instead, we use the non-uniform Berry--Esseen estimate from Neammanee \cite[Corollary 1.3]{neammanee2005ontheconstant}, whose error decays fast enough in $x$ to be integrable. It states that if $X_1,X_2,\dots$ are independent with zero means and finite third moments, and $\sum_{i=1}^nX_i$ has unit variance with distribution function $F_n(x)$, then, 
        \begin{equation}
        \label{Eq: non-uniform Berry--Esseen Theorem}
            \left|F_n(x)-\P(W\leq x)\right|\leq \frac{32}{(1+|x/4|)^3}\sum_{i=1}^n\E[|X_i|^3],\quad \text{where }W\sim N(0,1).
        \end{equation}
        We apply \eqref{Eq: non-uniform Berry--Esseen Theorem} with $X_i=(S_{ih}-S_{(i-1)h}-\mu h)/(\sigma\sqrt t)$, where $n=\lfloor t\rfloor$ and $h=t/n\in [1,2)$. Note that $X_i$ has the same law as $(S_h-\mu h)/(\sigma \sqrt t)$. In particular, $X_i$ has mean zero, since $\E[S_h]=\mu h$, and the absolute third moment
        \[
        \E[|X_i|^3]=\sigma^{-3}t^{-3/2}\E[|S_h-\mu h|^3]\leq Ct^{-3/2},
        \]
        for some constant $C>0$, since $\E[\triplenorm{\bphi}_3]<\infty$ and $h\leq 2$. Furthermore, $\hat S_t=\sum_{i=1}^nX_i$ has unit variance and $\sum_{i=1}^{n}\E[|X_i|^3]\leq Cnt^{-3/2}=O(t^{-1/2})$ so \eqref{Eq: non-uniform Berry--Esseen Theorem} yields for every $x\geq 0$ and some constant $D\in (0,\infty)$,
        \[
        \P(\hat S_t>x)\leq \P(W>x)+\frac{Dt^{-1/2}}{(4+x)^3},\quad \text{where }W\sim N(0,1).
        \]
        Thus, absorbing $\sigma$ into the constant $D$ and using $\E\left[(W-a_t)_+\right]\leq\E[W\1_{\{W>a_t\}}]$ followed by direct calculations of the integrals,
        \begin{align*}
            \E[(S_t-\mut-t^{1/2+\varepsilon})_+]
            &\leq \sigma \sqrt t\E\left[(W-a_t)_+\right]+D\int_{a_t}^{\infty}\frac{dx}{(4+x)^3}\\
            &\leq \frac{\sigma \sqrt t}{\sqrt{2\pi}}e^{-t^{2\varepsilon}/(2\sigma^2)}+D\frac{1}{2(4+t^{\varepsilon}/\sigma)^2}=O\!\left(t^{-2\varepsilon}\right),
        \end{align*}
        tending to 0 as $t\to \infty$, as required.
    \end{proof}
    Claim~\ref{Claim: red fluctuations in middle regime} and Claim~\ref{Claim: Claim: blue fluctuations outer regime} prove that the probability of there existing some $z\in (\mut+t^{1/2+\varepsilon},e^{D\sqrt t}]$ such that the event \eqref{Eq: fluctuations below zero} holds tends to $0$, as $t\to\infty$, which proves the lemma.
\end{proof}

In the last lemma, below, we cannot exclude the event of a site $x>e^{D\sqrt t}$ containing no particles. 
In fact, this event has positive probability, since we allow particles to die when branching, i.e.\ $\P(\varphi_0=0)>0$ is possible. 
However, this is not needed for the purpose of the current argument.
We remark that the lemma below is the only place in the article where we make explicit use of assumption~\eqref{Eq: E}.
\begin{lemma}
\label{Lemma: outer extremes}
    Assume \eqref{Eq: M} and additionally that \eqref{Eq: E} holds, i.e.\ $\sum_{x\in \Z} \exp\left(a(\log^+\!|x|)^2\right)\E[\varphi_x]<\infty$ for all $a>0$. For any constant $D>0$ we have, as $t\to \infty$,
    \[
    \P\left(Z_x(t)< 0 \text{ for some }x\geq e^{D\sqrt t}\right)\to 0.
    \]
\end{lemma}
\begin{proof}
   Fix $D>0$. Since $\{Z_z(t)<0\}\subseteq \{B_z(t)+P_z(t)>0\}$, it suffices to show, by Markov's Inequality, that $\sum_{z\geq e^{D\sqrt t}}\E[B_z(t)+P_z(t)]=o(1)$. 
   By \eqref{Eq: translation invariance in X}, \eqref{Eq: def p_j(t)}, and Lemma~\ref{Lemma: Many-to-one},
   \[
   \sum_{z\geq e^{D\sqrt t}}\E[B_z(t)+P_z(t)]=\elt \sum_{z\geq e^{D\sqrt t}}\P(S_t>z).
   \]
   Our goal is to show that the right-hand side is $o(1)$.
   We write $S_t=\sum_{i=1}^{N_t}J_i$ for $N_t\sim \text{Poisson}((\lambda+1)t)$ and $\P(J_i=x)=\P(J=x)=\E[\varphi_x]/(\lambda+1)$, $i\geq 1$, where $N_t$ and $J_i$ are independent. 
   We decompose the summand above in terms of $N_t$ as follows
   \begin{equation}
       \label{Eq: S big conditional on N}   
        \P\big(S_t>z\big)\leq \P\Big (\{S_t>z\}\cap\{N_t\leq t\sqrt z\}\Big )+\P\big(N_t> t\sqrt z\big).
   \end{equation}

   Towards summing the first term in \eqref{Eq: S big conditional on N} over $z$, we note that since $N_t\leq t\sqrt z$, at least one jump $J_i$ must exceed $\sqrt z/t$ for $S_t>z$ to occur. Thus, by a union bound,
   \[
   \sum_{z\geq e^{D\sqrt t}}\P\big(S_t>z,N_t\leq t\sqrt z\big)
   \leq \sum_{z\geq e^{D\sqrt t}}\,\sum_{i=1}^{t\sqrt z}\P\left(J_i>\sqrt z/t\right)
   \leq \sum_{z\geq e^{D\sqrt t}}t\sqrt z\P\left(J>\sqrt z /t\right).
   \]
   Letting $L_t:=e^{\frac{D}{2}\sqrt t}/t$, the sum above can be bounded by
   \[
   t\,\E\left[\1_{\{J>L_t\}}\sum_{e^{D\sqrt t}\leq z<J^2t^2}\sqrt z\right]
   \leq t^4\E\left[J^3\1_{\{J>L_t\}}\right]
   \leq t^4L_t^3e^{-a(\log L_t)^2}\E\left[e^{a(\log^+\!|J|)^2}\right],
   \]
   where the first inequality follows by bounding each of the at most $J^2t^2$ summands $\sqrt z$ by $Jt$, and the last inequality holds for sufficiently large $t$, since the function $x^3e^{-a(\log x)^2}$ is decreasing for $x\geq L_t$ when $L_t$ is large enough, and we are restricting to the event $J>L_t$.  
   By the explicit assumption of the lemma, we have $\E[e^{a(\log^+\!|J|)^2}]\leq C=C(a)\in (0,\infty)$. 
   Multiplying with $\elt$ gives
   \[
   \elt \sum_{z\geq e^{D\sqrt t}}\P\big(S_t>z,N_t\leq t\sqrt z\big)
   \leq C\exp\left(\Big(\lambda-\frac{aD^2}{4}\Big)t+o(t)\right),
   \]
   which tends to zero whenever $a>4\lambda/D^2$. 
   
   For the second term in \eqref{Eq: S big conditional on N}, we rely on the Poisson Chernoff bound, see e.g.\ \cite[Section 2.2]{boucheron2013concentration},
   \[
   \P\big(N_t>t\sqrt z\big) \leq \exp\left(-\frac{1}{4}t\sqrt z\log z\right),\quad \text{for large enough }t.
   \]
   We sum the probability above over $z\geq e^{D\sqrt t}$ and use an integral upper bound to obtain,
   \begin{align*}
   \elt \sum_{z\geq e^{D\sqrt t}}\P\big(N_t>t\sqrt z\big)
   &\leq \elt \left(e^{-\frac{1}{4}Dt^{3/2}e^{\frac{D}{2}\sqrt t}}+\int_{e^{D\sqrt t}}^\infty e^{-\frac{1}{4}t\sqrt z\log z}dz\right)\\
   &\leq o(1)+\elt\int_{e^{D\sqrt t}}^{\infty}z^{-t}dz\\
   &=o(1)+\elt e^{-(t-1)D\sqrt t}\frac{1}{t-1},
   \end{align*}
   for sufficiently large $t$, which tends to zero. By \eqref{Eq: S big conditional on N}, this concludes the proof of the lemma.
\end{proof}

We remark that the proof of the lemma above only uses $\E[e^{a(\log^+\!|J|)^2}]<\infty$ for the specific constant $a>4\lambda/D^2$. 
Lemma~\ref{Lemma: outer extremes} will be used in the proof of Theorem~\ref{Theorem: tightness of I_- and I_+}, and there, the constant $D=D(\Phi)$ will depend only on the offspring distribution.
Consequently, \eqref{Eq: E} can be slightly weakened to requiring $\sum_{x\in \Z}e^{a(\log^+\!|x|)^2}\E[\varphi_x]<\infty$ for some sufficiently large $a=a(\Phi)\in (0,\infty)$.

With the above lemmas in place, we are now ready to prove our first main result, implying that the ABRW started from the Heaviside initial configuration is ordered with probability tending to $1$.

\subsection{Proof of Theorem~\ref{Theorem: tightness of I_- and I_+}} 
First, we prove the statement under assumption~\eqref{Eq: M} alone.
Fix $\varepsilon\in (0,1/4)$.
By Lemmas~\ref{Lemma: small regime 1/2-epsilon to 1/2} and \ref{Lemma: middle part between sqrt t and exp sqrt}, there exists a constant $D_1=D_1(\Phi)>0$ such that, with probability tending to $1$, each site $x\in (\mut+t^{1/2-\varepsilon},e^{D_1\sqrt t}]$ is occupied by red particles.
By the corresponding results for red particles, there exists a constant $D_2=D_2(\Phi)>0$ such that, with probability tending to $1$, each site $x\in [-e^{D_2\sqrt t}, \mut-t^{1/2-\varepsilon})$ is occupied by blue particles.
By Proposition~\ref{Proposition: monotonicity inside window}, with probability tending to $1$, the signed number of particles $Z_x(t)$ is strictly increasing in $x$ throughout the interval $[\mut-t^{1/2-\varepsilon},\mut+t^{1/2-\varepsilon}]$.
Combining this with the two estimates above and taking $D=\min\{D_1,D_2\}$ proves the first part of the theorem.

Now suppose that \eqref{Eq: E} also holds. Then, Lemma~\ref{Lemma: outer extremes} ensures that the probability of finding a blue particle at a site to the right of $e^{D\sqrt t}$ tends to $0$ as $t\to \infty$.
The corresponding result for red particles to the left of $-e^{D\sqrt t}$ follows similarly.
Combining these estimates with the first part of the theorem, we conclude that, with probability tending to $1$, the configuration of particles is ordered, with at most one empty site between the rightmost blue particle and the leftmost red particle. 
Thus, 
\[
\P\big(I_+(t)-I_-(t)\in \{1,2\}\big)\to 1,\quad \text{as }t\to \infty.
\]
Consequently, under assumptions~\eqref{Eq: M} and \eqref{Eq: E}, the midpoint $I_t=(I_+(t)+I_-(t))/2$ can be interpreted as an interface separating the blue and red populations, with probability tending to $1$. \qed

\section{Proof of Theorem~\ref{Theorem: lower bound P of fluctuations}} 
\newcommand{\tildemathcal}[1]{\tilde{\mathcal{#1}}}
\newcommand{\bzeta}{\boldsymbol{\zeta}}
\label{Section: Proof of Theorem 1}
In this section we prove Theorem~\ref{Theorem: lower bound P of fluctuations}, which implies, together with Theorem~\ref{Theorem: tightness of I_- and I_+}, that the interface fluctuates on the scale $t^{1/4}$ around the deterministic drift line $\mut$ in the ABRW started with the Heaviside initial configuration $\bxi^*$. 
Theorem~\ref{Theorem: lower bound P of fluctuations} follows from the main result of this section, Theorem~\ref{Theorem: P Z_a neg order t14}, which shows that for any $a>0$ and large enough times, the site $\mut+at^{1/4}$ contains at least an order of $\elt t^{-1/4}$ blue particles with probability bounded away from zero. 
Note that this event implies, by definition, that $I_-(t)\geq \mut+at^{1/4}$.

Throughout the rest of this article, we let 
\[
\a:=at^{1/4}
\]
for an arbitrary constant $a>0$.
As mentioned above, the site of interest at time $t$ is $\mut+\a$.
\begin{theorem}
\label{Theorem: P Z_a neg order t14}
    Let $\mathcal{Z}(t)=(Z_z(t))_{z\in \Z}$ denote the ABRW started with the Heaviside initial configuration $\bxi^*$. Suppose that $\E[\triplenorm{\bphi}_3]<\infty$, $\E[\triplenorm{\bphi}_0^2]<\infty$, and $\E[\triplenorm{\bphi}_1^2]<\infty$.
    Then, for every $a>0$ there exist $c=c(a)>0$ and $T=T(a)\in (1,\infty)$ such that
    \[
    \P\left(\enlt Z_{\mut+\a}(t)<-ct^{-1/4}\right)\geq c, \quad \text{for all }t\geq T.
    \]
\end{theorem} 

To prove Theorem~\ref{Theorem: P Z_a neg order t14}, we first introduce an enhanced coupling that allows us to compare ABRWs started with different initial configurations. 
We then define an auxiliary process $\tildemathcal{Z}(t)$ by removing the initial particles from an interval around the origin and suppressing all annihilations during an early time interval $[0,1]$. 
Since annihilations are suppressed during $[0,1]$, distinct initial particles evolve independently of each other during these times.
We select $\Theta(\sqrt t)$ disjoint pairs, each consisting of one red and one blue initial particle which have a chance of influencing the process at site $\mut+\a$ by time $t$. 
For each pair $j$, we define $\zeta_j$ to be the difference between the indicator random variable that the red particle has branched by time $1$ and the indicator random variable that the blue particle has branched by time $1$.
We express the conditional expectation of $\enlt \tilde Z_{\mut+\a}(t)$, given the $\zeta_j$, as a weighted sum of the variables $\zeta_j$ plus an error term.
We apply a Central Limit Theorem to this sum and then a conditional version of the Paley--Zygmund Inequality to obtain the desired bound in Theorem~\ref{Theorem: P Z_a neg order t14} for $\tildemathcal{Z}(t)$. 
Then, we transfer this bound from the modified to the original process in two steps.
First, by choosing the initial hole around the origin sufficiently wide, we make the probability of an annihilation during $[0,1]$ arbitrarily small.
Second, the contribution from the removed initial particles is shown to be negligible in the original process on the scale $\elt t^{-1/4}$.

\subsection{Enhanced coupling}
\label{Subsection: enhanced coupling}
To be able to compare ABRWs starting with different initial configurations, we require a more enhanced coupling than the one described in Section~\ref{Subsection: conservative coupling}. 
Following the construction in \cite{ahlberg2019competition}, we first couple two versions of the ABRW, one started with some ordered initial configuration, and the other started with the same configuration except with one initial particle removed. 
This coupling allows us to realize three processes on the same probability space: the original ABRW, the ABRW started with one initial particle removed, and the monochromatic BRW describing the evolution of the removed particle. 
The construction allows us to see the difference between the two ABRWs caused by the removed initial particle. We will apply this construction but removing not only one but many particles, effectively using the lemma below many times. 

Fix an ordered initial configuration $\bxi\in \{-1,0,1\}^{\Z}$ and consider the ABRW $\mathcal{Z}(t,\bxi)$. 
We start by using the conservative coupling described in Section~\ref{Subsection: conservative coupling} in which red and blue are merged into purple particles instead of annihilating each other. 
Next, we add that each particle can either be \emph{marked} or \emph{unmarked}. 
By the construction below, the marked particles can only be either red and/or purple, or blue and/or purple, but never red and blue at the same time. 
Thus, the color of the marked particles is decided by the color of the first marked particle. 
The red, blue, and purple particles will interact as in the conservative coupling, while the marks evolve according to the rules below.
\begin{enumerate}[(i)]
    \item Mark one initial particle;
    \item Suppose that the first marked particle is red, in which case no blue particle will ever be marked. If the first marked particle is blue, interchange red and blue below;
    \item When a marked particle branches, its offspring are also marked;
    \item Marked red particles do not interact with unmarked red or unmarked purple particles; 
    \item When a marked red merges with an unmarked blue, the resulting purple particle is marked;
    \begin{center}
    \redballmark + \blueball\ = \purpleballmark\
    \end{center}
    
    \item The marks prefer red over purple. If a marked purple particle is at the same site as an unmarked red particle, then the mark will immediately be transferred from the purple particle to the red particle. In other words, a marked purple particle and an unmarked red particle form an unmarked purple particle and a marked red particle.
    \begin{center}
    \redball\ + \purpleballmark = \redballmark + \purpleball
    \end{center}
\end{enumerate}

Let $R^*_z(t)$, $B^*_z(t)$, and $P^*_z(t)$ denote the number of marked red, blue, and purple particles, respectively, and let $R^\circ_z(t)$, $B^\circ_z(t)$, and $P^\circ_z(t)$ denote the number of unmarked red, blue, and purple particles, respectively, at site $z\in \Z$. 
By the construction above, one of $R^*_z(t)$ and $B^*_z(t)$ will be zero for all $t\geq 0$. 
Recall that $Z_z(t,\bxi)=R_z(t)-B_z(t)$, and let
\[
Z^*_z(t):=R^*_z(t)+B^*_z(t)+P^*_z(t),\quad \text{and}\quad \mathcal{Z}^*(t):=(Z^*_z(t))_{z\in \Z},
\]
count the total number of marked particles at site $z$. Let $\mathcal{A}_R$ and $\mathcal{A}_B$ denote the events that the first marked particle is red and blue, respectively. Then, define
\[
Z_z^\circ(t):=R^\circ_z(t)-B^\circ_z(t)+(\1_{\mathcal{A}_B}-\1_{\mathcal{A}_R})P^*_z(t),\quad \text{and} \quad \mathcal{Z}^\circ(t)=(Z^\circ_z(t))_{z\in \Z}.
\]
Note that we have,
\[
\mathcal{Z}(t,\bxi)=\mathcal{Z}^\circ(t)+(\1_{\mathcal{A}_R}-\1_{\mathcal{A}_B})\mathcal{Z}^*(t),
\]
which entails that $\mathcal{Z}(t,\bxi)$ can be decomposed into an unmarked and a marked process. The distributional properties of $\mathcal{Z}^\circ(t)$ and $\mathcal{Z}^*(t)$ are explained in the following lemma.

\begin{lemma}
\label{Lemma: enhanced coupling}
    Consider the enhanced coupling of the ABRW started with an ordered configuration $\bxi=(\xi_z)_{z\in \Z}\in \{-1,0,1\}^{\Z}$. Suppose that the single marked initial particle is positioned at site $x\in \Z$.
    \begin{enumerate}
        \item The law of $(\mathcal{Z}(t,\bxi))_{t\geq 0}$ equals the law of the ABRW started from $\bxi$.
        \item The law of $(\mathcal{Z}^\circ(t))_{t\geq 0}$ equals the law of the ABRW started from $\bxi^{-x}=(\xi^{-x}_z)_{z\in \Z}$ where 
        \[
        \xi^{-x}_z=\begin{cases}
            \xi_z   &z\neq x,\\
            0       &z=x,
        \end{cases}
        \]
        i.e.\ the same initial configuration but where the initial particle at $x$ is removed.
         \item The law of $(\mathcal{Z}^*(t))_{t\geq 0}$ equals the law of the monochromatic BRW $(\mathcal{X}_x(t))_{t\geq 0}$ started with a single particle at site $x$.
    \end{enumerate}
\end{lemma}
\begin{proof}
    The lemma follows immediately from the construction above, since the particles' residual lifetimes are independent and identically distributed and hence exchangeable. 
    Note that (i)-(v) are sufficient for $(\mathcal{Z}^*(t))_{t\geq 0}$ to have the wanted distribution, and that (vi) is needed, in addition, for $(\mathcal{Z}^\circ(t))_{t\geq 0}$ to equal the desired ABRW, in law.
\end{proof}

We now use Lemma~\ref{Lemma: enhanced coupling} to see the effect of removing, possibly infinitely, many initial particles. 

\begin{lemma}
\label{Lemma: enhanced coupling E difference between two ABRWs}
    Let $\bxi=(\xi_x)_{x\in \Z}\in \{-1,0,1\}^{\Z}$ be an ordered initial configuration and let 
    \[
    D\subseteq \{x\in \Z:\xi_x\neq 0\}.
    \]
    Let $\bxi^D=(\xi^D_x)_{x\in \Z}$ be obtained from $\bxi$ by removing the particles at the sites in $D$, that is,
    \[
    \xi_x^D=\begin{cases}
        \xi_x&\text{if }x\notin D,\\
        0&\text{if }x\in D.        
    \end{cases}
    \]
    Then, for every $z\in \Z$ and $t\geq 0$,
    \begin{equation}
        \label{Eq: expect removed particles}
        \E\left[\enlt\left|Z_{z}(t,\bxi)-Z_z(t,\bxi^D)\right|\right]\leq \sum_{x\in D}p_{z-x}(t).
    \end{equation}
\end{lemma}
\begin{proof}
    Fix a time $t\geq 0$ and a site $z\in \Z$. 
    The result is immediate if $D=\emptyset$. 
    Otherwise, suppose first that $D$ is finite and write $D=\{x_1,\dots,x_m\}$ for some $m\geq 1$. 
    For $k\in \{0,\dots, m\}$ let $\bxi^{k}$ denote the configuration obtained from $\bxi$ by removing the particles at $x_1, \dots x_k$. 
    Thus, $\bxi^0=\bxi$ and $\bxi^{m}=\bxi^D$.
    By the triangle inequality, we have
    \[
    \E\left[\enlt\left|Z_{z}(t,\bxi)-Z_z(t,\bxi^D)\right|\right]
    \leq \sum_{k=1}^m\E\left[\enlt\left|Z_{z}(t,\bxi^{k-1})-Z_z(t,\bxi^k)\right|\right].
    \]
    Take $k\in \{1,\dots, m\}$ and consider the enhanced coupling for $\mathcal{Z}(t,\bxi^{k-1})$ marking the initial particle at site $x_k$. 
    Lemma~\ref{Lemma: enhanced coupling} gives
    \[
    \mathcal{Z}(t,\bxi^{k-1})=\mathcal{Z}^{\circ,k}(t)+\xi_{x_k}\mathcal{Z}^{*,k}(t),
    \]
    where $(\mathcal{Z}^{\circ, k}(t))_{t\geq 0}$ is the unmarked process with the same law as $\mathcal{Z}(t,\bxi^k)_{t\geq 0}$, and $(\mathcal{Z}^{*,k}(t))_{t\geq 0}$ is the marked process which has the same law as the monochromatic BRW $(\mathcal{X}_{x_k}(t))_{t\geq 0}$ started with one particle at $x_k$.
    Since $|\xi_{x_k}|\leq 1$,
    \[
    \left|\mathcal{Z}(t,\bxi^{k-1})-\mathcal{Z}^{\circ,k}(t)\right|\leq \mathcal{Z}^{*,k}(t).
    \]
    Multiplying by $\enlt$ and taking expectations, we obtain the upper bound $p_{z-x_k}(t)$ at each site $z$, by \eqref{Eq: translation invariance in X} and \eqref{Eq: def p_j(t)}.
    Summing these bounds over $k=1,\dots, m$ yields \eqref{Eq: expect removed particles}.

    If $D$ is infinite, then for $R>0$ set $\bxi^{\leq R}$ and $\bxi^{D,\leq R}$ to be the truncations of $\bxi$ and $\bxi^D$ to the interval $[-R,R]$, respectively. More precisely, we let
    \[
    \xi_x^{\leq R}=\1_{\{|x|\leq R\}}\xi_x,
    \quad \text{and}\quad 
    \xi_x^{D,\leq R}=\1_{\{|x|\leq R\}}\xi^D_x,\quad \text{for }x\in \Z.
    \]
    Then, $\bxi^{D,\leq R}$ is obtained from $\bxi^{\leq R}$ by deleting the particles in the finite set $D_R=D\cap [-R,R]$. Hence, by the finite case above,
    \[
    \E\left[\enlt\left|Z_z(t,\bxi^{\leq R})-Z_z(t,\bxi^{D,\leq R})\right|\right]\leq \sum_{x\in D_R}p_{z-x}(t).
    \]
    Now, the well-posedness result in Lemma~\ref{Lemma: well-defined} gives
    \[
    Z_z(t,\bxi^{\leq R})\to Z_z(t,\bxi),
    \quad \text{and}\quad
    Z_z(t,\bxi^{D,\leq R})\to Z_z(t,\bxi^D), \quad \text{almost surely, as }R\to \infty.
    \]
    Thus, Fatou's Lemma gives
    \begin{align*}
    \E\left[\enlt\left|Z_z(t,\bxi)-Z_z(t,\bxi^{D})\right|\right]
    &\leq \liminf_{R\to \infty}\E\left[\enlt\left|Z_z(t,\bxi^{\leq R})-Z_z(t,\bxi^{D,\leq R})\right|\right]\\
    &\leq \lim_{R\to \infty}\sum_{x\in D_R}p_{z-x}(t)\\
    &=\sum_{x\in D}p_{z-x}(t),
    \end{align*}
    where the last equality holds by monotone convergence, as required.
\end{proof}

With the enhanced coupling in place, the comparison between ABRWs started from different initial configurations is done by applying results from Section~\ref{Subsection: conseq of asymp expr p_j} to sums of the functions $p_j(t)$.

\subsection{Auxiliary processes and comparison estimates}
We will work with and compare three ABRWs. First, there is the main object of this article, the ABRW $\mathcal{Z}(t,\bxi^*)$ started with the Heaviside initial configuration $\bxi^*$, recall Figure~\ref{fig: initial config main ABRW}. As a shorthand, we denote this process by $\mathcal{Z}(t)=(Z_z(t))_{z\in \Z}$.

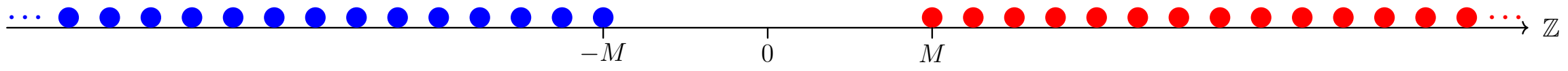
\begin{figure}[H]
    \centering
    \scalebox{0.5}{\begin{tikzpicture}[line cap=round, line join=round]

\def\dx{0.8}      
\def\R{2mm}       
\def\ticklen{2mm}
\def\labely{-5mm}
\def\Msite{4}     

\pgfmathsetmacro{\xmin}{-18.5*\dx}
\pgfmathsetmacro{\xmax}{18.5*\dx}
\pgfmathtruncatemacro{\minusMsite}{-\Msite}

\draw[->, line width=0.9pt] (\xmin,0) -- (\xmax,0);
\node[anchor=west, font=\Large] at (\xmax+0.15,0) {$\mathbb{Z}$};

\foreach \k in {-17,...,\minusMsite}{
    \pgfmathsetmacro{\x}{\k*\dx}
    \fill[blue] (\x,\R) circle[radius=\R];
}

\foreach \k in {\Msite,...,17}{
    \pgfmathsetmacro{\x}{\k*\dx}
    \fill[red] (\x,\R) circle[radius=\R];
}

\node[blue, font=\Large] at ({-18*\dx},\R) {$\boldsymbol{\cdots}$};
\node[red,  font=\Large] at ({18*\dx},\R) {$\boldsymbol{\cdots}$};

\foreach \k in {\minusMsite,0,\Msite}{
    \draw[line width=0.9pt]
        ({\k*\dx},0) -- ({\k*\dx},-\ticklen);
}


\node[font=\Large] at ({-\Msite*\dx},\labely) {$-M$};
\node[font=\Large] at (0,\labely) {$0$};
\node[font=\Large] at ({\Msite*\dx},\labely) {$M$};

\end{tikzpicture}}
    \caption{The hole initial configuration $\bxi^{\geq M}=\mathcal{Z}^{M}(0)$.}
    \label{fig: hole initial configuration}
\end{figure}

Secondly, for a fixed integer $M>0$ to be determined, we define $\mathcal{Z}^{M}(t)=(Z^M_z(t))_{z\in \Z}$ to be the ABRW $\mathcal{Z}(t,\bxi^{\geq M})$ started with the \emph{hole initial configuration} $\bxi^{\geq M}$, defined as
\begin{equation*}
\xi_x^{\geq M}:=\begin{cases}
1&\text{if }x\geq M,\\
-1&\text{if }x\leq -M,\\
0&\text{otherwise}.
\end{cases}
\end{equation*}
That is, we have removed the red and blue initial particles at sites in the interval $(-M,M)$ from $\bxi^*$, see Figure~\ref{fig: hole initial configuration} for an illustration. 
A crucial fact that we will use is the following: if $\mathcal{Z}^M(t)$ is negative of order $\elt t^{-1/4}$ with some probability, then $\mathcal{Z}(t)$ will also be negative of the same order by at least the same probability minus a small error that goes to 0 as $t\to \infty$. This fact is proven in the lemma below, using the enhanced coupling from Section~\ref{Subsection: enhanced coupling}.
\begin{lemma}
\label{Lemma: Z and Z^M close}
    Suppose that $\E[\triplenorm{\bphi}_3]<\infty$ and fix an integer $M>0$. 
    For all $\varepsilon>0$, $a>0$, and $C>0$ there exists a time $T=T(\varepsilon,C,M)<\infty$ such that
    \[
    \P\left(\enlt Z_{\mut+\a}(t)<-\frac{C}{2}t^{-1/4}\right) \geq \P\left(\enlt Z^M_{\mut+\a}(t)<-Ct^{-1/4}\right)-\varepsilon, \quad \text{for all }t\geq T.
    \]
\end{lemma}
\begin{proof}
    Fix $M>0$, $\varepsilon>0$, $a>0$ and $C>0$. Let $D=\{-M+1,\dots, M-1\}$. Since $\bxi^{\geq M}$ can be obtained from $\bxi^*$ by removing the particles at the sites in $D$, we have, by Lemma~\ref{Lemma: enhanced coupling E difference between two ABRWs}, for every $z\in \Z$,
    \begin{equation}
        \label{Eq: E difference Z and Z^M}
    \E\Big[\enlt\left|Z_z(t)-Z^{M}_z(t)\right|\Big]\leq \sum_{x=-M+1}^{M-1}p_{z-x}(t).
    \end{equation}
    Set $z=\mut +\a$. Then,
    \[
    \P\left(\enlt Z_z(t)<-\frac{C}{2}t^{-1/4}\right)
    \geq \P\left(\enlt Z_z^M(t)<-Ct^{-1/4}\right)
    -\P\left(\enlt \left|Z_z(t)-Z^M_z(t)\right|\geq \frac{C}{2}t^{-1/4}\right).
    \]
    By Markov's Inequality and \eqref{Eq: E difference Z and Z^M},
    \begin{equation}
        \label{Eq: Prob Z and Z^M differs much}
    \P\left(\enlt \left|Z_z(t)-Z^M_z(t)\right|\geq \frac{C}{2}t^{-1/4}\right)\leq \frac{2}{C}t^{1/4}\sum_{x=-M+1}^{M-1}p_{\mut+\a+x}(t).
    \end{equation}
    Corollary~\ref{Cor: crude comparison estimates p_j, p_-j and p_0} (iv) gives constants $c_1>0$ and $T_1<\infty$ such that the right-hand side of \eqref{Eq: Prob Z and Z^M differs much} is at most $c_1t^{-1/4}/C$ for $t\geq T_1$, where we have absorbed the factor $2(2M-1)$ into the constant $c_1$. This in turn is less than $\varepsilon$ for all $t\geq T:=\max\{T_1,(c_1\varepsilon^{-1}C^{-1})^4\}$.
\end{proof}

We will also need the following second-moment estimate on $\mathcal{Z}^M(t)$.
\begin{lemma}
    \label{Lemma: second moment hole ABRW upper bound}
    Suppose $\E[\triplenorm{\bphi}_3]<\infty$, $\E[\triplenorm{\bphi}_0^2]<\infty$, $\E[\triplenorm{\bphi}_1^2]<\infty$, and fix an integer $M>0$. 
    For any $a>0$ there exist a constant $C=C(a)>0$ and a time $T=T(a,M)<\infty$ such that 
    \[
    \E\left[\left(e^{-\lambda t}Z_{\mut+\a}^M(t)\right)^2 \right]\leq Ct^{-1/2},\quad \text{for all }t\geq T.
    \]
\end{lemma}
\begin{proof}
    Fix $a>0$. 
    By \eqref{Eq: E difference Z and Z^M} and Corollary~\ref{Cor: crude comparison estimates p_j, p_-j and p_0} (iv),
    \[
    \E\big[\enlt Z_{\mut+\a}^M(t)\big]=\E\big [\enlt Z_{\mut+\a}(t)\big]+O\!\left(t^{-1/2}\right),
    \]
    which is $\Theta(t^{-1/4})$ by Lemma~\ref{Lemma: first moment estimate of ABRW Heaviside}.
    The argument establishing \eqref{Eq: variance of ABRW} can be derived for any ordered initial configuration with at most one particle per site, hence also for $\bxi^{\geq M}$. Thus, $\Var(\enlt Z^M_{\mut+\a}(t))=O(t^{-1/2})$, which together with the first-moment estimate concludes the proof.
\end{proof}

\begin{figure}[H]
    \centering
    \scalebox{0.7}{\begin{tikzpicture}[>=stealth, line cap=round, line join=round]

\def\xmin{-8.6}
\def\xmax{9.6}
\def\ytop{2.05}
\def\tmax{2.55}
\def\yone{1.35}

\fill[blue!65]
(\xmin,0)
-- plot[domain=0:\ytop, samples=180, variable=\y]
({-0.12 - 1.05*exp(-((\y-0.78)/0.30)^2) + 1.14*(\y/\ytop)^1.90 + 0.05*sin(520*\y)}, {\y})
-- (\xmin,\ytop)
-- cycle;

\fill[red!65]
plot[domain=0:\ytop, samples=180, variable=\y]
({-0.12 - 1.05*exp(-((\y-0.78)/0.30)^2) + 1.14*(\y/\ytop)^1.90 + 0.05*sin(520*\y)}, {\y})
-- (\xmax,\ytop)
-- (\xmax,0)
-- cycle;


\draw[thick,->] (\xmin,0) -- (\xmax,0);
\node[anchor=west, font=\Large] at (\xmax+0.08,0) {$\mathbb{Z}$};

\draw[dashed, thick,->] (0,0) -- (0,\tmax);
\node[above] at (0,\tmax) {$t$};

\draw[line width=1pt] (-0.08,\yone) -- (0.08,\yone);
\node[left] at (-0.12,\yone) {$1$};

\node[below] at (0,0) {$0$};
\node at (3.9,0.90) {$\mathcal{Z}(t)$};

\end{tikzpicture}}\vspace{0.1cm}
    \scalebox{0.7}{\begin{tikzpicture}[>=stealth, line cap=round, line join=round]

\def\xmin{-8.6}
\def\xmax{9.6}
\def\ytop{2.05}
\def\tmax{2.55}
\def\yone{1.35}
\def\M{2.75}
\def\ykiss{1}
\def\dmax{2.85}


\fill[blue!65]
(\xmin,0)
-- plot[domain=0:\ytop, samples=220, variable=\y]
({(-0.12 - 0.92*exp(-((\y-0.72)/0.26)^2) + 0.95*(\y/\ytop)^1.92 + 0.055*sin(430*\y))
 - (\dmax*(max(0,1-\y/\ykiss))^2)}, {\y})
-- (\xmin,\ytop)
-- cycle;

\fill[red!65]
plot[domain=0:\ytop, samples=220, variable=\y]
({(-0.12 - 0.92*exp(-((\y-0.72)/0.26)^2) + 0.95*(\y/\ytop)^1.92 + 0.055*sin(430*\y))
 + (\dmax*(max(0,1-\y/\ykiss))^2)}, {\y})
-- (\xmax,\ytop)
-- (\xmax,0)
-- cycle;


\draw[thick,->] (\xmin,0) -- (\xmax,0);
\node[anchor=west, font=\Large] at (\xmax+0.08,0) {$\mathbb{Z}$};

\draw[dashed, thick,->] (0,0) -- (0,\tmax);
\node[above] at (0,\tmax) {$t$};

\draw[line width=1pt] (-0.08,\yone) -- (0.08,\yone);
\node[left] at (-0.12,\yone) {$1$};

\draw[line width=1pt] (-\M,-0.08) -- (-\M,0.0);
\draw[line width=1pt] (0,-0.08) -- (0,0.0);
\draw[line width=1pt] (\M,-0.08) -- (\M,0.0);

\node[below] at (-\M,0) {$-M$};
\node[below] at (0,0) {$0$};
\node[below] at (\M,0) {$M$};

\node at (4.0,0.90) {$\mathcal{Z}^{M}(t)$};

\end{tikzpicture}}\vspace{0.1cm}
    \scalebox{0.7}{\begin{tikzpicture}[>=stealth, line cap=round, line join=round]

\def\xmin{-8.6}
\def\xmax{9.6}
\def\ytop{2.05}
\def\tmax{2.55}
\def\yone{1.35}

\def\M{2.75}
\def\ymeet{0.62}
\coordinate (contact) at (-0.48,\ymeet);

\fill[red!65] (\M,0)
  .. controls (2.37,0.12) and (1.86,0.12) .. (1.48,0.25)
  .. controls (1.03,0.41) and (0.25,0.37) .. (contact)
  -- (\xmin,\ymeet) -- (\xmin,\ytop)
  -- (\xmax,\ytop) -- (\xmax,0) -- cycle;

\fill[blue!65] (\xmin,0) -- (-\M,0)
  .. controls (-2.47,0.14) and (-1.84,0.12) .. (-1.54,0.26)
  .. controls (-1.23,0.41) and (-0.84,0.44) .. (contact)
  .. controls (-0.69,0.78) and (-0.31,0.91) .. (0.08,1.05)
  .. controls (0.43,1.17) and (0.29,1.24) .. (0.40,\yone)
  .. controls (0.55,1.50) and (0.45,1.60) .. (0.67,1.76)
  .. controls (0.80,1.86) and (0.90,1.94) .. (0.92,\ytop)
  -- (\xmin,\ytop) -- cycle;

\colorlet{abrwoverlap}{blue!50!red}
\fill[abrwoverlap!76]
  (contact)
  .. controls (-0.76,0.73) and (-0.70,0.85) .. (-0.98,0.98)
  .. controls (-1.20,1.08) and (-1.36,1.08) .. (-1.55,\yone)
  -- (2.35,\yone)
  .. controls (1.90,1.15) and (1.38,1.24) .. (0.96,1.01)
  .. controls (0.57,0.80) and (-0.01,0.89) .. (contact)
  -- cycle;

\draw[thick,->] (\xmin,0) -- (\xmax,0);
\node[anchor=west, font=\Large] at (\xmax+0.08,0) {$\mathbb{Z}$};

\draw[dashed, thick,->] (0,0) -- (0,\tmax);
\node[above] at (0,\tmax) {$t$};

\draw[line width=1pt] (-0.08,\yone) -- (0.08,\yone);
\node[left] at (-0.12,\yone) {$1$};

\draw[line width=1pt] (-\M,-0.08) -- (-\M,0.0);
\draw[line width=1pt] (0,-0.08) -- (0,0.0);
\draw[line width=1pt] (\M,-0.08) -- (\M,0.0);

\node[below] at (-\M,0) {$-M$};
\node[below] at (0,0) {$0$};
\node[below] at (\M,0) {$M$};

\node at (4.0,0.90) {$\widetilde{\mathcal{Z}}(t)$};

\end{tikzpicture}%
}\vspace{0.1cm}

    \caption{Typical behaviors of the three ABRWs $\mathcal{Z}(t)$, $\mathcal{Z}^M(t)$, and $\tildemathcal{Z}(t)$ used in this section. Note that $\mathcal{Z}^M(t)$ and $\tildemathcal{Z}(t)$ start from the same configuration but that there are no annihilations in $\tildemathcal{Z}(t)$ before time $1$. The purple color indicates sites occupied by both red and blue particles.}
    \label{fig: three ABRWs}
\end{figure}
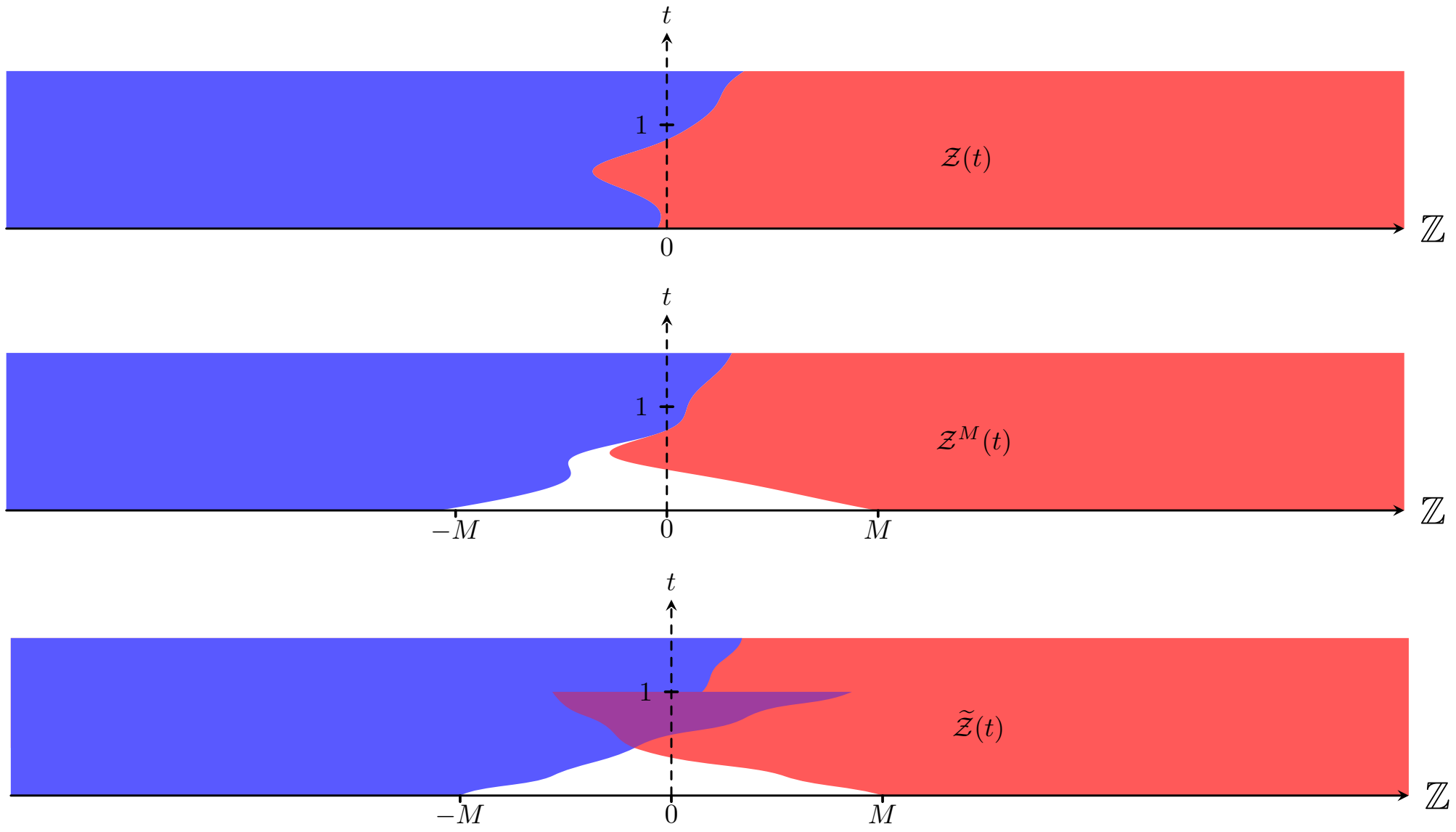

The third and last ABRW that we will consider is denoted by $\tildemathcal{Z}(t)=(\tilde Z_z(t))_{z\in \Z}$ and is started with the hole configuration $\bxi^{\geq M}$, i.e.\ the same as $\mathcal{Z}^M(t)$, but for which we allow \textit{no annihilations during the time interval $[0,1]$}. To be more explicit, we consider the conservative coupling $\tildemathcal{Z}(t)=\mathcal{R}(t)+\mathcal{P}(t)-(\mathcal{B}(t)+\mathcal{P}(t))$ from Section~\ref{Subsection: conservative coupling}. 
What we assume is that during the times in $[0,1]$, the red process $(\mathcal{R}(t)+\mathcal{P}(t))_{t\in [0,1]}$ and the blue process $(\mathcal{B}(t)+\mathcal{P}(t))_{t\in [0,1]}$ have the joint law of two independent monochromatic BRWs, which in particular implies that $P_z(t)=0$ for all $t\in [0,1]$ and $z\in \Z$. 
It also implies that if a blue and a red particle happen to be at the same site at some time before $t=1$, they will simply coexist there without annihilating each other. 
At times $t>1$, we allow annihilations, just as in the ordinary ABRW. This means that any two opposite colored particles at the same site will now annihilate each other, according to the rules in Section~\ref{Subsection: conservative coupling}. In particular, this means that if there are more particles to be annihilated, we select them according to the lexicographical ordering of their labels.
Note that the second-moment estimate in Lemma~\ref{Lemma: second moment hole ABRW upper bound} also holds for the modified process $\tildemathcal{Z}(t)$, since suppressing annihilations does not affect the marginal laws of the two monochromatic BRWs in the conservative coupling.
In Figure~\ref{fig: three ABRWs} we have depicted typical behaviors of the three ABRWs $\mathcal{Z}(t)$, $\mathcal{Z}^M(t)$, and $\tildemathcal{Z}(t)$.  

The reason for introducing the processes above is that we will first prove that the conclusion of Theorem~\ref{Theorem: P Z_a neg order t14} holds for the process $\tildemathcal{Z}(t)$ and then use $\mathcal{Z}^M(t)$ as an intermediate step to transfer this property to $\mathcal{Z}(t)$. 
We have already seen that $\mathcal{Z}^M(t)$ and $\mathcal{Z}(t)$ are likely to be negative of the same order at site $\mut+\a$. 
Next, we show that the same is true for $\mathcal{Z}^M(t)$ and $\tildemathcal{Z}(t)$. 
Because $\mathcal{Z}^M(t)$ starts from the same configuration as $\tildemathcal{Z}(t)$, we have that on the event that there are no annihilations in $\mathcal{Z}^M(t)$ during the time interval $[0,1]$, these two processes are identical. 
The red and blue particles are initially separated by a distance $2M$ in $\mathcal{Z}^M(t)$, so it would seem unlikely, for large $M$, that the red population will have time to reach the blue population by time $1$, and vice versa. 
If so, we should see no annihilations before time $1$ in $\mathcal{Z}^M(t)$. 
The proof of the following lemma shows that we can choose the constant $M>0$ large enough so that this behavior happens with probability arbitrarily close to $1$, and thus that $\mathcal{Z}^M(t)$ and $\tildemathcal{Z}(t)$ are identical with probability close to $1$. 
The relevant event for our purposes is whether the processes at the site $\mut+\a$ are negative of order $\elt t^{-1/4}$, and we therefore formulate the lemma below in terms of this event. 

\begin{lemma}
\label{Lemma: Z^M and tilde Z close}
    Assume that $\E[\triplenorm{\bphi}_3]<\infty$. For every $\varepsilon>0$ there exists an $M=M(\varepsilon)>0$ such that for all $a>0$ and $C>0$
    \[
    \P\left(\enlt Z^M_{\mut+\a}(t)<-Ct^{-1/4}\right)\geq \P\left(\enlt \tilde{Z}_{\mut+\a}(t)<-Ct^{-1/4}\right)-\varepsilon, \quad \text{for all }t>0.
    \]
\end{lemma}
\begin{proof}
    Fix $\varepsilon>0$ and define $\mathcal{C}=\mathcal{C}(M)$ to be the event, in $\mathcal{Z}^M(t)$, that at all times in $[0,1]$, no descendant of an initial red particle in $[M,\infty)$ is born at a site in $(-\infty,1]$, and no descendant of an initial blue particle in $(-\infty,-M]$ is born at a site in $[-1,\infty)$.
    We show that there exists an integer $M=M(\varepsilon)\geq1$, independent of $t$, such that $\P(\mathcal{C})\geq 1-\varepsilon$. Moreover, on the event $\mathcal{C}$, no annihilations occur in $\mathcal{Z}^M(t)$ during the time interval $[0,1]$.
    
    By \eqref{Eq: conservative coupling}, we write $\mathcal{Z}^M(t)=\mathcal{R}(t)+\mathcal{P}(t)-(\mathcal{B}(t)+\mathcal{P}(t))$.  Let $N_M^+$ be the number of descendants in $\mathcal{R}(t)+\mathcal{P}(t)$ that are born at sites in $(-\infty, 1]$ during $[0,1]$. Similarly, let $N_M^-$ be the number of descendants in $\mathcal{B}(t)+\mathcal{P}(t)$ that are born at sites in $[-1, \infty)$ during $[0,1]$. Set $N_M:=N_M^++N_M^-$. Note that $\mathcal{C}^c\subseteq \{N_M>0\}$, and therefore, by Markov's Inequality 
    \[
    \P(\mathcal{C}^c)\leq \P(N_M>0)\leq \E[N_M]\to 0,\quad \text{as }M\to \infty.
    \]
    The convergence follows from Lemma~\ref{Lemma: finitely many crossing to other side monochromatic} because letting $D_x(1)$ be the cumulative number of descendants of the initial particle at site $x\in [M,\infty)\subseteq [1,\infty)$ that are born at sites in $(-\infty,1]$ during $[0,1]$, we have $\sum_{x\geq 0}\E[D_x(1)]<\infty$ by the proof of that lemma. Thus, the tail of the sum must converge to zero, that is $\E[N_M^+]=\sum_{x\geq M}\E[D_x(1)]\to 0$ as $M\to \infty$. The case for $N^-_M$ is analogous.

    On the event $\mathcal{C}$, all red particles are located at sites in $[1,\infty)$ and all blue particles are located at sites in $(-\infty,-1]$ during $[0,1]$. That is, they remain separated throughout this whole time interval, and no annihilations can occur. Thus, on $\mathcal{C}$ the processes $\mathcal{Z}^M(t)$ and $\tildemathcal{Z}(t)$ are identical for all $t\geq 0$.

    For an arbitrary $a>0$, $C>0$, and $t>0$, let $\mathcal{A}_t$ and $\tildemathcal{A}_t$ be the events $\{\enlt Z^M_{\mut+\a}(t)<-Ct^{-1/4}\}$ and $\{\enlt \tilde{Z}_{\mut+\a}(t)<-Ct^{-1/4}\}$, respectively. Since $\P(\mathcal{A}_t\cap\mathcal{C})=\P(\tildemathcal{A}_t\cap \mathcal{C})$ and $\P(\mathcal{C})\ge 1-\varepsilon$,
    \[
    \P(\tildemathcal{A}_t)\leq \P(\tildemathcal{A}_t\cap \mathcal{C})+\P(\mathcal{C}^c)\leq \P(\mathcal{A}_t\cap \mathcal{C})+\varepsilon\leq \P(\mathcal{A}_t)+\varepsilon,
    \]
    as required.
\end{proof}

We remark that the detailed construction of the ABRW from Section~\ref{Subsection: conservative coupling} allows us to define all three processes $\mathcal{Z}(t)$, $\mathcal{Z}^M(t)$, and $\tildemathcal{Z}(t)$ on the \textit{same probability space}. This means that we can compare the values with one another. 
It also means that the event $\mathcal{C}$ in the proof of the lemma above is an event in this probability space, i.e.\ not specifically an event in the process $\mathcal{Z}^M(t)$, but for the initial set of labels, lifetimes and branching rules, which are to be used also in the process $\tildemathcal{Z}(t)$. 

\subsection{Effect of early branching imbalance}
The first goal is to prove a version of Theorem~\ref{Theorem: P Z_a neg order t14} for the process $\tildemathcal{Z}(t)$. The story goes as follows: early imbalance in branching events can create monochromatic contributions of order $\elt t^{-1/4}$ with probability bounded away from zero. 
As a first step, we fix an integer $M>0$ and define 
\begin{align*}
    \eta_x :=\1_{\{\text{the initial particle at }x\text{ has branched at some time }\tau\in [0,1]\}},\qquad \text{for }|x|\geq M.
\end{align*}
Next, let
\begin{align*}
    \zeta_j:=\eta_{\a+j}-\eta_{\a-j}, \qquad \text{for }j\geq \a+M.
\end{align*}
The variables $\zeta_j$ measure early imbalance of the branching events between red and blue. If $\sum\zeta_j>0$, then during $[0,1]$ more of the red initial particles have branched than the blue initial particles, and if $\sum\zeta_j<0$ the situation is reversed. 
What we would like to prove is that a weighted sum of these random variables is negative of order $t^{-1/4}$ with probability bounded away from zero, which leads to a monochromatic net blue contribution at site $\mut+\a$ of order $\elt t^{-1/4}$ in $\tildemathcal{Z}(t)$.
To do this, we first restrict the values of $j$ to an interval of size approximately $\sqrt t$. This is done so that the estimates from Corollary~\ref{Cor: crude comparison estimates p_j, p_-j and p_0} and Lemma~\ref{Lemma: factor out p_0 from sum_x m_x p_j+x(t-s)} hold. 
As we will see, not all initial particles will have to be considered to begin with, so this means no vital loss, handling the errors appropriately. We take an $\varepsilon$ such that 
\begin{equation}
    \label{Eq: choice of epsilon}
0<\varepsilon<\frac{1-e^{-\lambda}}{2},
\end{equation}
and choose $\delta=\delta(\varepsilon)>0$ according to Lemma~\ref{Lemma: factor out p_0 from sum_x m_x p_j+x(t-s)}. 
Define 
\begin{equation*}
    J_t:=\left[\a+M,\delta \sqrt t\right],
\end{equation*}
and collect all variables $\zeta_j$ for $j\in J_t$ in the vector $\bzeta:=(\zeta_j)_{j\in J_t}$. 
Choosing $\delta$ as above ensures that the error bounds in Lemma~\ref{Lemma: factor out p_0 from sum_x m_x p_j+x(t-s)} hold. 
In Claim~\ref{Claim: bounds on a_j(t)}, these bounds will be used to show that the constants $a_j(t)$, appearing as weights on $\zeta_j$, are positive and of order $p_{\mut}(t)$ uniformly in $j\in J_t$.
The upper bound on $\varepsilon$ is chosen specifically to ensure this positivity.
Properties of $p_{\mut}(t)$ from Corollary~\ref{Cor: crude comparison estimates p_j, p_-j and p_0} are then used to estimate the variance of the weighted sum, see Section~\ref{Subsection: Negative fluctuation in the modified process}.
In the proposition below, we condition on the branching events up to time $1$ for the initial particles at sites $\a\pm j$ for $j\in J_t$, encoded by $\bzeta$, and write the conditional expectation of $\enlt\tilde{Z}_{\mut+\a}(t)$ as a weighted sum of $\zeta_j$ plus an error term of order $t^{-1/4}$.

\begin{proposition}
\label{Proposition: cond exp of tilde Z given zeta}
    Consider the process $\tildemathcal{Z}(t)$ and suppose that $\E[\triplenorm{\bphi}_3]<\infty$. For all $a>0$ and every integer $M>0$, there exist a time $T=T(a,M)\in (1,\infty)$, deterministic coefficients $a_j(t)$ and an error $b(t,\bzeta)$ such that for all $t\geq T$,
    \[
    a_j(t) \asymp p_{\mut}(t),\text{ uniformly in }j\in J_t,\quad \quad b(t,\bzeta) \asymp \a t^{-1/2}, \text{ uniformly in }\bzeta,
    \]
    and
    \[
    \E\left[\enlt\tilde{Z}_{\mut+\a}(t) \| \bzeta\right]=\sum_{j \in J_t}a_j(t)\zeta_j+b(t,\bzeta), \quad \text{almost surely}.
    \]
\end{proposition}
\begin{proof}
\newcommand{\Deltaj}{\Delta_j(t)}
\newcommand{\Xaplusj}{X_{\a+j,\,\mut+\a}(t)}
\newcommand{\Xaminusj}{X_{\a-j,\,\mut+\a}(t)}
\newcommand{\Xapmj}{X_{\a\pm j,\,\mut+\a}(t)}
\newcommand{\Xasigmaj}{X_{\a+\sigma j,\,\mut+\a}(t)}
\newcommand{\etapj}{\eta_{\a+j}}
\newcommand{\etamj}{\eta_{\a-j}}
\newcommand{\etapmj}{\eta_{\a \pm j}}
\newcommand{\etasigmaj}{\eta_{\a+\sigma j}}
\newcommand{\condexpect}{\E\left[\enlt\tilde{Z}_{\mut+\a}(t)\| \bzeta\right]}
\newcommand{\boldeta}{\boldsymbol{\eta}}
    Consider the conservative coupling $\tildemathcal{Z}(t)=\mathcal{R}(t)+\mathcal{P}(t)-(\mathcal{B}(t)+\mathcal{P}(t))$ and let $\tilde X_{x,z}(t)$ count the number of descendants at site $z\in \Z$ from the initial particle at site $x$, with $|x|\geq M$, at time $t\geq 0$. 
    That is, for $x\geq M$, $\tilde X_{x,z}(t)$ counts red and purple particles, while for $x\leq-M$, it counts blue and purple particles. 
    Recall, from Section~\ref{Subsection: conservative coupling}, that at the formation of a purple particle, it inherits both the label of the red particle and the label of the blue particle merging. 
    Thus, the purple particle, along with its descendants, is considered a descendant of both the merging red and blue particles. 
    Note also that the marginal law of $\tildemathcal{X}_x(t):=(\tilde X_{x,z}(t))_{z\in \Z}$ equals the law of the monochromatic BRW $\mathcal{X}_x(t)$ started with one particle at $x$. 
    In particular, $\E[\tilde X_{x,z}(t)]=\E[X_{x,z}(t)]=\elt p_{z-x}(t)$, by \eqref{Eq: def p_j(t)}.
    We have
    \[
    \tilde{Z}_{z}(t)=\sum_{x\geq M}\tilde X_{x,z}(t)-\sum_{x\leq-M}\tilde X_{x,z}(t).
    \]
    Furthermore, letting
    \[
    \Delta_j(t):=\enlt(\tilde X_{\a+j,\,\mut+\a}(t)-\tilde X_{\a-j,\,\mut+\a}(t)), \quad \text{for }j\geq 1,
    \]
    we decompose $\tildemathcal{Z}(t)$ at the site $\mut+\a$ as follows, see Figure~\ref{fig: decomp of tilde Z} for an illustration.
    \begin{equation}
    \label{Eq: decomp of cond exp}    
    \condexpect=
    \sum_{j\in J_t}\E\left[\Deltaj\|\bzeta\right]
    +\sum_{x=M}^{2\a+M-1}\enlt\E\left[\tilde X_{x,\mut+\a}(t)\| \bzeta\right]
    +\sum_{j>\delta \sqrt t}\E[\Deltaj \mid \bzeta].
    \end{equation}
    
    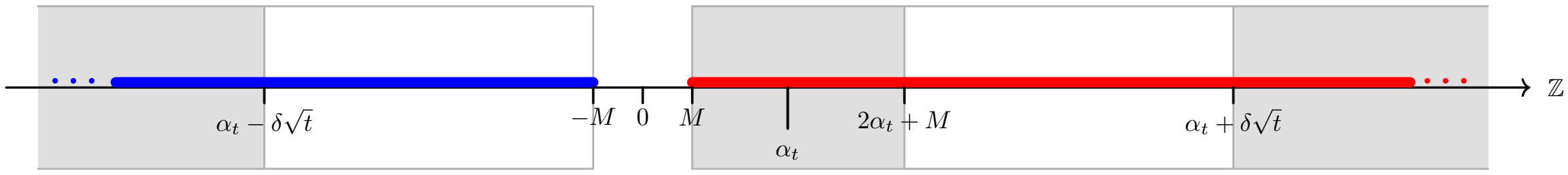
\begin{figure}[H]
        \centering
        \scalebox{0.7}{\begin{tikzpicture}[line cap=round, line join=round]

\def\boxh{1.15}            
\def\gap{0.55}             

\def\xm{-0.70}             
\def\xzero{0}              
\def\xM{0.70}              

\def\xalpha{2.05}          
\def\xTwo{3.70}            
\def\xB{8.35}              

\pgfmathsetmacro{\xA}{\xm-(\xB-\xTwo)}   

\def\segleft{-7.45}        
\def\segright{10.85}       

\def\segw{4.2pt}           
\def\yseg{2.1pt}           
\def\ycdots{2.5pt}         

\def\axisleftpad{0.45}
\def\axisrightpad{0.60}

\pgfmathsetmacro{\bluecdots}{\segleft-\gap}
\pgfmathsetmacro{\redcdots}{\segright+\gap}
\pgfmathsetmacro{\boxleft}{\segleft-2*\gap}
\pgfmathsetmacro{\boxright}{\segright+2*\gap}


\fill[gray!25] (\boxleft,-\boxh) rectangle (\xm,\boxh);
\fill[white] (\xA,-\boxh) rectangle (\xm,\boxh);

\fill[gray!25] (\xM,-\boxh) rectangle (\boxright,\boxh);
\fill[white] (\xTwo,-\boxh) rectangle (\xB,\boxh);

\draw[gray!60, line width=0.8pt] (\boxleft,\boxh) -- (\xm,\boxh);
\draw[gray!60, line width=0.8pt] (\boxleft,-\boxh) -- (\xm,-\boxh);
\draw[gray!60, line width=0.8pt] (\xM,\boxh) -- (\boxright,\boxh);
\draw[gray!60, line width=0.8pt] (\xM,-\boxh) -- (\boxright,-\boxh);

\draw[gray!60, line width=0.8pt] (\xA,-\boxh) -- (\xA,\boxh);
\draw[gray!60, line width=0.8pt] (\xm,-\boxh) -- (\xm,\boxh);
\draw[gray!60, line width=0.8pt] (\xM,-\boxh) -- (\xM,\boxh);
\draw[gray!60, line width=0.8pt] (\xTwo,-\boxh) -- (\xTwo,\boxh);
\draw[gray!60, line width=0.8pt] (\xB,-\boxh) -- (\xB,\boxh);


\draw[->, line width=0.9pt] ({\boxleft-\axisleftpad},0) -- ({\boxright+\axisrightpad},0);
\node[anchor=west] at ({\boxright+\axisrightpad+0.12},0) {$\mathbb{Z}$};

\draw[blue, line width=\segw, line cap=round] (\segleft,\yseg) -- (\xm,\yseg);
\draw[red,  line width=\segw, line cap=round] (\xM,\yseg) -- (\segright,\yseg);

\node[blue, font=\Large] at (\bluecdots,\ycdots) {$\boldsymbol{\cdots}$};
\node[red,  font=\Large] at (\redcdots,\ycdots) {$\boldsymbol{\cdots}$};


\draw[line width=1.0pt] (\xm,0) -- (\xm,-0.22);
\draw[line width=1.0pt] (\xzero,0) -- (\xzero,-0.22);
\draw[line width=1.0pt] (\xM,0) -- (\xM,-0.22);

\node at (\xm,-0.42) {$-M$};
\node at (\xzero,-0.42) {$0$};
\node at (\xM,-0.42) {$M$};

\draw[line width=1.1pt] (\xalpha,0) -- (\xalpha,-0.58);
\node at (\xalpha,-0.92) {$\alpha_t$};

\draw[line width=1.0pt] (\xA,0) -- (\xA,-0.22);
\draw[line width=1.0pt] (\xTwo,0) -- (\xTwo,-0.22);
\draw[line width=1.0pt] (\xB,0) -- (\xB,-0.22);

\node at (\xA,-0.48) {$\alpha_t-\delta\sqrt{t}$};
\node at (\xTwo,-0.48) {$2\alpha_t+M$};
\node at (\xB,-0.48) {$\alpha_t+\delta\sqrt{t}$};

\end{tikzpicture}}
        \caption{An illustration of the decomposition \eqref{Eq: decomp of cond exp}.}
        \label{fig: decomp of tilde Z}
    \end{figure}
    
    The proof now goes as follows. 
    First, we show that the conditional expectation of $\Deltaj$ given $\bzeta$ depends only on the variable $\zeta_j$ and not the whole vector $\bzeta$ and that the conditioning can be removed from the second and third sums of \eqref{Eq: decomp of cond exp}. 
    Then, we show that the second sum is the dominating deterministic error of order $\a t^{-1/2}$, while the third sum is a negligible deterministic error of order $t^{-1/2}$. 
    Then, we show in a series of claims that the first sum in \eqref{Eq: decomp of cond exp} can be written as $\sum_{j\in J_t}a_j(t)\zeta_j+O(t^{-1/2})$ for $a_j(t)$ satisfying $a_j(t)\asymp p_{\mut}(t)$.
    This additional error, which may depend on $\bzeta$, together with the two deterministic terms above, constitutes the error term $b(t,\bzeta)$.

    \begin{claim}
    \label{Claim: Delta depends on two etas}
        Let $\Lambda :=(-M,M)^c\cap \Z$ be the sites containing an initial particle in $\tildemathcal{Z}(t)$. For any $z\in \Z$,
        \[
        \E\left[\tilde X_{x,z}(t)\| (\eta_k)_{k\in \Lambda}\right]=\E\left[\tilde X_{x,z}(t)\| \eta_x\right],\quad \text{for }x\in \Lambda.
        \]
        
    \end{claim}
    \begin{proof}[Proof of Claim~\ref{Claim: Delta depends on two etas}]
        Fix $z\in \Z$. Take any site $x\in \Lambda$ and let $\mathcal{F}_t^{x}$ be the natural filtration of $\tildemathcal{X}_x(t)$ up to time $t$. Define $\mathcal{F}_1:=\sigma(\bigcup_{x\in \Lambda}\mathcal{F}_1^{x})$. Note that $\eta_k\in \mathcal{F}_1$ for any $k\in \Lambda$, so by the tower property 
        \[
        \E\left[\tilde X_{x,z}(t) \|(\eta_k)_{k\in \Lambda}\right]
        =\E\left[\E\left[\tilde X_{x,z}(t)\| \mathcal{F}_1\right] \| (\eta_k)_{k\in \Lambda}\right]. 
        \]
        The inner conditional expectation equals $\sum_{y\in \Z}\tilde X_{x,y}(1)\E[ X_{y,z}(t-1)]$ by the Markov property and the fact that $(\tildemathcal{X}_{x}(s))_{0\leq s\leq 1}$ is independent of $(\tildemathcal{X}_{k}(s))_{0\leq s\leq 1}$ for $k\neq x$. The inner expression is $\mathcal{F}_{1}^{x}$--measurable and therefore independent of $\eta_{k}\in \mathcal{F}_1^{k}$ for $k\neq x$. Thus, 
        \begin{align*}
        \E\left[\tilde X_{x,z}(t) \| (\eta_k)_{k\in \Lambda}\right]
        &=\E\left[\E\left[\tilde X_{x,z}(t) \| \mathcal{F}_1\right] \| (\eta_k)_{k\in \Lambda}\right]\\
        &=\E\left[\E\left[\tilde X_{x,z}(t) \| \mathcal{F}_1\right] \| \eta_x\right]\\
        &=\E\left[\tilde X_{x,z}(t) \| \eta_x\right],
        \end{align*}
        where we have again used the tower property in the last equality.
    \end{proof}

    Since $\bzeta$ only depends on the variables $\eta_{\a\pm j}$ for $j\in J_t$, we can by Claim~\ref{Claim: Delta depends on two etas} rewrite \eqref{Eq: decomp of cond exp} as 
    \[
    \condexpect=
    \sum_{j\in J_t}\E\left[\Deltaj\|\zeta_j\right]
    +\sum_{x=M}^{2\a+M-1}\enlt\E\left[\tilde X_{x,\mut+\a}(t)\right]
    +\sum_{j>\delta \sqrt t}\E[\Deltaj].
    \]
    It is now apparent that the last two sums are deterministic. 
    Using \eqref{Eq: translation invariance in X}, the second sum is
    \[
    \sum_{x=M}^{2\a+M-1}\enlt \E\left[\tilde X_{x,\mut+\a}(t)\right]
    =p_{\mut}(t)+\sum_{j=1}^{\a-M}p_{\mut+j}(t)+\sum_{j=1}^{\a+M-1}p_{\mut-j}(t)
    =\Theta\!\left(\a t^{-1/2}\right),
    \]
    assuming $t$ is sufficiently large so that $\a>M$, where the last estimate holds by Corollary~\ref{Cor: crude comparison estimates p_j, p_-j and p_0} (iv)--(v). The third sum can be estimated using Lemma~\ref{Lemma: Many-to-one} and the Berry--Esseen Theorem, similar to \eqref{Eq: Berry--Esseen for S_t},  
    \begin{align*}
    \sum_{j>\delta \sqrt t}\E[\Deltaj]
    &=\sum_{j>\delta \sqrt t}(p_{\mut-j}(t)-p_{\mut+j}(t))\\
    &=\P(S_t<\mut-\delta \sqrt t)-\P(S_t>\mut+\delta \sqrt t)\\
    &=O\!\left(t^{-1/2}\right).
    \end{align*}
    
    What remains is to investigate the sum $\sum_{j\in J_t}\E\left[\Deltaj\|\zeta_j\right]$. We start by finding an expression for $\E[\Deltaj\mid \zeta_j]$, by calculating $\E[\tilde X_{\a\pm j,\mut+\a}(t)\mid \etapmj]$ for $\etapmj\in \{0,1\}$.
    
    \begin{claim}
    \label{Claim: Xaplusj Xaminusj cond eta}
        Let $U$ be uniformly distributed on $[0,1]$. For $j\in J_t$, $\sigma\in \{-1,1\}$, and $t>1$,
        \begin{equation*}
            \E\left[\enlt \tilde X_{\a+\sigma j,\mut+\a}(t)\|\etasigmaj\right]
            =\begin{cases}
                \frac{1}{1-e^{-1}}\sum_{x\in \Z}\E[\varphi_x] \,\E\left[e^{-(\lambda +1)U}\,p_{\mut-\sigma j-x}(t-U)\right] 
                &\text{if }\etasigmaj=1,\\
                e^{-\lambda}p_{\mut-\sigma j}(t-1) 
                &\text{if }\etasigmaj=0.
            \end{cases}
        \end{equation*}
    \end{claim}
    \begin{proof}[Proof of Claim~\ref{Claim: Xaplusj Xaminusj cond eta}]
        Let $\sigma\in \{-1,1\}$. If $\etasigmaj=1$, then, the initial particle at site $\a+\sigma j$ has branched at some random time $\tau \sim \Exp(1)$ such that $\tau \leq 1$. Since $t>1$, we have $\tau<t$ on this event. At time $\tau$, the particle is replaced by $\varphi_x$ offspring at site $\a+\sigma j+x$ for $x\in \Z$. Thus, by the Markov property and \eqref{Eq: translation invariance in X},
        \begin{align*}
        \E\left[\tilde X_{\a+\sigma j,\mut+\a}(t)\| \eta_{\a+\sigma j}=1\right]
        &=\E\left[\tilde X_{\a+\sigma j,\mut+\a}(t)\| \tau\leq 1\right]\\
        &=\sum_{x\in \Z}\E\left[\varphi_xX_{\a+\sigma j+x,\mut+\a}(t-\tau) \| \tau\leq 1\right]\\
        &=\sum_{x\in \Z}\E[\varphi_x]\E\left[e^{\lambda(t-\tau)}p_{\mut-\sigma j-x}(t-\tau)\| \tau\leq 1\right].
        \end{align*}
        The desired expression now follows by normalizing with $\enlt$ and using the fact that for a function $f$, we have $\E[f(\tau)\mid \tau \le 1]=(1-e^{-1})^{-1}\E[e^{-U}f(U)]$ with $U\sim \mathrm{Unif}[0,1]$.
        
        If instead $\etasigmaj=0$, the initial particle at position $\a+\sigma j$ has not branched by time $1$, i.e.\ $\tau>1$, so by the Markov property and \eqref{Eq: translation invariance in X},
        \[
        \E[\tilde X_{\a+\sigma j,\mut+\a}(t)\mid \etasigmaj=0]=\E[X_{\a+\sigma j,\mut+\a}(t-1)]=e^{\lambda(t-1)}p_{\mut-\sigma j}(t-1).
        \]
        Normalizing by $\enlt$ gives the desired expression.
    \end{proof}

    Since branching is not necessarily symmetric, in the sense $\E[\varphi_x]=\E[\varphi_{-x}]$ for each $x\in \Z$, we will typically not have that $\E[\Deltaj\mid \zeta_j=0]$ equals zero. 
    For the same reason, we cannot expect $\E[\Deltaj\mid \zeta_j=-1]$ to be exactly equal to $-\E[\Deltaj\mid\zeta_j=1]$. 
    This causes a small problem, since we want the coefficients $a_j(t)$ to be independent of $\zeta_j$. 
    The problem is resolved by the following claim, which states that the above wanted equalities hold approximately with a small error.
    
    \begin{claim}
    \label{Claim: Xaplusj and Xaminusj equal with error t-1}
        For $\eta\in \{0,1\}$, uniformly in $j\in J_t$,
        \[
        \E\left[\enlt \tilde X_{\a+j,\mut+\a}(t)\| \etapj=\eta\right]
        =\E\left[\enlt \tilde X_{\a-j,\mut+\a}(t)\| \etamj=\eta\right]
        +O\!\left(t^{-1}\right).
        \]
    \end{claim}
    \begin{proof}[Proof of Claim~\ref{Claim: Xaplusj and Xaminusj equal with error t-1}]
        We treat the two possible values of $\eta\in \{0,1\}$ separately. If $\eta=0$, Claim~\ref{Claim: Xaplusj Xaminusj cond eta}~gives 
        \[
        \E[\Deltaj\mid \etapj=\etamj=0]
        =e^{-\lambda}\Big(p_{\mut-j}(t-1)-p_{\mut+j}(t-1)\Big)=O\!\left(t^{-1}\right),
        \]
        uniformly in $j$, by Corollary~\ref{Cor: crude comparison estimates p_j, p_-j and p_0} (i). Suppose instead that $\eta=1$. Since the branching time for the initial particle at $\a+j$ is independent from and identically distributed as the branching time for the initial particle at $\a-j$, we use Claim~\ref{Claim: Xaplusj Xaminusj cond eta} to write, for $U \sim \mathrm{Unif}[0,1]$,
        \[
        \E[\Deltaj\mid \etapj=\etamj=1]
        =\frac{1}{1-e^{-1}}\E\left[e^{-(\lambda+1)U}\sum_{x\in \Z}\E[\varphi_x]
        \Big(p_{\mut-j-x}(t-U)-p_{\mut+j-x}(t-U)\Big)\right].
        \]
        By Proposition~\ref{Prop: asymptotic expression for p_j},
        \[
        p_y(s)=g_{y-\mu s}(s) + O\!\left(s^{-1}\right),\quad \text{as }s\to \infty,\text{ uniformly in }y\in \Z,
        \]
        where $g_{y-\mu s}(s)$ is the Gaussian function defined in \eqref{Eq: def bar p_y}. Since $g_{-y}(s)=g_{y}(s)$ and $\sum_{x\in \Z}\E[\varphi_x]=O(1)$,
        \[
        \sum_{x\in \Z}\E[\varphi_x]\Big(p_{\mut-j-x}(t-U)-p_{\mut+j-x}(t-U)\Big)
        =\sum_{x\in \Z} \E[\varphi_x]\Big(g_{j+x}(t-U)-g_{j-x}(t-U)\Big)+O\!\left(t^{-1}\right).
        \]
        A Taylor-expansion of $g_{j-x}(t-U)$ and $g_{j+x}(t-U)$ around $j$ together with the triangle inequality implies the existence of a constant $C>0$ such that for large enough $t$,
        \begin{align*}
        \left|\sum_{x\in \Z}\E[\varphi_x]\Big(g_{j-x}(t-U)-g_{j+x}(t-U)\Big)\right|
        &\leq C\sum_{x\in \Z}|x|\E[\varphi_x]\sup_{j\in \Z}\left|\frac{\partial}{\partial j}g_j(t-U)\right|
        \leq O\!\left(t^{-1}\right),
        \end{align*}
        since $\sup_{j\in \Z}|\frac{\partial}{\partial j} g_j(t-U)|\leq O(t^{-1})$, by a straightforward calculation, and $\sum_{x\in \Z}|x|\E[\varphi_x]\leq\E[\triplenorm{\bphi}_3]<\infty$. Hence, $\E[\Deltaj\mid \etapj=\etamj=1]= O(t^{-1})$.
    \end{proof}

    By Claim~\ref{Claim: Xaplusj and Xaminusj equal with error t-1}, $\E[\Deltaj\mid \zeta_j=0]=O(t^{-1})$. To deal with the case when $\zeta_j\in \{-1,1\}$, we define for $j\in J_t$ and $t>1$,
    \begin{equation}
        \label{Eq: def a_j}
        a_j(t):=\E\left[\Deltaj\| \zeta_j=1\right].
    \end{equation}
    Then, Claim~\ref{Claim: Xaplusj and Xaminusj equal with error t-1} gives $\E[\Deltaj\mid \zeta_j=-1]=-a_j(t)+O(t^{-1})$.
    All together, we have shown that
    \[
    \sum_{j\in J_t}\E\left[\Deltaj\| \bzeta\right]
    =\sum_{j\in J_t} a_j(t)\zeta_j+|J_t|O\!\left(t^{-1}\right)=\sum_{j\in J_t}a_j(t)\zeta_j+O\!\left(t^{-1/2}\right),
    \]
    where the error term is uniform in $\bzeta$ and, together with the two deterministic terms estimated in the beginning  of the proof, constitutes $b(t,\bzeta)$. 

    The only thing remaining now is to verify that $a_j(t) \asymp p_{\mut}(t)$ for large enough $t$. This is done in the claim below. It is here that we make use of the choice \eqref{Eq: choice of epsilon} of $\varepsilon$, which gave $\delta$ determining the right endpoint of $J_t=[\a+M,\delta \sqrt t]$. The reason for doing this is so that we can use the asymptotic properties from Lemma~\ref{Lemma: factor out p_0 from sum_x m_x p_j+x(t-s)} to the sum of the functions $p_{\mut-j-x}(t-s)$ inside the constant $a_j(t)$.
    
    \begin{claim}
    \label{Claim: bounds on a_j(t)}
        There exist constants $0<c<C<\infty$ and $t_0>0$ such that for all $t\geq t_0$,
        \begin{equation}
            \label{Eq: a_j asymp p_j}
            cp_{\mut}(t) \leq a_j(t)\leq Cp_{\mut}(t), \quad \text{uniformly in }j\in J_t.
        \end{equation}
    \end{claim}
    \begin{proof}[Proof of Claim~\ref{Claim: bounds on a_j(t)}]
        By Claim~\ref{Claim: Xaplusj Xaminusj cond eta}, we have for $U\sim\mathrm{Unif},[0,1]$
        \[
        a_j(t)=\frac{1}{1-e^{-1}}\E\left[e^{-(\lambda+1)U}\sum_{x\in \Z}\E[\varphi_x] \,p_{\mut-j-x}(t-U)\right] -e^{-\lambda}p_{\mut+j}(t-1).
        \]
        For the lower bound in \eqref{Eq: a_j asymp p_j}, we use the upper bound in Lemma~\ref{Lemma: factor out p_0 from sum_x m_x p_j+x(t-s)} (i) with $s=1$ and the lower bound in Lemma~\ref{Lemma: factor out p_0 from sum_x m_x p_j+x(t-s)} (ii) with $s=U$.
        \begin{align*}
            a_j(t)
            &\geq (1-\varepsilon)(\lambda+1)p_{\mut}(t)\frac{1}{1-e^{-1}}\E\left[e^{-(\lambda+1)U}\right]-e^{-\lambda}p_{\mut}(t)(1+\varepsilon)\\
            &\geq \left(\frac{1-e^{-\lambda}-2\varepsilon}{1-e^{-1}}\right)p_{\mut}(t),
        \end{align*}
        which holds for large enough $t$, where the positivity of the constant in front of $p_{\mut}(t)$ is precisely the condition for the choice \eqref{Eq: choice of epsilon} of $\varepsilon$. 
        For the upper bound in \eqref{Eq: a_j asymp p_j}, we use the lower bound in Lemma~\ref{Lemma: factor out p_0 from sum_x m_x p_j+x(t-s)}~(i) with $s=1$ and the upper bound in Lemma~\ref{Lemma: factor out p_0 from sum_x m_x p_j+x(t-s)} (ii) with $s=U$.
        \begin{align*}    
        a_j(t)
        &\leq (1+\varepsilon)(\lambda+1)p_{\mut}(t)\frac{1}{1-e^{-1}}\E\left[e^{-(\lambda+1)U}\right]-e^{-\lambda }p_{\mut}(t)(1-\varepsilon) \\
        &\leq \left(\frac{1-e^{-\lambda}+2\varepsilon}{1-e^{-1}}\right)p_{\mut}(t),
        \end{align*}
        for all sufficiently large $t$, where the constant in front of $p_{\mut}(t)$ is always positive and larger than the constant for the lower bound.
    \end{proof}
    We conclude the proof of Proposition~\ref{Proposition: cond exp of tilde Z given zeta}.
\end{proof}

\subsection{Negative fluctuation in the modified process}
\label{Subsection: Negative fluctuation in the modified process}
In this section, we prove Proposition~\ref{Prop: tilde Z negative wp c}, below, which states that the conclusion of Theorem~\ref{Theorem: P Z_a neg order t14} holds for the modified process $\tildemathcal{Z}(t)$. The proof relies heavily on the calculation of the conditional expectation from the previous section, together with the Central Limit Theorem and a conditional version of the Paley--Zygmund Inequality.
\begin{proposition}    
\label{Prop: tilde Z negative wp c}
    Consider the process $\tildemathcal{Z}(t)$ and suppose that $\E[\triplenorm{\bphi}_3]<\infty$, $\E[\triplenorm{\bphi}_0^2]<\infty$, and $\E[\triplenorm{\bphi}_1^2]<\infty$.
    Then, for every $a>0$ there exists $C=C(a)>0$ such that for every fixed $M>0$ there exists $T=T(a,M)\in (1,\infty)$ such that
    \[
    \P\left(\enlt\tilde{Z}_{\mut+\a}(t)<-Ct^{-1/4}\right)\geq C, \quad \text{ for all }t\geq T.
    \]
\end{proposition}

In $\tildemathcal{Z}(t)$, each initial particle, regardless of color, evolves independently during the time interval $[0,1]$, because no annihilations occur during these times. Thus, the events that initial particles branch during $[0,1]$ are independent. Consequently, the variables $a_j(t)\zeta_j$ are independent. 
To shorten the notation, we let
\begin{equation*}
W_t:=\sum_{j\in J_t}a_j(t)\zeta_j, \quad \text{and} \quad \gamma_t:=\sqrt{\Var(W_t)},
\end{equation*}
where $a_j(t)$ is defined in \eqref{Eq: def a_j}. Note that $\E[W_t]=0$ since both red and blue particles branch at the same rate. We will use the following estimate of the standard deviation $\gamma_t$ of $W_t$ several times below. 
\begin{lemma}
    \label{Lemma: sigma lower bound}
    As $t\to \infty$, $\gamma_t=\Theta(t^{-1/4})$.
    \begin{proof}
        $\Var(\zeta_j)=\P(\zeta_j\neq 0)=:p\in (0,\infty)$ for all $j\in J_t$, so by independence $\gamma_t^2=\sum_{j\in J_t}a_j(t)^2p$. 
        Then, the first statement of Proposition~\ref{Proposition: cond exp of tilde Z given zeta} together with Corollary~\ref{Cor: crude comparison estimates p_j, p_-j and p_0} (ii) and $|J_t|=\Theta(\sqrt t)$ yields that $\gamma_t^2=\Theta(t^{-1/2})$, as required.
    \end{proof}
\end{lemma}

We now verify the Central Limit Theorem for the sum $W_t$ to conclude that with probability bounded away from zero as $t\to \infty$, $W_t$ is negative of order $t^{-1/4}$.

\begin{lemma}
\label{Lemma: W less than sigma}
    For any constant $C>0$ there exist $c=c(C)>0$ and $T=T(C)<\infty$ such that 
    \[
    \P\big(W_t<-C\gamma_t\big)\geq c,\quad \text{for all }t\geq T.
    \]
\end{lemma}
\begin{proof}
    We use the Central Limit Theorem for $(W_t)_{t\geq 0}$ with the Lyapunov condition:
    \begin{equation}
    \label{Eq: Lyapunov condition}
        \beta(r,t):=\frac{1}{\gamma_t^r}\sum_{j\in J_t}\E\left[|a_j(t)\zeta_j|^r\right]=o(1)\quad \text{as } t\to \infty,
    \end{equation}
    for some $r>2$, see e.g.\ \cite[Theorem 7.2.2]{gut2013probability}. We verify \eqref{Eq: Lyapunov condition} with $r=4$. 
    The first conclusion in Proposition~\ref{Proposition: cond exp of tilde Z given zeta} together with Corollary~\ref{Cor: crude comparison estimates p_j, p_-j and p_0} (ii) implies $a_j(t)=O(t^{-1/2})$. Thus, 
    \[
    \sum_{j\in J_t}\E\left[a_j(t)^4\zeta_j^4\right]=O\! \left(t^{-3/2}\right),
    \]
    since $|J_t|=O(\sqrt t)$ and $\E[\zeta_j^4]\leq 1$.
    Next, Lemma~\ref{Lemma: sigma lower bound} gives $\gamma_t^{4}=\Omega(t^{-1})$. Hence, $\beta(4,t)=O(t^{-1/2})$ which verifies \eqref{Eq: Lyapunov condition}, so as $t\to \infty$,
    \[
    \frac{W_t}{\gamma_t} \longrightarrow N(0,1), \quad \text{in law}.
    \]
    Thus, for any $C>0$ there is $T=T(C)<\infty$ such that $\P\left(W_t/\gamma_t<-C\right)\geq\frac{1}{2}\P(X\leq-C)=:c$ for all $t\geq T$, where $X\sim N(0,1)$.
    We conclude the proof of the lemma.
\end{proof}

Recall that Proposition~\ref{Proposition: cond exp of tilde Z given zeta} tells us that the conditional expectation of $\enlt \tilde Z_{\mut+\a}(t)$ is equal to $W_t$ plus an error of order $t^{-1/4}$. Since $\gamma_t=\Theta(t^{-1/4})$, Lemma~\ref{Lemma: W less than sigma} implies that, with probability bounded away from zero, the conditional expectation is negative of order $t^{-1/4}$. This is almost what we want, minus the conditioning. So next, we wish to remove the conditioning, which we do using the following conditional version of the Paley--Zygmund Inequality \cite[Lemma 5.2]{ahlberg2021fixate}.
\begin{lemma}
\label{Lemma: Paley--Zygmund}
    Let $X$ be a random variable and $\mathcal{F}$ a sub-$\sigma$-algebra (on some probability space). Suppose that $\E[X^2]<K$, and $\P\left(\E[X\| \mathcal{F}]<-1/K\right)\geq c$ for constants $K>0$ and $c=c(K)>0$. Then, 
    \[
    \P\left(X<-1/(2K)\right)\geq c^2/(4K^3).
    \]
\end{lemma}
\begin{proof}
    The lemma follows by modifying the proof of the cited lemma slightly from using the specific constant $c=1/K$ to a general constant $c=c(K)>0$. We omit this modification.
\end{proof}

With all of this in place, we now prove Proposition~\ref{Prop: tilde Z negative wp c}.
\begin{proof}[Proof of Proposition~\ref{Prop: tilde Z negative wp c}]
    We apply Lemma~\ref{Lemma: Paley--Zygmund} with $X:=\enlt\tilde{Z}_{\mut+\a}(t)\gamma_t^{-1}$ and $\mathcal{F}:=\sigma(\zeta_j:j\in J_t)$. 
    We first verify the second moment condition. 
    By Lemma~\ref{Lemma: second moment hole ABRW upper bound}, which also applies to the modified process, we have $\E[e^{-2\lambda t}\tilde{Z}_{\mut+\a}(t)^2]=O(t^{-1/2})$. 
    Using also Lemma~\ref{Lemma: sigma lower bound},
    \begin{equation}
        \label{Eq: X finite second moment}
    \E[X^2]=\E[e^{-2\lambda t}\tilde{Z}_{\mut+\a}(t)^2]\,\gamma_t^{-2}=O(1).
    \end{equation}
    Next, by Proposition~\ref{Proposition: cond exp of tilde Z given zeta}, we have $\E[X\mid \mathcal{F}]=\gamma_t^{-1}(W_t+b(t,\bzeta))$, where $b(t,\bzeta)\asymp \a t^{-1/2}$ uniformly in $\bzeta$. 
    Using Lemma~\ref{Lemma: sigma lower bound} to lower bound $\gamma_t$, there exists a constant $D=D(a)\in (0,\infty)$ such that for large enough $t$, we have
    \[
    \E\left[ X \mid \mathcal{F}\right]\leq \frac{W_t}{\gamma_t}+D,
    \]
    Let us consider the event $\{W_t/\gamma_t<-2D\}$. This event implies $\E[X\mid \mathcal{F}]<-D$, for large enough $t$, by the above inequality, so by Lemma~\ref{Lemma: W less than sigma} there exists a constant $d=d(D)>0$ such that
    \[
    \P\big(\E[X\mid \mathcal{F}]<-D\big)\geq \P\big(W_t/\gamma_t<-2D\big)\geq d,
    \]
    for sufficiently large $t$. Choosing $K$ large enough so that $\E[X^2]<K$, possible by \eqref{Eq: X finite second moment}, and such that $K>1/D$, Lemma~\ref{Lemma: Paley--Zygmund} gives $\P(X<-1/(2K))\geq d^2/(4K^3)$, for sufficiently large $t$, where the event $\{X<-1/(2K)\}$ implies $\enlt\tilde{Z}_{\mut+\a}(t)< -C't^{-1/4}$ for some constant $C'>0$ for large enough $t$, again using the lower estimate in Lemma~\ref{Lemma: sigma lower bound}. That is, $\P(\enlt \tilde{Z}_{\mut+\a}(t)<-C't^{-1/4})\geq d^2/(4K^3)$ for large enough $t$. Taking $C:=\min\{C',d^2/(4K^3)\}$ concludes the proof.
\end{proof}

Next, we transfer the conclusion of Proposition~\ref{Prop: tilde Z negative wp c}, regarding $\tildemathcal{Z}(t)$, to hold also for the ordinary process $\mathcal{Z}(t)$. 
This is done with $\mathcal{Z}^M(t)$ as an intermediate, using Lemma~\ref{Lemma: Z and Z^M close} and Lemma~\ref{Lemma: Z^M and tilde Z close}.
\subsection{Proof of Theorem~\ref{Theorem: P Z_a neg order t14}}
    Fix $a>0$ and let $C>0$ be the constant from Proposition~\ref{Prop: tilde Z negative wp c}. Set $\varepsilon=C/4$ and choose $M=M(\varepsilon)>0$ according to Lemma~\ref{Lemma: Z^M and tilde Z close}. Then, there exists a time $T_1<\infty$ such that for all $t\geq T_1$,
    \[
    \P\left(\enlt Z_{\mut+\a}(t)<-\frac{C}{2}t^{-1/4}\right)
    \geq \P\left(\enlt Z^{M}_{\mut+\a}(t)<-Ct^{-1/4}\right)-\frac{C}{4},
    \]
    by Lemma~\ref{Lemma: Z and Z^M close} and we also have
    \[
    \P\left(\enlt Z^M_{\mut+\a}(t)<-Ct^{-1/4}\right)
    \geq \P\left(\enlt \tilde{Z}_{\mut+\a}(t)<-Ct^{-1/4}\right)-\frac{C}{4},
    \]
    by Lemma~\ref{Lemma: Z^M and tilde Z close}. Lastly, by Proposition~\ref{Prop: tilde Z negative wp c}, there exists a time $T_2=T_2(a)\in (1,\infty)$ such that
    \[
    \P\left(\enlt \tilde{Z}_{\mut+\a}(t)<-Ct^{-1/4}\right)\geq C,\quad \text{for all }t\geq T_2.
    \]
    Combining the three inequalities above, we have for all $t\geq T:=\max\{T_1,T_2\}$,
    \[
    \P\left(\enlt Z_{\mut+\a}(t)<-\frac{C}{2}t^{-1/4}\right)\geq \frac{C}{2}.
    \]
    Putting $c:=C/2$ concludes the proof of Theorem~\ref{Theorem: P Z_a neg order t14}.\qed

\bigskip

    Now, the main fluctuation results follow as immediate consequences of Theorem~\ref{Theorem: P Z_a neg order t14} and Proposition~\ref{Proposition: upper bound}. We give the proof below for completeness.

\subsection{Proof of Theorem~\ref{Theorem: lower bound P of fluctuations}}
Fix $a>0$. By Theorem~\ref{Theorem: P Z_a neg order t14} there exist a constant $c_1>0$ and a time $T_1<\infty$ such that
\[
\P\big(Z_{\mut+at^{1/4}}(t)<0\big)\geq \P\big(Z_{\mut+at^{1/4}}(t)<-c_1\elt t^{-1/4}\big)\geq c_1,\quad t\geq T_1.
\]
Repeating the arguments for Theorem~\ref{Theorem: P Z_a neg order t14} with the colors interchanged and the direction of all offspring displacements reversed gives a constant $c_2>0$ and a time $T_2$ such that
\[
\P\big(Z_{\mut-at^{1/4}}(t)>0\big)\geq \P\big(Z_{\mut-at^{1/4}}(t)>c_2\elt t^{-1/4}\big)\geq c_2,\quad t\geq T_2.
\]
Thus, putting $\delta:=\min\{c_1,c_2\}$ and $T:=\max\{T_1,T_2\}$ completes the first part of the theorem.
The second part is precisely Proposition~\ref{Proposition: upper bound}.\qed

\section{Proof of Theorem~\ref{Theorem: fluctuations almost surely}}
\label{Section: Proof of Theorem 2}
\newcommand{\sqrtn}{\sqrt{t_n}}
\newcommand{\an}{\alpha_{t_n}}
\newcommand{\enltn}{e^{-\lambda t_n}}
\newcommand{\eltn}{e^{\lambda t_n}}
\newcommand{\mutn}{\mu t_n}
\newcommand{\sqrtnm}{\sqrt{t_{n-1}}}
\newcommand{\anm}{\alpha_{t_{n-1}}}
\newcommand{\enltnm}{e^{-\lambda t_{n-1}}}

In the previous section, we showed that, for every $a>0$, the probability of observing a blue particle at the site $\mut+at^{1/4}$ is bounded away from zero for large enough $t$.
We now prove Theorem~\ref{Theorem: fluctuations almost surely}, which strengthens this result by showing that these events occur infinitely often, almost surely.
If the fluctuation events at different times were independent of each other, the conclusion would follow immediately by an application of the second Borel--Cantelli Lemma.
Although this is not the case in our process, we can exploit the spatial structure of the process to recover a suitable form of independence.

Heuristically, the particles contributing to $\mathcal{Z}(t)$ at sites within distance $o(\sqrt t)$ of $\mut$ are predominantly descendants of initial particles within distance of order $\sqrt t$ of the origin. 
Initial particles much further away than this have a negligible contribution.
Consider now a rapidly increasing sequence of times $t_1\ll t_2\ll t_3\ll \dots$.
Since the spatial scale of relevant initial particles grows as $\sqrt t$, those relevant at time $t_{n-1}$ will constitute a vanishingly small fraction of those relevant at time $t_n$, provided the sequence increases sufficiently fast.
Hence, we can hope to discard the former particles without significantly affecting the fluctuations at time $t_n$.
This suggests that we can approximate $\mathcal{Z}(t_n)$ near $\mutn$ by an ABRW started from a set of initial particles disjoint from those used at previous times.
The resulting processes are independent, allowing us to apply the Borel--Cantelli Lemma. 
We make this intuition precise through a decoupling argument, inspired by \cite[Section 5.3]{ahlberg2021fixate}.

\subsection{A decoupling argument}
\label{Subsection: decoupling}
We start by constructing the sequence of independent ABRWs which will serve as approximations of $\mathcal{Z}(t)$ along a sequence of times $(t_n)_{n\geq 0}$.
Choose $t_0>1$ and define
\[
t_n:=t_{n-1}^3,\quad n\geq 1.
\]
Furthermore, let
\[
r_n:=\sqrt{t_n}\log t_n,\quad n\geq 0,
\]
and note that $r_{n-1}=\frac{1}{3}t_n^{1/6}\log t_n$.
For $n\geq 1$, let $\mathcal{Z}^n(t)=(Z^n_z(t))_{z\in \Z}$ be the ABRW started with $\bxi^n=(\xi_x^n)_{x\in \Z}$, obtained by restricting $\bxi^*$ to the annulus centered at the origin with inner radius $r_{n-1}$ and outer radius $r_n$. 
More precisely, let 
\begin{equation*}
\xi_{x}^n:=
\begin{cases}
    1   & \text{if }x\in (r_{n-1},r_n], \\
    -1  & \text{if } x\in [-r_n,-r_{n-1}), \\
    0   & \text{otherwise}.
\end{cases}
\end{equation*}

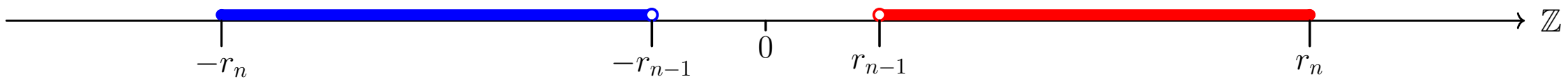
\begin{figure}[H]
    \centering
    \scalebox{0.6}{\begin{tikzpicture}[line cap=round, line join=round]

\def\xmin{-12}
\def\xmax{12}

\def\xzero{0.00}
\def\xrm{1.80}             
\def\xrn{8.60}             

\def\segw{5pt}
\def\R{2.6pt}
\def\yseg{\R}

\def\tickdown{0.78}

\draw[->, line width=0.9pt] (\xmin,0) -- (\xmax,0);
\node[anchor=west, font=\Large] at (\xmax+0.12,0) {$\mathbb{Z}$};

\draw[blue, line width=\segw] (-\xrn,\yseg) -- (-\xrm,\yseg);
\draw[red,  line width=\segw] ( \xrm,\yseg) -- ( \xrn,\yseg);

\fill[blue] (-\xrn,\yseg) circle[radius=\R];

\fill[white] (-\xrm,\yseg) circle[radius=\R];
\draw[blue, line width=1.2pt] (-\xrm,\yseg) circle[radius=\R];

\fill[white] (\xrm,\yseg) circle[radius=\R];
\draw[red, line width=1.2pt] (\xrm,\yseg) circle[radius=\R];

\fill[red] (\xrn,\yseg) circle[radius=\R];

\draw[line width=1.pt] (-\xrn,0) -- (-\xrn,-0.4);
\draw[line width=1.1pt] (-\xrm,0) -- (-\xrm,-0.4);
\draw[line width=1.1pt] (\xzero,0) -- (\xzero,-0.15);
\draw[line width=1.1pt] (\xrm,0) -- (\xrm,-0.4);
\draw[line width=1.1pt] (\xrn,0) -- (\xrn,-0.4);

\node[font=\Large] at (-\xrn,-0.7) {$-r_n$};
\node[font=\Large] at (-\xrm,-0.7) {$-r_{n-1}$};
\node[font=\Large] at (\xzero,-0.42) {$0$};
\node[font=\Large] at (\xrm,-0.7) {$r_{n-1}$};
\node[font=\Large] at (\xrn,-0.7) {$r_n$};

\end{tikzpicture}}
    \caption{The initial configuration $\bxi^n=\mathcal{Z}^n(0)$ obtained by restricting $\bxi^*$ to an annulus centered at the origin.}
\end{figure}

\begin{remark}
\label{Remark: mutually independent ABRWs}
    Since the supports of the configurations $(\bxi^n)_{n\geq 1}$ are pairwise disjoint, the processes $\{(\mathcal{Z}^n(s))_{s\geq 0}\}_{n\geq 1}$ are \textit{mutually independent} by the construction from Section~\ref{Subsection: conservative coupling}.
\end{remark}
 
We now compare $Z_{\mutn+\an}(t_n)$ and $Z^n_{\mutn+\an}(t_n)$.
By the additional logarithmic factor in the definition of $r_n$, we expect the contributions from initial particles outside of $[-r_n,r_n]$ to be negligible.
Within $[-r_n,r_n]$, $\bxi^n$ and $\bxi^*$ differ only in that the particles at sites in $[-r_{n-1},r_{n-1}]$ are absent from $\bxi^n$.
By Corollary~\ref{Cor: crude comparison estimates p_j, p_-j and p_0}, the expected normalized contribution of each such particle at time $t_n$ is of order $t_n^{-1/2}$.
This suggests that the expected normalized difference between the two ABRWs at the site $\mutn+\an$ is at most of order
\[
\frac{2r_{n-1}}{\sqrt{t_n}}=\frac{2}{3}t_n^{-1/3}\log t_n=o\!\left(t_n^{-1/4}\right).
\]
In particular, this is negligible compared with the fluctuations of order $t_n^{-1/4}$ established in Theorem~\ref{Theorem: P Z_a neg order t14}.
The following lemma makes the above heuristic rigorous.
\begin{lemma}
\label{Lemma: P Z and Z(i) differ much summable}
    Suppose that $\E[\triplenorm{\bphi}_3]<\infty$. 
    For every $a>0$ and $\varepsilon>0$, 
    \begin{equation*}  
    \P\Big(\enltn \left|Z_{\mutn+\an}(t_n)-Z^{n}_{\mutn+\an}(t_n)\right|\geq \varepsilon t^{-1/4}_n\Big)
    \leq 2^{-n},
    \end{equation*}
    for sufficiently large $n\geq 1$.
\end{lemma}
\begin{proof}
    The configuration $\bxi^n$ is obtained from $\bxi^*$ by removing the particles at sites in $[-r_{n-1},r_{n-1}]\cup[-r_n,r_n]^c$.
    Hence, under the enhanced coupling from Section~\ref{Subsection: enhanced coupling}, Lemma~\ref{Lemma: enhanced coupling E difference between two ABRWs} gives
    \begin{align*}
    \E\Big[\enltn\left|Z_{\mutn+\an}(t_n)-Z^n_{\mutn+\an}(t_n)\right|\Big]
    &\leq \sum_{|x|\leq r_{n-1}}p_{\mutn+\an-x}(t_n)+\sum_{|x|>r_n}p_{\mutn+\an-x}(t_n).
    \end{align*}
    For the first sum, Corollary~\ref{Cor: crude comparison estimates p_j, p_-j and p_0} (iv) gives
    \[
    \sum_{|x|\leq r_{n-1}}p_{\mutn+\an-x}(t_n)
    =O\!\left(t^{-1/2}_nr_{n-1}\right)
    =O\!\left(t^{-1/3}_n\log t_n\right).
    \]
    For the second sum, note that $\an=o(r_n)$. Hence, by Lemma~\ref{Lemma: Many-to-one} and the Berry--Esseen Theorem, for sufficiently large $n$, we have
    \begin{align*}
        \sum_{|x|>r_n}p_{\mutn+\an-x}(t_n)
        &= \P\big(|S_{t_n}-\mutn-\an|>r_n\big) \\[-0.8em]
        &\leq \P\big(|S_{t_n}-\mutn|>r_n/2\big) \\
        &\leq 2\P\left(X>\frac{\log t_n}{2\sigma}\right) +O\!\left(t_n^{-1/2}\right)\\
        &= O\!\left(t_n^{-1/2}\right),
    \end{align*}
    where $X\sim N(0,1)$ and the last estimate follows by a Gaussian tail bound.
    Combining the two estimates above, we obtain for some constant $C>0$ and large enough $n$,
    \[
    \E\left[\enltn\left|Z_{\mutn+\an}(t_n)-Z^n_{\mutn+\an}(t_n)\right|\right]\leq Ct_n^{-1/3}\log t_n.
    \]
    Thus, by Markov's Inequality,
    \[
    \P\left(\enltn \left|Z_{\mutn+\an}(t_n)-Z^{n}_{\mutn+\an}(t_n)\right|\geq \varepsilon t^{-1/4}_n\right)\leq \frac{C}{\varepsilon}t_n^{-1/12}\log t_n\leq 2^{-n},
    \]
    for all sufficiently large $n$, since $t_n=t_0^{3^n}$.
\end{proof}

\subsection{Proof of Theorem~\ref{Theorem: fluctuations almost surely}}
Fix $a>0$.
By Theorem~\ref{Theorem: P Z_a neg order t14}, there exists a constant $c>0$ such that $\P(\enlt Z_{\mut+\a}(t)<-ct^{-1/4})\geq c$, for sufficiently large $t$.
Hence, by Lemma~\ref{Lemma: P Z and Z(i) differ much summable} with $\varepsilon=c/2$,
\begin{align*}    
    \P\left(\enltn Z_{\mutn+\an}^{n}(t_n)<-\frac{c}{2}t_n^{-1/4}\right)
    &\geq \P\left(\enltn Z_{\mutn+\an}(t_n)<-ct_n^{-1/4}\right) \\
    &-\P\Big(\enltn\left|Z_{\mutn+\an}(t_n)-Z_{\mutn+\an}^{n}(t_n)\right|\geq \frac{c}{2}t_n^{-1/4}\Big) \\
    &\geq c-2^{-n}\geq c/2,
\end{align*}
for sufficiently large $n$.
Since $\{(\mathcal{Z}^n(s))_{s\geq 0}\}_{n\geq 1}$ are mutually independent by Remark~\ref{Remark: mutually independent ABRWs}, 
\[
\enltn Z^n_{\mutn+\an}(t_n)<-\frac{c}{2}t_n^{-1/4},\quad \text{for infinitely many } n,
\]
almost surely, by the second Borel--Cantelli Lemma.
On the other hand, Lemma~\ref{Lemma: P Z and Z(i) differ much summable} and the first Borel--Cantelli Lemma imply that, almost surely, 
\[
\enltn\left|Z_{\mutn+\an}(t_n)-Z_{\mutn+\an}^{n}(t_n)\right|< \frac{c}{2}t_n^{-1/4},\quad \text{for all sufficiently large }n.
\]
Combining the two statements above, we conclude that, almost surely,
\[
Z_{\mutn+\an}(t_n)<0,\quad \text{for infinitely many }n.
\]

Repeating the argument above for red particles at the site $\mutn-at_n^{1/4}$ gives
\[
Z_{\mutn-\an}(t_n)>0,\quad \text{for infinitely many }n,
\]
almost surely. 
Choosing two interlacing subsequences of $(t_n)_{n\geq 1}$ gives the desired conclusion.\qed

\begin{remark}
    \label{Remark: adapt a.s. thm to interface} 
    Suppose that \eqref{Eq: E} holds in addition to \eqref{Eq: M}. 
    We explain how to modify the preceding proof to obtain the almost-sure interface fluctuations in \eqref{Eq: interface fluctuations a.s.}.
    The modification is needed because the configuration of particles need not be ordered at the times when the fluctuations occur.
    
    By Theorem~\ref{Theorem: tightness of I_- and I_+}, we can choose a subsequence $(t_{n_k})_{k\geq 1}$ of the sequence $(t_n)_{n\geq 1}$ constructed in Section~\ref{Subsection: decoupling} such that
    \[
    \P\left(\mathcal{Z}(t_{n_k})\text{ is not ordered}\right)\leq 2^{-k},\quad k\geq 1.
    \]
    The first Borel--Cantelli Lemma gives, almost surely, that $\mathcal{Z}(t_{n_k})$ is ordered for all large enough $k$.
    Applying the arguments in the proof above along this subsequence, we get, almost surely, infinitely many $k$ such that 
    \[
    Z_{\mu t_{n_k}+\alpha_{t_{n_k}}}(t_{n_k})<0
    \quad \text{and} \quad 
    \mathcal{Z}(t_{n_k}) \text{ is ordered}.
    \]
    For these indices, we have by definition
    \[
    I_{t_{n_k}}>I_-(t_{n_k})\geq \mu t_{n_k}+\alpha_{t_{n_k}}.
    \]
    Applying the analogous modification to the argument for red particles and then choosing interlacing subsequences as before proves \eqref{Eq: interface fluctuations a.s.}.
\end{remark}

\section*{AI disclosure}
During the preparation of the paper, the latest publicly available model of ChatGPT (OpenAI) was used to create TikZ-code for figures, and to create code for a simulation which produced Figure~\ref{fig: X_0}. 
It was also used to review and improve the clarity and presentation of the text and results, and to locate relevant references. 
Additionally, it was also used as a proof-checking aid to identify potential logical errors and insufficiently motivated arguments, improve the structure of the proofs, and clarify technical details such as the dependence of constants. 

\section*{Acknowledgment}
We thank Tom Britton, Marta Vittoria Puddu, and Mahmud Sami Aydin for reading the manuscript and providing helpful comments and suggestions.

\section*{Funding}
This work was supported in part by grant 2025-05729 from the Swedish Research Council.
\bibliographystyle{plain}
\bibliography{references}

@article{ahlberg2021fixate,
  author    = {Ahlberg, Daniel and Griffiths, Simon and Janson, Svante},
  title     = {To fixate or not to fixate in two-type annihilating branching random walks},
  journal   = {The Annals of Probability},
  volume    = {49},
  number    = {5},
  year      = {2021},
  doi       = {10.1214/21-AOP1521},
  issn      = {0091-1798},
  pages = {2637--2667},
}

@book{athreya1972branching,
  author    = {Athreya, Krishna B. and Ney, Peter E.},
  title     = {Branching Processes},
  publisher = {Springer},
  address   = {Berlin, Heidelberg},
  year      = {1972},
  doi       = {10.1007/978-3-642-65371-1},
  isbn      = {978-3-642-65373-5},
}

@article{ahlberg2019competition,
  author  = {Ahlberg, Daniel and Griffiths, Simon and Janson, Svante and Morris, Robert},
  title   = {Competition in growth and urns},
  journal = {Random Structures \& Algorithms},
  year    = {2019},
  month   = mar,
  volume  = {54},
  number  = {2},
  pages   = {211--227},
  doi     = {10.1002/rsa.20779},
  url     = {https://onlinelibrary.wiley.com/doi/10.1002/rsa.20779}
}

@article{ahlberg2024annihilating,
  author  = {Ahlberg, Daniel and Angel, Omer and Kolesnik, Brett},
  title   = {Annihilating Branching {Brownian} Motion},
  journal = {International Mathematics Research Notices},
  year    = {2024},
  volume  = {2024},
  number  = {13},
  pages   = {10425--10448},
  doi     = {10.1093/imrn/rnae068},
  url     = {https://academic.oup.com/imrn/article/2024/13/10425/7667245}
}

@article{ahlberg2022multicolour,
  author  = {Ahlberg, Daniel and Fransson, Carolina},
  title   = {Multi-colour competition with reinforcement},
  journal = {Annales de l'Institut Henri Poincar{\'e}, Probabilit{\'e}s et Statistiques},
  volume  = {60},
  number  = {3},
  pages   = {1767--1787},
  year    = {2024},
  doi     = {10.1214/23-AIHP1375}
}

@book{gut2013probability,
  author    = {Allan Gut},
  title     = {Probability: A Graduate Course},
  edition   = {2},
  series    = {Springer Texts in Statistics},
  publisher = {Springer},
  address   = {New York, NY},
  year      = {2013},
  doi       = {10.1007/978-1-4614-4708-5},
  isbn      = {978-1-4614-4708-5}
}

@book{lawler2010random,
  author    = {Gregory F. Lawler and Vlada Limic},
  title     = {Random Walk: A Modern Introduction},
  series    = {Cambridge Studies in Advanced Mathematics},
  number    = {123},
  publisher = {Cambridge University Press},
  address   = {Cambridge},
  year      = {2010},
  doi       = {10.1017/CBO9780511750854},
  isbn      = {978-0-521-51918-2}
}

@article{harris2011many,
  author  = {Harris, Simon C. and Roberts, Matthew I.},
  title   = {The many-to-few lemma and multiple spines},
  journal = {Annales de l'Institut Henri Poincar{\'e}, Probabilit{\'e}s et Statistiques},
  volume  = {53},
  number  = {1},
  pages   = {226--242},
  year    = {2017},
  doi     = {10.1214/15-AIHP714}
}

@misc{chataignier2024additive,
  author        = {Chataignier, Louis},
  title         = {Additive martingales of the branching {Brownian} motion},
  year          = {2024},
  note          = {Master's thesis (2023), available as arXiv:2407.20227},
  eprint        = {2407.20227},
  archivePrefix = {arXiv},
  primaryClass  = {math.PR},
  doi           = {10.48550/arXiv.2407.20227}
}

@article{hardy2006spine,
  author    = {Hardy, Robert and Harris, Simon C.},
  title     = {A new formulation of the spine approach to branching diffusions},
  journal   = {arXiv preprint math/0611054},
  year      = {2006},
  doi       = {10.48550/arXiv.math/0611054},
  eprint    = {math/0611054},
  archivePrefix = {arXiv},
  primaryClass  = {math.PR},
}

@article{toussaint1983particle,
  author  = {Toussaint, Doug and Wilczek, Frank},
  title   = {Particle--antiparticle annihilation in diffusive motion},
  journal = {The Journal of Chemical Physics},
  volume  = {78},
  number  = {5},
  pages   = {2642--2647},
  year    = {1983},
  doi     = {10.1063/1.445022}
}

@article{bramson1991asymptotic,
  author  = {Bramson, Maury and Lebowitz, Joel L.},
  title   = {Asymptotic behavior of densities for two-particle annihilating random walks},
  journal = {Journal of Statistical Physics},
  volume  = {62},
  pages   = {297--372},
  year    = {1991},
  doi     = {10.1007/BF01020872}
}

@article{cabezas2018recurrence,
  author  = {Cabezas, Manuel and Rolla, Leonardo T. and Sidoravicius, Vladas},
  title   = {Recurrence and density decay for diffusion-limited annihilating systems},
  journal = {Probability Theory and Related Fields},
  volume  = {170},
  number  = {3--4},
  pages   = {587--615},
  year    = {2018},
  doi     = {10.1007/s00440-017-0763-3}
}

@misc{alvarenga2026interface,
  author        = {Alvarenga, Isabella and Valesin, Daniel},
  title         = {Interface for variants of the contact process},
  year          = {2026},
  note          = {arXiv preprint arXiv:2602.23149},
  eprint        = {2602.23149},
  archivePrefix = {arXiv},
  primaryClass  = {math.PR},
  doi           = {10.48550/arXiv.2602.23149}
}

@article{erdos1974some,
  author  = {Erd{\H{o}}s, Paul and Ney, Peter},
  title   = {Some Problems on Random Intervals and Annihilating Particles},
  journal = {The Annals of Probability},
  volume  = {2},
  number  = {5},
  pages   = {828--839},
  year    = {1974},
  doi     = {10.1214/aop/1176996551}
}

@article{ovchinnikov1978role,
  author  = {Ovchinnikov, Alexander A. and Zeldovich, Yakov B.},
  title   = {Role of density fluctuations in bimolecular reaction kinetics},
  journal = {Chemical Physics},
  volume  = {28},
  number  = {1--2},
  pages   = {215--218},
  year    = {1978},
  doi     = {10.1016/0301-0104(78)85052-6}
}

@article{bramson1985survival,
  author  = {Bramson, Maury and Gray, Lawrence},
  title   = {The survival of branching annihilating random walk},
  journal = {Zeitschrift f{\"u}r Wahrscheinlichkeitstheorie und Verwandte Gebiete},
  volume  = {68},
  number  = {4},
  pages   = {447--460},
  year    = {1985},
  doi     = {10.1007/BF00535338}
}

@article{birkner2024survival,
  author  = {Birkner, Matthias and Callegaro, Alice and {\v{C}}ern{\'y}, Ji{\v{r}}{\'i} and Gantert, Nina and Oswald, Pascal},
  title   = {Survival and complete convergence for a branching annihilating random walk},
  journal = {The Annals of Applied Probability},
  volume  = {34},
  number  = {6},
  pages   = {5737--5768},
  year    = {2024},
  doi     = {10.1214/24-AAP2105}
}

@article{sturm2008tightness,
  author  = {Sturm, Anja and Swart, Jan M.},
  title   = {Tightness of voter model interfaces},
  journal = {Electronic Communications in Probability},
  volume  = {13},
  pages   = {165--174},
  year    = {2008},
  doi     = {10.1214/ECP.v13-1360}
}

@article{andjel2018equilibrium,
  author  = {Andjel, Enrique D. and Mountford, Thomas and Valesin, Daniel},
  title   = {Equilibrium of the interface of the grass-bushes-trees process},
  journal = {Bernoulli},
  volume  = {24},
  number  = {3},
  pages   = {2256--2277},
  year    = {2018},
  doi     = {10.3150/17-BEJ927}
}

@article{biggins1977martingale,
    author  = {Biggins, John D.},
    title   = {Martingale convergence in the branching random walk},
    journal = {Journal of Applied Probability},
    volume  = {14},
    number  = {1},
    pages   = {25--37},
    year    = {1977},
    doi     = {10.2307/3213258}
}

@article{neammanee2005ontheconstant,
  author  = {Neammanee, Kritsana},
  title   = {On the constant in the nonuniform version of the {Berry--Esseen} theorem},
  journal = {International Journal of Mathematics and Mathematical Sciences},
  year    = {2005},
  volume  = {2005},
  number  = {12},
  pages   = {1951--1967},
  doi     = {10.1155/IJMMS.2005.1951}
}

@article{durrett1979maxima,
  author    = {Durrett, Richard},
  title     = {Maxima of branching random walks vs. independent random walks},
  journal   = {Stochastic Processes and their Applications},
  volume    = {9},
  number    = {2},
  pages     = {117--135},
  year      = {1979},
  doi       = {10.1016/0304-4149(79)90024-3},
  issn      = {0304-4149},
}

@article{durrett1983maxima,
  author    = {Durrett, Richard},
  title     = {Maxima of branching random walks},
  journal   = {Zeitschrift f{\"u}r Wahrscheinlichkeitstheorie und Verwandte Gebiete},
  volume    = {62},
  number    = {2},
  pages     = {165--170},
  year      = {1983},
  doi       = {10.1007/BF00538794},
  issn      = {0044-3719},
}

@article{dyszewski2023maximum,
  author    = {Dyszewski, Piotr and Gantert, Nina and H{\"o}felsauer, Thomas},
  title     = {The maximum of a branching random walk with stretched exponential tails},
  journal   = {Annales de l'Institut Henri Poincar{\'e}, Probabilit{\'e}s et Statistiques},
  volume    = {59},
  number    = {2},
  pages     = {539--562},
  year      = {2023},
  doi       = {10.1214/22-AIHP1260},
  issn      = {0246-0203},
}

@article{bhattacharya2025branching,
  author    = {Bhattacharya, Ayan and Dyszewski, Piotr and Gantert, Nina and Palmowski, Zbigniew},
  title     = {Branching random walk and log-slowly varying tails},
  journal   = {ALEA, Latin American Journal of Probability and Mathematical Statistics},
  volume    = {22},
  pages     = {473--491},
  year      = {2025},
  doi       = {10.30757/ALEA.v22-17},
  issn      = {1980-0436},
}

@book{boucheron2013concentration,
  author    = {Boucheron, St{\'e}phane and Lugosi, G{\'a}bor and Massart, Pascal},
  title     = {Concentration Inequalities: A Nonasymptotic Theory of Independence},
  publisher = {Oxford University Press},
  year      = {2013},
  doi       = {10.1093/acprof:oso/9780199535255.001.0001},
  isbn      = {9780199535255},
}
\end{document}